\documentclass[12pt]{amsart}

\usepackage{setspace}
\usepackage[margin=1.1in]{geometry}
\usepackage{amsmath,amssymb,amsthm,mathtools}
\usepackage{mathrsfs}
\usepackage[hidelinks]{hyperref}

\makeatletter
\renewcommand{\subsection}{%
	\@startsection{subsection}{2}{\z@}%
	{.5\linespacing\@plus.7\linespacing}%
	{.5\linespacing}%
	{\normalfont\bfseries}}
\makeatother
\newtheorem{theorem}{Theorem}[section]

\newtheorem{proposition}[theorem]{Proposition}
\newtheorem{lemma}[theorem]{Lemma}
\newtheorem{corollary}[theorem]{Corollary}

\theoremstyle{definition}
\newtheorem{definition}[theorem]{Definition}
\newtheorem{remark}[theorem]{Remark}

\DeclareMathOperator{\rad}{rad}

\title[Arithmetic progressions in primes with restricted digits]
{Arithmetic progressions in primes with restricted digits}
\author{Chen Huang}
\address{School of Mathematics, Capital Normal University, Beijing, China}
\email{2250502184@cnu.edu.cn}

\date{}



\begin{document}
	
	\begin{abstract}
		Let $g\geq 10$ be an integer and let $a\in\{0, \dots, g-1\}$. Write $\mathcal{P}_{g, a}$ for the set of primes whose base-$g$ expansions omit the digit $a$. Let $\beta(g)$ be the largest positive integer less than $g$ all of whose prime divisors divide $g$. We prove that if $A\subseteq\mathcal{P}_{g, a}$ has positive relative upper density in $\mathcal{P}_{g, a}$, then $A$ contains infinitely many nontrivial arithmetic progressions of every length from $3$ to $(g-1)\beta(g)$. For each $g$ and $a$, there is a subset of $\mathcal{P}_{g, a}$ of positive relative upper density that contains no longer nontrivial arithmetic progression.
	\end{abstract}
	
	\maketitle
	
	\section{Introduction}\label{sec: introduction}
	
	Green proved that a set of primes of positive relative upper density contains a nontrivial three-term arithmetic progression \cite{Green}.
	Green and Tao extended this to infinitely many arithmetic progressions of every fixed length \cite[Theorem~1.2]{GTAP}. We consider the set of primes omitting one prescribed digit and determine the largest progression length guaranteed in every subset of positive relative upper density, regardless of the value of that density.
	
	Let $g\geq 3$ be an integer and let $a\in\{0, \dots, g-1\}$. Put $D_{g, a}=\{0, \dots, g-1\}\setminus\{a\}$, and define
	\[
	\mathcal{A}_{g, a}=\{\sum_{i=0}^{k-1}d_ig^i: k\geq 1, d_i\in D_{g, a}, d_{k-1}\neq 0\},\qquad\mathcal{P}_{g, a}=\mathcal{A}_{g, a}\cap\mathbb{P},
	\]
	where $\mathbb{P}$ is the set of primes. Maynard proved that there are infinitely many primes omitting any prescribed decimal digit \cite{Maynard} and obtained a corresponding result for sufficiently large bases \cite{MaynardPoly}. For each $g\geq 10$, Karwatowski \cite[Theorem~1]{Karwatowski} gives
	\[
	\lvert\mathcal{P}_{g, a}\cap[1, g^k)\rvert\asymp_{g, a}\frac{(g-1)^k}{k}\;\text{as}\; k\to\infty.
	\]
	The prime count for $10\leq g\leq 249$ uses the finite computations in \cite{Karwatowski}. For sufficiently large bases, Nath studied the distribution of missing-digit primes in residue classes \cite{NathMissingDigit}, and Leng and Sawhney proved that every sufficiently large odd integer is a sum of three primes omitting the same prescribed digit \cite{LS}. Han, Rahimi, and Yang studied three-term arithmetic progressions of primes with digit restrictions on the common difference rather than on the primes themselves \cite{HanRahimiYang}. To the best of our knowledge, even the existence of infinitely many three-term arithmetic progressions in the set of primes omitting a prescribed digit has not previously been established.
	
	Together with the prime number theorem, the above estimate implies that $\mathcal{P}_{g, a}$ has relative density zero in the set of all primes. For
	$A\subseteq P\subseteq\mathbb{N}$ with
	$P\neq\emptyset$, we use the relative upper density
	\[
	\bar{d}_P(A)=\limsup_{X\to\infty}\frac{\lvert A\cap[1, X]\rvert}{\lvert P\cap[1, X]\rvert}.
	\]
	For a positive integer $n$, write $\rad(n)=\prod_{p\mid n}p$, with the product over primes, and put
	\[
	\beta(g)=\max\{n\in\mathbb{N}: 1\leq n< g, \rad(n)\mid g\}.
	\]
	Walker and Walker \cite[Theorem~1]{WW} established the sharp upper bound $(g-1)\beta(g)$ for the length of a nontrivial arithmetic progression in sets of integers whose base-$g$ digits are restricted to a proper subset of $\{0, \dots, g-1\}$ containing zero.
	
	Our main result is the following.
	
	\begin{theorem}\label{thm: main}
		Let $g\geq 10$ be an integer and let $a\in\{0, \dots, g-1\}$. If $A\subseteq\mathcal{P}_{g, a}$ and $\bar{d}_{\mathcal{P}_{g, a}}(A)> 0$, then $A$ contains infinitely many nontrivial arithmetic progressions of length $(g-1)\beta(g)$.
	\end{theorem}
	
	In particular, under the hypotheses of Theorem~\ref{thm: main}, $A$ contains infinitely many nontrivial arithmetic progressions of every length between $3$ and $(g-1)\beta(g)$.
	
	\begin{remark}\label{rem: sharp}
		The length $(g-1)\beta(g)$ is sharp for each $g$ and $a$. There exists $A\subseteq\mathcal{P}_{g, a}$ with $\bar{d}_{\mathcal{P}_{g, a}}(A)> 0$ that contains no nontrivial arithmetic progression of greater length. For example, if $g=10$, we have $\beta(10)=8$, so the optimal guaranteed length is $72$ for each excluded digit.
	\end{remark}
	
	\begin{remark}\label{rem: 9}
		The conclusion of the main theorem and its sharpness assertion also hold for $g=9$ and each $a\in\{0, 8\}$. The proof uses Karwatowski’s count of missing-digit primes \cite[Theorem~1]{KarwatowskiBaseNine} and a Fourier estimate for missing-digit sets due to Chow, Varj\'u, and Yu~\cite[Section~6]{ChowVarjuYu}. Since $\beta(9)=3$, the optimal guaranteed length is $24$.
	\end{remark}
	
	Leng and Sawhney \cite[Section~1.1]{LS} pointed out a difficulty in applying Green's Fourier transference method to primes with restricted digits. For example, Green’s method uses a uniform $\ell^{5/2}$ bound on the Fourier coefficients \cite[Lemma~6.6 and proof of Proposition~6.4]{Green}. Let $F_k$ be the normalized indicator of the fixed-width missing-digit set on $\mathbb{Z}/g^k\mathbb{Z}$. Then
	\[
	\sum_{\xi\mod g^k}\lvert\hat{F}_k(\xi)\rvert^{5/2}\geq\sum_{j=1}^{k}\lvert\hat{F}_k(g^{k-j})\rvert^{5/2}\geq k[\frac{1}{g-1}\prod_{\ell=2}^{\infty}\cos(\frac{\pi(g-1)}{g^\ell})]^{5/2}\gg_gk.
	\]
	Thus the natural missing-digit weight fails the uniform Fourier bound used in Green’s method, obstructing a direct application of the method to primes with restricted digits.
	
	To overcome this difficulty, we establish a transference principle on finite probability spaces. We extend the dense model theorem in \cite[Theorem~1.1]{RTTV} from uniform measures to arbitrary probability measures on finite sets and adapt the argument of Conlon and Gowers \cite[Lemma~3.3 and Definition~3.4]{ConlonGowers} to compare weighted progression averages using truncated dual functions. Together, these results allow us to transfer a lower bound for the weighted progression average from the dense model to the weight associated with $A$.
	
	As in the Green--Tao argument, which uses the weighted form of Szemer\'edi's theorem \cite[Proposition~2.3]{GTAP}, our transference principle requires a uniform positive lower bound for weighted progression averages in the setting of missing-digit integers. By encoding suitable digit blocks as letters, drawing on the construction of Walker and Walker \cite[Proposition 5]{WW}, and applying the probabilistic equal-slices form of the density Hales--Jewett theorem \cite[Theorem 3.8]{DHJ}, we establish the required lower bound in Proposition~\ref{prop: dense problem}.
	
	This proposition provides the dense combinatorial input for our transference argument. Applied to the digit model without the coprimality restrictions required for primes, it also yields the existence assertion of the following integer result.
	
	\begin{proposition}\label{prop: integer}
		Let $g\geq 3$ be an integer and let $a\in\{0, \dots, g-1\}$. If $A\subseteq\mathcal{A}_{g, a}$ and $\bar{d}_{\mathcal{A}_{g, a}}(A)> 0$, then $A$ contains infinitely many nontrivial arithmetic progressions of length $(g-1)\beta(g)$. In fact, for infinitely many integers $k$, the set
		\[
		A\cap[g^{k-1}, g^k)
		\]
		contains such a progression.
		
		Moreover, this length is sharp: there exists a subset of $\mathcal{A}_{g, a}$ of positive relative upper density containing no nontrivial arithmetic progression of greater length.
	\end{proposition}
	
	For the prime problem, we randomize the block positions and use concentration of block counts to control the sampling weights. The estimates for missing-digit primes imply that the normalized prime weight has a uniformly positive mean for infinitely many digit lengths. Proposition~\ref{prop: dense problem} then gives the required positive lower bound for the weighted progression average of the dense model.
	
	To verify the hypotheses of the transference principle, we construct a sieve upper bound for the weight associated with $A$ by normalizing the square of a divisor sum. We form the test functions by fixing one term of a progression and truncating the resulting weighted sums over the remaining terms. We adapt the sampling construction of Bhangale et~al. \cite[Section~6.1]{BKLM24} and the Cauchy--Schwarz argument of Tao and Ziegler \cite[proof of Proposition~6.5]{TaoZiegler} to reduce the required estimates to higher-order correlations of sieve weights. These correlations are obtained by conditional copying of the digit configurations, rather than by averaging over uniform additive cubes as in the Gowers norms. Fourier analysis of the digits, averaging over block positions, and the sieve estimates of Green and Tao \cite[Appendix~D]{GT} provide the bounds needed to verify the test conditions and control the error in comparing progression averages.
	
	Then we combine these estimates to verify the hypotheses of the transference principle. The lower bound for the main term exceeds the sum of the comparison error and the contribution from configurations with zero common difference. Thus the weighted average over nontrivial progressions of the required length in $A$ is positive for infinitely many digit lengths, proving Theorem~\ref{thm: main}.
	
	Section~\ref{sec: notation} fixes notation, and Section~\ref{sec: transference principle} gives the transference principle. Section~\ref{sec: word configurations} constructs the word model. Section~\ref{sec: the dense input and the main term} establishes the dense lower-bound estimate, deduces the existence assertion of Proposition~\ref{prop: integer}, and verifies the mean condition for the prime input. Section~\ref{sec: test function and conditional copying} uses conditional copying to bound the test correlations in terms of averages of products of sieve weights. Sections~\ref{sec: fourier estimates}--\ref{sec: mixed smooth sieve} treat Fourier estimates, Hamming separation and divisibility estimates, and mixed sieve averages, respectively. Section~\ref{sec: proof of the main theorem} verifies the transference hypotheses and completes the proof of the main theorem, and Section~\ref{sec: sharpness} proves the sharpness assertions for both integers and primes.
	
	\section{Notation}\label{sec: notation}
	
	We write $\mathbb{N}=\{1, 2, \dots\}$ and let $\mathbb{P}$ denote the set of primes. For a set or event $E$, $\mathbf{1}_E$ is its indicator, and $x_+=\max\{x, 0\}$. We use natural logarithms and write
	\[
	e(u)=\exp(2\pi iu),\qquad\lVert u\rVert=\min_{n\in\mathbb{Z}}\lvert u-n\rvert\qquad(u\in\mathbb{R}).
	\]
	We write $\varphi$ for Euler's totient and $\mu_{\text{ar}}$ for the M\"obius function. The number and product of the distinct prime divisors of $n$ are denoted by $\omega(n)$ and $\rad(n)$, respectively. Subscripts in $O$, $\ll$, and $\asymp$ indicate permitted dependence of the implied constants. In digit-length estimates, $o(1)$ tends to
	zero as $k\to\infty$ with the preceding choices fixed.
	
	For a law $\mu$ on a finite set $\Omega$, we write $\mathbb{E}_\mu F=\sum_{\omega\in\Omega}\mu(\omega)F(\omega)$ and $\langle F, G\rangle_\mu=\mathbb{E}_\mu(FG)$.
	The notation $\text{Unif}(S)$ denotes the uniform law on a
	nonempty finite set and normalized volume on a simplex or a positive-volume region of a simplex. In Section~\ref{sec: transference principle}, $T$ is the weighted count and $\mathcal{D}_j$ is its dual operator at coordinate $j$.
	
	The base is $g$, the excluded digit is $a$, and $D_{g, a}$ is the set of allowed digits. The set $\mathcal{B}_h(D_{g, a})$ consists of allowed blocks of width $h$, with leading zeros permitted when $0\in D_{g, a}$. We write $X=g^k$, where $k$ is the digit length. The alphabet is $I=\{0, \dots, r-1\}$, with $r=(g-1)\beta(g)$ in the proofs of Theorem~\ref{thm: main} and Proposition~\ref{prop: integer}. The word length is $v=\lfloor k^{1/4}\rfloor$ in the digit construction of Section~\ref{sec: word configurations}.
	
	The laws $m_{\text{es}}^{(v)}$ and $m_\varepsilon^{(v)}$ are the
	equal-slices word law and its truncated version. The laws
	$Q_{\text{es}}^{(v)}$ and $Q_t^{(v)}$ are the template law on $r$-tuples of words and its truncated version, respectively. The $j$-th marginal of $Q_t^{(v)}$ is $\rho_j^{(v)}$.
	
	The sets $\mathcal{J}_k$ and $\mathfrak{J}_k$ consist of block starts and separated ordered $v$-tuples of starts, respectively. For a fixed tuple $J=(j_1, \dots, j_v)$ and fixed leading and units digits $d_{k-1}, d_0$, the integer $C$ has the law of $\mathcal{C}$ conditional on $\gcd(\mathcal{C}, M)=1$. Here $M$ is the product of the prime divisors of $d_*$ coprime to $g$, where $d_*$ is the common difference of the active block values, and $B=\rad(g)M=\rad(gd_*)$. The label $\lambda=(J, d_{k-1}, d_0, C)$ has law $L_k$ with support $\Lambda_k$. The reference law on $\Omega_k=\Lambda_k\times I^v$ is $\mu_k=L_k\times m_\varepsilon^{(v)}$. The law $\mathbf{Q}_k$ is obtained from $Q_t^{(v)}$ by attaching a common independent label of law $L_k$ to all $r$ words. For $x=(x_i)_{i=1}^v\in I^v$, the associated integer is
	$n_\lambda(x)=C+d_*\sum_{i=1}^vx_ig^{j_i}$.
	
	In Section~\ref{sec: test function and conditional copying}, $\mathcal{V}_l$ is the coordinate set after $l$ copying rounds, and $P_l$ is the law of the word assignment $z: \mathcal{V}_l\to I^v$. The constant $Z$ normalizes the word weights defining $P_0$. For $x, x'\in I^v$, the Hamming distance is $\text{Ham}(x, x')=\lvert\{i: x_i\neq x_i'\}\rvert$.
	
	In Sections~\ref{sec: fourier estimates}--\ref{sec: mixed smooth sieve}, $\mathbb{E}_C$ averages over $C$ for fixed $J, d_{k-1}, d_0$, and $\boldsymbol{\beta}=(\beta_i)_{i=1}^m$ is the tuple of integer shifts. The sums $S_R$ and $V_R$ are the
	smooth divisor sum and the squarefree divisor count at sieve level $R$, respectively. The levels $R_i=X^{\vartheta_i}$ are indexed by shifts, and $R_k$ in Lemma~\ref{lem: central set} is the tolerance for block counts. The zero Fourier coefficient of $\prod_iS_{R_i}(\cdot+\beta_i)^2$ is denoted by $Z_{\text{CRT}}(\boldsymbol{\beta})$.
	
	\section{Transference principle}\label{sec: transference principle}
	
	Let $(\Omega, \mu)$ be a finite probability space with
	$\mu(\omega)> 0$ for every $\omega\in\Omega$.
	
	\begin{lemma}\label{lem: transference}
		For every $0< \epsilon< 1$, there exist an integer $S\geq 2$ and $\epsilon'> 0$, depending only on $\epsilon$, with the following property.
		
		Let $\mathcal{F}\subseteq[-1, 1]^\Omega$ be a family of test functions. Suppose that $\nu: \Omega\to[0, \infty)$ satisfies $\mathbb{E}_\mu\nu=1$ and
		\[
		\lvert\mathbb{E}_\mu[(\nu-1)\prod_{a=1}^{s}\varphi_a]\rvert\leq\epsilon'
		\]
		for every integer $1\leq s\leq S$ and every choice of $\varphi_1, \dots, \varphi_s\in\mathcal{F}$.
		
		Then for every $f: \Omega\to[0, \infty)$ with $f\leq\nu$, there exists $h:\Omega\to[0, 1]$ such that
		\[
		\mathbb{E}_\mu h=\mathbb{E}_\mu f,\qquad\sup_{\varphi\in\mathcal{F}}\lvert\mathbb{E}_\mu[(f-h)\varphi]\rvert\leq\epsilon.
		\]
	\end{lemma}
	
	\begin{proof}
		By \cite[Theorem~1.1]{RTTV}, choose an integer $S\geq 2$ and $\epsilon'> 0$ so that the uniform case for finite test families holds with approximation error $\epsilon$ and pseudorandomness tolerance $2\epsilon'$. When $\mathcal{F}=\emptyset$, take $h\equiv\mathbb{E}_\mu f\in[0, 1]$.
		
		First suppose that $\mathcal{F}$ is finite and that the masses $\mu(\omega)$ are rational. Allow tolerance $2\epsilon'$ in this case. Choose a positive integer $N$ such that each $N\mu(\omega)$ is an integer, and choose $\psi: \{1, \dots, N\}\to\Omega$ with $\lvert\psi^{-1}(\omega)\rvert=N\mu(\omega)$. For every $G: \Omega\to\mathbb{R}$,
		\[
		\frac{1}{N}\sum_{i=1}^NG(\psi(i))=\sum_{\omega\in\Omega}\mu(\omega)G(\omega)=\mathbb{E}_\mu G.
		\]
		Thus the uniform case applies to $f\circ\psi$, $\nu\circ\psi$ and the tests $\phi\circ\psi$ with $\phi\in\mathcal{F}$. It gives $h': \{1, \dots, N\}\to[0, 1]$ with
		\[
		\frac{1}{N}\sum_{i=1}^Nh'(i)=\mathbb{E}_\mu f,\qquad\lvert\frac{1}{N}\sum_{i=1}^N(f(\psi(i))-h'(i))\phi(\psi(i))\rvert\leq\epsilon\quad(\phi\in\mathcal{F}).
		\]
		Set $h(\omega)=(N\mu(\omega))^{-1}\sum_{\psi(i)=\omega}h'(i)$. Then $0\leq h\leq 1$ and
		\[
		\mathbb{E}_\mu(hG)=\frac{1}{N}\sum_{i=1}^Nh'(i)G(\psi(i)).
		\]
		Taking $G=1$ and $G=\phi$ gives the required mean and test estimates.
		
		For finite $\mathcal{F}$ and arbitrary $\mu$, take positive rational probability weights $\mu_n$ tending pointwise to $\mu$. For all large $n$, set
		\[
		\nu_n=\frac{\nu}{\mathbb{E}_{\mu_n}\nu},\qquad f_n=\frac{f}{\mathbb{E}_{\mu_n}\nu},\qquad 0\leq f_n\leq\nu_n,\qquad\mathbb{E}_{\mu_n}\nu_n=1.
		\]
		The denominator tends to $1$, and for $\lVert G\rVert_\infty\leq 1$,
		\[
		\lvert\mathbb{E}_{\mu_n}[(\nu_n-1)G]-\mathbb{E}_\mu[(\nu-1)G]\rvert\leq\sum_{\omega\in\Omega}\lvert\mu_n(\omega)(\nu_n(\omega)-1)-\mu(\omega)(\nu(\omega)-1)\rvert\to 0.
		\]
		In particular the tests of $\nu_n-1$ have tolerance $2\epsilon'$ for large $n$. The rational case yields $h_n: \Omega\to[0, 1]$ with mean $\mathbb{E}_{\mu_n}f_n$ and error at most $\epsilon$. By compactness of $[0, 1]^\Omega$, pass to a subsequence converging to $h$. Along this subsequence,
		\[
		\begin{aligned}
			\mathbb{E}_\mu h&=\lim_n\mathbb{E}_{\mu_n}h_n=\lim_n\mathbb{E}_{\mu_n}f_n=\mathbb{E}_\mu f,\\
			\lvert\mathbb{E}_\mu[(f-h)\phi]\rvert&=\lim_n\lvert\mathbb{E}_{\mu_n}[(f_n-h_n)\phi]\rvert\leq\epsilon\qquad(\phi\in\mathcal{F}).
		\end{aligned}
		\]
		
		Finally, for each $\phi\in\mathcal{F}$, the set
		\[
		\{h\in[0, 1]^\Omega: \mathbb{E}_\mu h=\mathbb{E}_\mu f,\lvert\mathbb{E}_\mu[(f-h)\phi]\rvert\leq\epsilon\}
		\]
		is closed. The finite-family argument gives the finite intersection property with the same $S$ and $\epsilon'$. Compactness gives a model in the intersection.
	\end{proof}
	
	For a fixed integer $m\geq 2$ and a weight $Q: \Omega^m\to[0, \infty)$, define
	\[
	T(F_1, F_2, \dots, F_m):=\sum\limits_{\boldsymbol{\omega}\in\Omega^m}Q(\boldsymbol{\omega})\prod\limits_{i=1}^mF_i(\omega_i),
	\]
	where $\boldsymbol{\omega}=(\omega_1, \omega_2, \dots, \omega_m)$, $F_i: \Omega\to\mathbb{R}$, $1\leq i\leq m$. And define
	\[
	\mathcal{D}_j((F_i)_{i\neq j})(\omega):=\frac{1}{\mu(\omega)}\sum\limits_{(\omega_i)_{i\neq j}\in\Omega^{m-1}}Q(\omega_1, \omega_2, \dots, \omega_{j-1}, \omega, \omega_{j+1}, \dots, \omega_m)\prod\limits_{i\neq j}F_i(\omega_i).
	\]
	Clearly, $T(F_1, F_2, \dots, F_m)=\langle F_j, \mathcal{D}_j((F_i)_{i\neq j})\rangle_\mu$.
	
	Let $U:\Omega\to[1, \infty)$ and put $B_j=\mathcal{D}_j(U, \dots, U)$ for $1\leq j\leq m$. For $H\geq 1$, define
	\begin{equation}\label{eq: transference-truncated-tests}
		\mathcal{F}_H:=\{1, -1\}\cup\{\pm\frac{\min\{\mathcal{D}_j((F_i)_{i\neq j}), H\}}{H}: 1\leq j\leq m, 0\leq F_i\leq U (i\neq j)\}.
	\end{equation}
	For $F:\Omega\to\mathbb{R}$, set
	\[
	q_H(F):= \sup_{\varphi\in\mathcal{F}_H}\lvert\mathbb{E}_\mu[F\varphi]\rvert.
	\]
	For $\mathcal{F}=\mathcal{F}_H$, the approximation conclusion of Lemma~\ref{lem: transference} is $q_H(f-h)\leq\epsilon$.
	
	The following counting comparison is motivated by the relative counting lemma of Conlon, Fox, and Zhao \cite[Theorem~2.17 and Lemma~6.1]{CFZ}. Its proof combines telescoping with truncated dual functions, adapting the convolution and capping arguments of Conlon and Gowers \cite[Lemma~3.3 and Definition~3.4]{ConlonGowers} to a weighted finite space.
	
	\begin{lemma}\label{lem: error term}
		For fixed $\epsilon_1, \epsilon_2, \dots, \epsilon_m\geq 0$, let $f_i, h_i: \Omega\to[0, \infty)$ satisfy
		\[
		0\leq f_i\leq U, \qquad 0\leq h_i\leq 1, \qquad q_H(f_i-h_i)\leq\epsilon_i
		\]
		where $1\leq i\leq m$. Then
		\[
		\lvert T(f_1, f_2, \dots, f_m)-T(h_1, h_2, \dots, h_m)\rvert\leq H\sum\limits_{i=1}^m\epsilon_i+\sum\limits_{i=1}^m\mathbb{E}_\mu[U(B_i-H)_+].
		\]
	\end{lemma}
	
	\begin{proof}
		We have
		\begin{align*}
			&T(f_1, f_2, \dots, f_m)-T(h_1, h_2, \dots, h_m)\\
			&=\sum\limits_{i=1}^m[T(h_1, h_2, \dots, h_{i-1}, f_i, f_{i+1}, \dots, f_m)-T(h_1, h_2,  \dots, h_{i-1}, h_i, f_{i+1}, \dots, f_m)]\\
			&=\sum\limits_{i=1}^m\langle f_i-h_i, \mathcal{D}_i(h_1, \dots, h_{i-1}, f_{i+1}, \dots, f_m)\rangle_\mu.
		\end{align*}
		Since $0\leq h_i\leq 1\leq U$,
		\[
		0\leq\mathcal{D}_i(h_1, \dots, h_{i-1}, f_{i+1}, \dots, f_m)\leq B_i, \qquad \lvert f_i-h_i\rvert\leq U.
		\]
		Thus
		\begin{align*}
			&\lvert\langle f_i-h_i, \mathcal{D}_i(h_1, \dots, h_{i-1}, f_{i+1}, \dots, f_m)\rangle_\mu\rvert\\
			&\leq H\lvert\langle f_i-h_i, \frac{\min\{\mathcal{D}_i(h_1, \dots, h_{i-1}, f_{i+1}, \dots, f_m), H\}}{H}\rangle_\mu\rvert+\mathbb{E}_\mu[U(B_i-H)_+]\\
			&\leq H\epsilon_i+\mathbb{E}_\mu[U(B_i-H)_+].
		\end{align*}
		Summing over $1\leq i\leq m$ gives the stated bound.
	\end{proof}
	
	\section{Word configurations}\label{sec: word configurations}
	
	Let $r\geq 2$ and $v\geq 1$ be integers. Write $I=\{0, \dots, r-1\}$ for the index alphabet and $I^v$ for the set of ordered words of length $v$. For $s\geq 2$, let
	\[
	\Delta_{s-1}=\{(y_0, \dots, y_{s-1})\in[0,1]^s: \sum_{u=0}^{s-1}y_u=1\}.
	\]
	On $\Delta_{s-1}$, use the free coordinates $y_0, \dots, y_{s-2}$, with $y_{s-1}=1-\sum_{u=0}^{s-2}y_u$. In these coordinates,
	\[
	\text{Unif}(\Delta_{s-1})(dy)=(s-1)!\prod_{u=0}^{s-2}dy_u.
	\]
	
	\begin{definition}\label{def: equal-slices}
		For $x=(x_1, \dots, x_v)\in I^v$ and a letter-probability vector $\boldsymbol{\pi}=(\pi_u)_{u\in I}\in\Delta_{r-1}$, use the conditional word mass
		\[
		\Pr(x\mid\boldsymbol{\pi})=\prod_{i=1}^v\pi_{x_i}.
		\]
		Fix $0< t\leq 1/(2(r+1))$ and put $\varepsilon=t/(10r)$. Define the equal-slices probability and its truncated version by
		\[
		\begin{aligned}
			m_\text{es}^{(v)}(x)
			&:=\mathbb{E}_{\boldsymbol{\pi}\sim\text{Unif}(\Delta_{r-1})}[\prod_{i=1}^v\pi_{x_i}],\\
			m_\varepsilon^{(v)}(x)&:= \mathbb{E}_{\boldsymbol{\pi}\sim\text{Unif}(\Delta_{r-1})}[\prod_{i=1}^v\pi_{x_i}\mid\min_{u\in I}\pi_u\geq\varepsilon].
		\end{aligned}
		\]
	\end{definition}
	For $u\in I$, let $n_u(x)=\lvert\{i: x_i=u\}\rvert$. The Dirichlet integral \cite[Section~1.1]{DirichletFKG} gives
	\[
	m_{es}^{(v)}(x)=\frac{(r-1)!\prod_{u\in I}n_u(x)!}{(v+r-1)!}.
	\]
	For a count vector $(n_u)_{u\in I}$ with $n_u\in\mathbb{Z}_{\geq 0}$ and $\sum_{u\in I}n_u=v$, the corresponding slice is
	\[
	\{x\in I^v:n_u(x)=n_u\;\text{for every}\; u\in I\}.
	\]
	Its cardinality is $v!/\prod_{u\in I}n_u!$, and
	\[
	m_\text{es}^{(v)}(\{x\in I^v: n_u(x)=n_u\;\text{for every}\; u\in I\})=\frac{v!}{\prod_{u\in I}n_u!}\frac{(r-1)!\prod_{u\in I}n_u!}{(v+r-1)!}=\binom{v+r-1}{r-1}^{-1}.
	\]
	Thus one may equivalently sample a count vector uniformly and then sample a word uniformly from its slice. See \cite[Section~3]{DHJ}.
	
	The region $\pi_u\geq\varepsilon$ is a translate of $(1-r\varepsilon)\Delta_{r-1}$. Its relative volume is $(1-r\varepsilon)^{r-1}\geq 1/2$, so
	\[
	\varepsilon^v\leq m_\varepsilon^{(v)}(x)\leq\frac{m_{es}^{(v)}(x)}{(1-r\varepsilon)^{r-1}}\leq 2m_{es}^{(v)}(x).
	\]
	
	\begin{definition}\label{def: sigema}
		A template is a word $\sigma=(\sigma_1, \dots, \sigma_v)\in(I\cup\{*\})^v$, where $*$ is a wildcard. It generates the ordered tuple $\mathbf{x}=(x_j)_{j\in I}\in(I^v)^r$ by setting
		\[
		x_{j, i}=
		\begin{cases}
			\sigma_i,&\sigma_i\in I,\\
			j,&\sigma_i=*.
		\end{cases}
		\]
		Index the entries of $\boldsymbol{\pi}'\in\Delta_r$ by $I\cup\{*\}$. For a template $\sigma=(\sigma_1, \dots, \sigma_v)\in(I\cup\{*\})^v$, use
		\[
		\Pr(\sigma\mid\boldsymbol{\pi}')=\prod_{i=1}^v\pi'_{\sigma_i},\qquad\mathcal{U}_t:= \{\boldsymbol{\pi}'\in\Delta_r:\min_{b\in I\cup\{*\}}\pi'_b\geq t\}.
		\]
	\end{definition}
	The allowed columns of a generated tuple are
	\[
	\mathcal{R}:= \{(u, \l\dots, u): u\in I\}\cup\{(0, \dots, r-1)\}.
	\]
	For a generated tuple $\mathbf{x}=(x_j)_{j\in I}$, let $\sigma$ be its unique generating template. Define its two masses by
	\[
	\begin{aligned}
		Q_{\text{es}}^{(v)}(\mathbf{x})&:=\mathbb{E}_{\boldsymbol{\pi}'\sim\text{Unif}(\Delta_r)}[\prod_{i=1}^v\pi'_{\sigma_i}],\\
		Q_t^{(v)}(\mathbf{x})&:=\mathbb{E}_{\boldsymbol{\pi}'\sim\text{Unif}\mathcal{U}_t)}[\prod_{i=1}^v\pi'_{\sigma_i}].
	\end{aligned}
	\]
	Their common support in $(I^v)^r$ is
	\[
	\text{supp}Q_{\text{es}}^{(v)}=\text{supp}Q_t^{(v)}=\{\mathbf{x}\in (I^v)^r: (x_{j, i})_{j\in I}\in\mathcal{R}\;\text{for}\; 1\leq i\leq v\}.
	\]
	The uniqueness follows from $r\geq 2$, since the wildcard column $(0, \dots, r-1)$ is distinct from each constant column. A uniform vector on $\mathcal{U}_t$ can be obtained from a uniform vector $\boldsymbol{z}$ on $\Delta_r$ by setting
	\[
	\pi_b'=t+(1-(r+1)t)z_b,
	\]
	where $b\in I\cup\{*\}$. This affine map scales $r$-dimensional volume by $(1-(r+1)t)^r$. In particular,
	\[
	\Pr_{\boldsymbol{\pi}'\sim\text{Unif}(\Delta_r)}(\boldsymbol{\pi}'\notin\mathcal{U}_t)=1-(1-(r+1)t)^r\leq r(r+1)t.
	\]
	
	\begin{lemma}\label{lem: rho}
		For $j\in I$, let $\rho_j^{(v)}(x)=\Pr_{\mathbf{x}\sim Q_t^{(v)}}(x_j=x)$. Then for every $j\in I$ and $x\in I^v$,
		\[
		\rho_j^{(v)}(x)\leq r2^{r-1}m_\varepsilon^{(v)}(x).
		\]
	\end{lemma}
	
	\begin{proof}
		Fix $j\in I$. Throughout the proof, $u$ ranges over $I$. Conditional on $\boldsymbol{\pi}'$, the letters of $x_j$ are independent with probability vector $\boldsymbol{\pi}^{(j)}$ given by
		\[
		\pi_u^{(j)}=\pi'_u\quad(u\neq j),\qquad\pi_j^{(j)}=\pi'_j+\pi'_*.
		\]
		Consequently,
		\[
		\rho_j^{(v)}(x)
		=\mathbb{E}_{\boldsymbol{\pi}'\sim\text{Unif}(\mathcal{U}_t)}[\prod_{i=1}^v\pi_{x_i}^{(j)}].
		\]
		Write
		\[
		\pi_b'=t+(1-(r+1)t)z_b\qquad (b\in I\cup\{*\}),
		\]
		where $\boldsymbol{z}$ is uniform on $\Delta_r$. We have
		\[
		\begin{aligned}
			\pi_u^{(j)}
			&=t+(1-(r+1)t)z_u
			&& (u\neq j),\\
			\pi_j^{(j)}
			&=\pi_j'+\pi_*'
			=2t+(1-(r+1)t)(1-\sum_{u\neq j}z_u).
		\end{aligned}
		\]
		Use $(z_u)_{u\neq j}$ and $z_*$ as free coordinates on $\Delta_r$, so that $z_j=1-\sum_{u\neq j}z_u-z_*$. The joint density in these coordinates is $r!$. For fixed
		$(z_u)_{u\neq j}$, the product $\prod_{i=1}^v\pi_{x_i}^{(j)}$ is constant as a function of $z_*$. Integrating over
		$0\leq z_*\leq 1-\sum_{u\neq j}z_u$ gives
		\[
		\begin{aligned}
			\rho_j^{(v)}(x)
			&=r!\int_{\substack{z_u\geq 0\ (u\neq j)\\
					\sum_{u\neq j}z_u\leq 1}}
			(1-\sum_{u\neq j}z_u)
			\prod_{i=1}^v\pi_{x_i}^{(j)}\prod_{u\neq j}dz_u\\
			&\leq r!\int_{\substack{z_u\geq 0\ (u\neq j)\\
					\sum_{u\neq j}z_u\leq 1}}
			\prod_{i=1}^v\pi_{x_i}^{(j)}\prod_{u\neq j}dz_u.
		\end{aligned}
		\]
		
		Now change variables to
		\[
		\pi_u=t+(1-(r+1)t)z_u\quad(u\neq j),\qquad\pi_j=1-\sum_{u\neq j}\pi_u.
		\]
		The coordinate volume elements satisfy
		\[
		\prod_{u\neq j}dz_u=\frac{1}{(1-(r+1)t)^{r-1}}\prod_{u\neq j}d\pi_u.
		\]
		The image of the integration region is the set of $\boldsymbol{\pi}\in\Delta_{r-1}$ satisfying $\pi_u\geq t$ for
		$u\neq j$ and $\pi_j\geq 2t$. Since $\varepsilon\leq t$ and the integrand is nonnegative, we obtain
		\[
		\begin{aligned}
			\rho_j^{(v)}(x)
			&\leq\frac{r!}{(1-(r+1)t)^{r-1}}\int_{\substack{\boldsymbol{\pi}\in\Delta_{r-1}\\
					\pi_u\geq t\; (u\neq j),\\
					\pi_j\geq 2t}}
			\prod_{i=1}^v\pi_{x_i}\prod_{u\neq j}d\pi_u\\
			&\leq\frac{r!}{(1-(r+1)t)^{r-1}}\int_{\substack{\boldsymbol{\pi}\in\Delta_{r-1}\\
					\pi_u\geq\varepsilon\; (u\in I)}}
			\prod_{i=1}^v\pi_{x_i}\prod_{u\neq j}d\pi_u.
		\end{aligned}
		\]
		
		In the same free coordinates $(\pi_u)_{u\neq j}$, the region $\pi_u\ge\varepsilon$ for every $u\in I$ has volume $(1-r\varepsilon)^{r-1}/(r-1)!$. Hence
		\[
		m_\varepsilon^{(v)}(x)
		=\frac{(r-1)!}{(1-r\varepsilon)^{r-1}}
		\int_{\substack{\boldsymbol{\pi}\in\Delta_{r-1}\\
				\pi_u\geq\varepsilon\; (u\in I)}}
		\prod_{i=1}^v\pi_{x_i}\prod_{u\neq j}d\pi_u.
		\]
		Substituting this identity into the upper bound gives
		\[
		\begin{aligned}
			\rho_j^{(v)}(x)
			&\leq\frac{r!}{(1-(r+1)t)^{r-1}}\frac{(1-r\varepsilon)^{r-1}}{(r-1)!}m_\varepsilon^{(v)}(x)\\
			&=r(\frac{1-r\varepsilon}{1-(r+1)t})^{r-1}m_\varepsilon^{(v)}(x)\\
			&\leq r2^{r-1}m_\varepsilon^{(v)}(x).
		\end{aligned}
		\]
		The last inequality uses $1-r\varepsilon\leq 1$ and
		$1-(r+1)t\geq\frac{1}{2}$.
	\end{proof}
	
	Use $g, a, D_{g, a}$ from Section~\ref{sec: introduction}. The allowed blocks of width $h$ and their values are given by the bijection
	\[
	D_{g, a}^{h}\to\mathcal{B}_h(D_{g, a}),\qquad(d_{h-1}, \dots, d_0)\mapsto\sum_{i=0}^{h-1}d_ig^i.
	\]
	For a fixed width $h$, the digits in $D_{g, a}^h$ are indexed from the units digit $d_0$ through $d_{h-1}$.
	
	\begin{lemma}\label{lem: W-trick}
		Suppose that $a_0+ud\in\mathcal{B}_h(D_{g, a})$ for every $u\in I$, with $d>0$. For every positive integer $W$, there are integers $a_*$, $d_*$ with $d_*>0$ and $W\mid d_*$ such that
		\[
		a_*+ud_*\in\mathcal{B}_{h_*}(D_{g, a})\quad(u\in I),\qquad h_*=h\lceil\log_2(W+1)\rceil.
		\]
	\end{lemma}
	
	\begin{proof}
		Put $m=\lceil\log_2(W+1)\rceil$. The $2^m$ integers $\sum_{l=0}^{m-1}e_lg^{hl}$, with $e_l\in\{0, 1\}$, are distinct by uniqueness of base-$g^h$ expansions. Since $2^m> W$, two of the integers are congruent modulo $W$. Taking their positive difference gives
		\[
		\sum_{l=0}^{m-1}e'_lg^{hl}\in W\mathbb{Z}_{> 0},\qquad e'_l\in\{-1, 0, 1\}.
		\]
		Set
		\[
		d_*:= d\sum_{l=0}^{m-1}e'_lg^{hl},\qquad a_*:= \sum_{l=0}^{m-1}(a_0+(r-1)d\mathbf{1}_{\{e'_l=-1\}})g^{hl}.
		\]
		Then $d_*>0$, $W\mid d_*$, and
		\[
		a_*+ud_*=\sum_{l=0}^{m-1}[a_0+d((r-1)\mathbf{1}_{\{e'_l=-1\}}+ue'_l)]g^{hl}\qquad(u\in I).
		\]
		The index $(r-1)\mathbf{1}_{\{e'_l=-1\}}+ue'_l$ equals $u$, $0$, or $r-1-u$ according as $e'_l=1, 0, -1$. Each bracketed value therefore represents an allowed block of width $h$. The displayed sum concatenates $m$ such blocks. 
	\end{proof}
	
	For both the prime theorem and
	Proposition~\ref{prop: integer}, we need an initial progression of length $r=(g-1)\beta(g)$ in
	$\mathcal{B}_h(D_{g, a})$ for some $h$.
	
	If $g=3$, then $r=2$, and the two elements of $D_{g, a}$ give the required progression with $h=1$. Suppose now that $g\geq 4$. Put $b=\beta(g)$, choose $K\geq 1$ with $b\mid g^K$, and set $q=g^K/b$. Such a choice is possible because $\rad(b)\mid g$. Walker and Walker use this common difference in their construction for the excluded digit $g-1$~\cite[Proposition~5]{WW}. To accommodate an arbitrary excluded digit $a$, we choose the initial term digit by digit.
	
	Start with $c^{(0)}=0$. For $0\leq i< K$, choose
	\[
	u_i\in\{0, \dots, g-1\}\setminus\{(a-\lfloor\frac{c^{(i)}+jq}{g^i}\rfloor)\mod g: 0\leq j< b\},\qquad c^{(i+1)}=c^{(i)}+u_ig^i.
	\]
	At most $b< g$ digits are excluded at each step. For every $0\leq j< b$, the digit in position $i$ becomes
	\[
	\lfloor\frac{c^{(i+1)}+jq}{g^i}\rfloor\mod g=(\lfloor\frac{c^{(i)}+jq}{g^i}\rfloor+u_i)\mod g\neq a,
	\]
	and the lower digits are unchanged. Let $c$ be the least nonnegative residue of $c^{(K)}$ modulo $q$. Since $g^K=bq$,
	\[
	\{c+jq: 0\leq j< b\}=\{(c^{(K)}+jq)\mod g^K: 0\leq j< b\}\subseteq\mathcal{B}_K(D_{g, a}).
	\]
	Choose $u\in\{0, \dots, g-2\}$ such that $u, u+1\in D_{g, a}$. At most two values of $u$ are excluded, and $g-1> 2$. Put $a_{\text{hi}}=ug+a+1$. For $0\leq i\leq g-2$, the width-two expansion of $a_{\text{hi}}+i$ has its high digit in $\{u, u+1\}$ and its units digit equal to $(a+1+i)\mod g$. Both digits are allowed. It follows that
	\[
	(a_{\text{hi}}g^K+c)+jq=(a_{\text{hi}}+\lfloor j/b\rfloor)g^K+c+(j\mod b)q\in\mathcal{B}_{K+2}(D_{g, a})\qquad(0\leq j< (g-1)b).
	\]
	This gives the required initial progression.
	
	For the prime model, we now return to the ranges of $g$ and $a$ in Theorem~\ref{thm: main} and Remark~\ref{rem: 9}. Fix an initial progression as in Lemma~\ref{lem: W-trick}, taking the one just
	constructed in the application to the main theorem. For a small-prime threshold $w$, apply the lemma with
	\[
	W=\prod_{\substack{p\leq w\\p\nmid g}}p,\qquad M=\prod_{\substack{p\mid d_*\\p\nmid g}}p,\qquad B=\rad(g)M=\rad(gd_*),
	\]
	where both products are over primes and $M,B$ are formed after choosing $d_*$. Thus $W\mid M\mid d_*$, $\gcd(M, g)=1$, and every prime at most $w$ divides $B$. The value of the width-$h_*$ block assigned to $u$ is specified by
	\[
	I\to\mathcal{B}_{h_*}(D_{g, a}),\qquad u\mapsto a_*+u d_* .
	\] 
	We fix the blocks and moduli before letting the integer digit length $k$ tend to infinity.
	
	Number digit positions from the units position $0$. Set
	\[
	v=\lfloor k^{1/4}\rfloor,\qquad s_k=h_*+\lceil(\log k)^2\rceil,\qquad\mathcal{J}_k=\{1, \dots, k-h_*-1\}.
	\]
	The separated start tuples form the set
	\[
	\mathfrak{J}_k:= \{J=(j_1, \dots, j_v)\in\mathcal{J}_k^v: \lvert j_i-j_{i'}\rvert\geq s_k\;\text{for}\; 1\leq i< i'\leq v\}.
	\]
	For all sufficiently large $k$, $vs_k=o(k)$ gives
	\[
	(1+(i-1)s_k)_{i=1}^{v}\in\mathfrak{J}_k.
	\]
	For $J\in\mathfrak{J}_k$, the $i$-th active block uses the positions $\{j_i, \dots, j_i+h_*-1\}$, and the free interior positions are
	\[
	F_J:= \{1, \dots, k-2\}\setminus\bigcup_{i=1}^v\{j_i, \dots, j_i+h_*-1\},\qquad\lvert F_J\rvert=k-2-vh_* .
	\]
	
	\begin{definition}\label{def: lamuda}
		Set
		\[
		D_{\text{head}}:= D_{g, a}\setminus\{0\},\qquad D_{\text{unit}}:= \{b\in D_{g, a}: \gcd(b, g)=1\}.
		\]
		Draw $J, d_{k-1}, d_0$ first and then the digits indexed by $F_J$ according to the laws
		\[
		\begin{aligned}
			(J, d_{k-1}, d_0)&\sim\text{Unif}(\mathfrak{J}_k)\times\text{Unif}(D_{\text{head}})\times\text{Unif}(D_{\text{unit}}),\\
			(d_s)_{s\in F_J}\mid(J, d_{k-1}, d_0)&\sim\text{Unif}(D_{g, a}^{F_J}).
		\end{aligned}
		\]
		Before imposing coprimality with $M$, define
		\[
		\mathcal{C}:= d_{k-1}g^{k-1}+d_0+a_*\sum_{i=1}^vg^{j_i}+\sum_{s\in F_J}d_sg^s.
		\]
		For fixed admissible $J, d_{k-1}, d_0$, write
		\[
		p_J:= \Pr(\gcd(\mathcal{C}, M)=1\mid J, d_{k-1}, d_0),
		\]
		with the dependence on the two fixed digits suppressed. Lemma~\ref{lem: count} shows that this conditioning event has positive probability for every such choice when $k$ is sufficiently large. For such $k$, draw $C$ from the law of $\mathcal{C}$ conditional on $\gcd(\mathcal{C}, M)=1$, with $J, d_{k-1}, d_0$ fixed. Thus for $c\in\mathbb{Z}$,
		\[
		\Pr(C=c\mid J, d_{k-1}, d_0)=\frac{\Pr(\mathcal{C}=c\mid J, d_{k-1}, d_0)\mathbf{1}_{\{\gcd(c, M)=1\}}}{p_J}.
		\]
		The label is $\lambda=(J, d_{k-1}, d_0, C)$. For $(J, d_{k-1}, d_0)\in\mathfrak{J}_k\times D_{\text{head}}\times D_{\text{unit}}$, its point mass is
		\[
		L_k(\{(J, d_{k-1}, d_0, c)\})=\frac{\Pr(C=c\mid J, d_{k-1}, d_0)}{\lvert\mathfrak{J}_k\rvert\lvert D_{\text{head}}\rvert\lvert D_{\text{unit}}\rvert}.
		\]
		Labels with any of the first three entries outside the prescribed
		sets have mass zero.
	\end{definition}
	
	\begin{definition}\label{def: Q}
		Define the sets of labels and labelled words by
		\[
		\Lambda_k:= \text{supp}L_k=\{\lambda: L_k(\{\lambda\})> 0\},\qquad\Omega_k:= \Lambda_k\times I^v.
		\]
		For $(\lambda, x)\in\Omega_k$, with $\lambda=(J, d_{k-1}, d_0, C)$ and $x=(x_1, \dots, x_v)$, define
		\[
		n_\lambda(x):= C+d_*\sum_{i=1}^vx_ig^{j_i},\qquad\mu_k(\lambda, x):= L_k(\{\lambda\})m_\varepsilon^{(v)}(x).
		\]
		For $(\lambda_j, x_j)_{j\in I}\in\Omega_k^r$, define the labelled law by
		\[
		\mathbf{Q}_k((\lambda_j, x_j)_{j\in I}):=
		\begin{cases}
			L_k(\{\lambda\})Q_t^{(v)}((x_j)_{j\in I}),&\lambda_0=\dots=\lambda_{r-1}=\lambda,\\
			0,&\text{otherwise}.
		\end{cases}
		\]
	\end{definition}
	The $i$-th active block of $n_\lambda(x)$ has value $a_*+d_* x_i$. This follows because the blocks are disjoint and each substituted value lies in $[0,g^{h_*})$. Hence $n_\lambda(x)\in\mathcal{A}_{g,a}\cap[g^{k-1},g^k)$. Reading the active blocks recovers the letters $x_i$, so $n_\lambda$ is injective for fixed $\lambda$. Moreover,
	\[
	n_\lambda(x)\equiv C\mod M,\qquad n_\lambda(x)\equiv d_0\mod g,\qquad\gcd(n_\lambda(x), B)=1.
	\]
	The first two congruences follow from $M\mid d_*$ and $j_i\geq 1$, respectively.
	
	For a tuple generated by a template $\sigma$, we have $x_{j, i}-x_{0, i}=j\mathbf{1}_{\{\sigma_i=*\}}$. Therefore
	\begin{equation}\label{eq: labelled-word-progression}
		n_\lambda(x_j)=n_\lambda(x_0)+jd_*\sum_{\substack{1\leq i\leq v\\ \sigma_i=*}}g^{j_i}\qquad (j\in I).
	\end{equation}
	The common difference is positive exactly when the template contains a wildcard. Under $\mathbf{Q}_k$, the probability of a zero common difference is
	\begin{equation}\label{eq: degenerate-template-probability}
		\Pr_{\mathbf{Q}_k}(\sigma\in I^v)=\mathbb{E}_{\pi'\sim\text{Unif}(\mathcal{U}_t)}[(1-\pi'_*)^v]\leq (1-t)^v.
	\end{equation}
	Finally, Lemma~\ref{lem: rho} gives the marginal bound
	\[
	\Pr_{\mathbf{Q}_k}((\lambda_j, x_j)=(\lambda, x))=L_k(\{\lambda\})\rho_j^{(v)}(x)\leq r2^{r-1}\mu_k(\lambda, x).
	\]
	Taking $m=r$ and $Q=\mathbf{Q}_k$ in Section~\ref{sec: transference principle}, the count of functions $F_j:\Omega_k\to\mathbb{R}$ is
	\[
	T(F_0, \dots, F_{r-1})=\mathbb{E}_{\lambda\sim L_k}\mathbb{E}_{\mathbf{x}\sim Q_t^{(v)}}[\prod_{j\in I}F_j(\lambda,x_j)].
	\]
	For the integer problem, we use an unconditioned version of the preceding construction for every $g\geq 3$.
	
	Choose the blocks $a_*+ud_*$, $u\in I$, directly from a fixed initial progression constructed above, without imposing divisibility conditions, and form the separated block positions as before.
	
	Define the label law $L_k^{\text{int}}$ as in Definition~\ref{def: lamuda}, except that the units digit is chosen uniformly from $D_{g, a}$ and no conditioning on $\gcd(C, M)=1$ is imposed.
	
	Write
	\[
	\Lambda_k^{\text{int}}=\text{supp}L_k^{\text{int}},\qquad\Omega_k^{\text{int}}=\Lambda_k^{\text{int}}\times I^v.
	\]
	The integer reference measure is
	\[
	\mu_k^{\text{int}}=L_k^{\text{int}}\times m_\varepsilon^{(v)}.
	\]
	Define the labelled configuration law $\mathbf{Q}_k^{\text{int}}$ and the corresponding count $T^{\text{int}}$ by the same formulas as in Definition~\ref{def: Q}, using $L_k^{\text{int}}$ in place of $L_k$.
	
	The digit-block embedding and the identities concerning the common difference and the mass of configurations without wildcards remain valid.
	
	\section{The dense input and the main term}\label{sec: the dense input and the main term}
	We use the construction of Section ~\ref{sec: word configurations}, with $v=\lfloor k^{1/4}\rfloor$. In estimates as $k\to\infty$, the base $g$, the excluded digit $a$, the block width $h_*$, the moduli $M, B$, and the template parameter $t$ are fixed.
	
	Use the leading-digit set $D_{\text{head}}$ and the units-digit set $D_{\text{unit}}$ from Definition~\ref{def: lamuda}. Define the random integer $Y$ and its digit law by
	\[
	\begin{aligned}
		Y&:=\sum_{i=0}^{k-1}Y_i g^i,\\
		(Y_{k-1}, Y_0,(Y_i)_{1\leq i\leq k-2})&\sim\text{Unif}(D_{\text{head}})\times\text{Unif}(D_{\text{unit}})\times\text{Unif}(D_{g,a}^{k-2}).
	\end{aligned}
	\] 
	Thus $Y$ is uniform on the allowed $k$-digit integers coprime to $g$. Write
	\[
	\mathcal{A}_k^B=\{n\in\mathcal{A}_{g, a}\cap[g^{k-1}, g^k): \gcd(n, B)=1\}.
	\]
	Since $B=\rad(g)M$ and $\gcd(g, M)=1$, the conditional law of $Y$ given $\gcd(Y, M)=1$ is uniform on $\mathcal{A}_k^B$.
	
	\begin{lemma}\label{lem: count}
		There is a constant $c>0$ such that
		\begin{align*}
			p_J&=\frac{\varphi(M)}{M}+O(e^{-ck}),\\
			\Pr(\gcd(Y, M)=1)&=\frac{\varphi(M)}{M}+O(e^{-ck}).
		\end{align*}
		The first estimate is uniform over all choices of $J, d_{k-1}, d_0$ in Definition~\ref{def: lamuda}. In particular, the conditioning event in that definition has positive probability for every such choice when $k$ is sufficiently large.
	\end{lemma}
	
	\begin{proof}
		The assertion is immediate for $M=1$, so suppose $M>1 $. Set
		\[
		\tau=\frac{1}{2}(1+\max_{1\leq b< M}\lvert\frac{1}{g-1}\sum_{d\in D_{g, a}}e(bd/M)\rvert).
		\]
		Since $D_{g, a}$ contains two consecutive digits, the corresponding phases are distinct for every $1\leq b< M$. Thus $\tau\in(0, 1)$.
		
		Let $S\subseteq\{1, \dots, k-2\}$ with $\lvert S\rvert\geq k/2$, and consider
		\[
		Z=b_0+\sum_{s\in S}Z_sg^s,
		\]
		where $b_0\in\mathbb{Z}$ is fixed and the $Z_s$ are independent and uniform on $D_{g, a}$. For $1\leq\ell< M$, the residue $\ell g^s$ is nonzero modulo $M$ since $\gcd(g, M)=1$. Consequently,
		\[
		\lvert\mathbb{E}e(\ell Z/M)\rvert=\lvert\prod_{s\in S}\frac{1}{g-1}\sum_{d\in D_{g, a}}e(\ell dg^s/M)\rvert\leq\tau^{\lvert S\rvert}\leq e^{-ck},\qquad c=-\frac{1}{2}\log\tau> 0.
		\]
		For every residue $b$ modulo $M$, Fourier inversion gives
		\[
		\Pr(Z\equiv b\mod M)=\frac{1}{M}\sum_{\ell=0}^{M-1}e(-\ell b/M)\mathbb{E}e(\ell Z/M)=\frac{1}{M}+O(e^{-ck}).
		\]
		Summing over the residues coprime to $M$ gives
		\[
		\Pr(\gcd(Z, M)=1)=\frac{\varphi(M)}{M}+O(e^{-ck}),
		\]
		uniformly in $b_0$ and $S$.
		
		For $\mathcal{C}$, fix $J, d_{k-1}, d_0$ and take $S$ to be the set of free positions. Then $\lvert S\rvert=k-2-vh_*\geq k/2$ for sufficiently large $k$, so the estimate gives the asserted formula for $p_J$. For $Y$, condition on $Y_{k-1}, Y_0$ and take $S=\{1, \dots, k-2\}$. The same estimate holds uniformly in the two end digits. Averaging over them gives the asserted formula for $\Pr(\gcd(Y, M)=1)$.
	\end{proof}
	
	Counting the possible digit strings for $Y$, we obtain
	\[
	\lvert\mathcal{A}_k^B\rvert=\lvert D_{\text{head}}\rvert\lvert D_{\text{unit}}\rvert(g-1)^{k-2}\Pr(\gcd(Y, M)=1).
	\]
	Moreover,
	\[
	\frac{B}{\varphi(B)}=\frac{g}{\varphi(g)}\frac{M}{\varphi(M)}.
	\]
	Consequently, Lemma~\ref{lem: count} gives
	\begin{equation}\label{eq: normalized-digit-count}
		\frac{B\lvert\mathcal{A}_k^B\rvert}{\varphi(B)}=\frac{g\lvert D_{\text{head}}\rvert\lvert D_{\text{unit}}\rvert}{\varphi(g)}(g-1)^{k-2}(1+O(e^{-ck})).
	\end{equation}
	
	\begin{lemma}\label{lem: central set}
		For a $k$-digit integer $n$, the value of its width-$h_*$ block
		starting at $j$ is
		\[
		b_j(n):= \lfloor\frac{n}{g^j}\rfloor-g^{h_*}\lfloor\frac{n}{g^{j+h_*}}\rfloor\qquad (j\in\mathcal{J}_k).
		\] 
		For each allowed block value $b\in\mathcal{B}_{h_*}(D_{g, a})$, put
		\[
		N_b(n)=\#\{j\in\mathcal{J}_k: b_j(n)=b\}.
		\]
		Set $R_k=h_*\sqrt{2k\log k}$ and define
		\[
		\mathcal{G}_k=\{n\in\mathcal{A}_k^B: \lvert N_b(n)-\lvert\mathcal{J}_k\rvert(g-1)^{-h_*}\rvert\leq R_k\;\text{for every}\; b\in\mathcal{B}_{h_*}(D_{g, a})\}.
		\]
		Then, for all sufficiently large $k$,
		\[
		\frac{\lvert\mathcal{A}_k^B\setminus\mathcal{G}_k\rvert}{\lvert\mathcal{A}_k^B\rvert}=O(k^{-4}).
		\]
		Moreover, uniformly for $x\in I^v$ and $n\in\mathcal{G}_k$,
		\[
		\lvert\mathcal{A}_k^B\rvert\Pr_{\lambda\sim L_k}(n_\lambda(x)=n)=1+O(v\sqrt{\frac{\log k}{k}}+\frac{s_kv^2}{k}+e^{-ck})=1+o(1),
		\]
		where $c>0$ is as in Lemma~\ref{lem: count}.
	\end{lemma}
	
	\begin{proof}
		We adapt the random-coordinate argument of \cite[Lemma~6.3]{DHJ} to the separated digit blocks of Section~\ref{sec: word configurations}.
		
		Every block starting at a position $j\in\mathcal{J}_k$ lies among the interior digits of $Y$. These digits are independent and uniform on $D_{g, a}$. Thus, for each allowed block value $b$,
		\[
		\Pr(b_j(Y)=b)=(g-1)^{-h_*},\qquad\mathbb{E}N_b(Y)=\lvert\mathcal{J}_k\rvert(g-1)^{-h_*}.
		\]
		Changing one interior digit affects at most $h_*$ blocks, and hence changes $N_b(Y)$ by at most $h_*$. \cite[Lemma~(1.2)]{McDiarmid} gives
		\[
		\begin{aligned}
			\Pr(\lvert N_b(Y)-\mathbb{E}N_b(Y)\rvert> R_k)
			&\leq 2\exp(-\frac{2R_k^2}{(k-2)h_*^2})\\
			&=2\exp(-\frac{4k\log k}{k-2})\leq 2k^{-4}.
		\end{aligned}
		\]
		There are $(g-1)^{h_*}$ allowed block values. Given $\gcd(Y, M)=1$, the integer $Y$ is uniform on $\mathcal{A}_k^B$, so $Y\notin\mathcal{G}_k$ precisely when at least one block count violates the defining bound. A union bound therefore gives
		\[
		\begin{aligned}
			\frac{\lvert\mathcal{A}_k^B\setminus\mathcal{G}_k\rvert}{\lvert\mathcal{A}_k^B\rvert}
			&=\Pr(Y\notin\mathcal{G}_k\mid\gcd(Y, M)=1)\\
			&\leq\frac{2(g-1)^{h_*}k^{-4}}{\Pr(\gcd(Y, M)=1)}=O(k^{-4}),
		\end{aligned}
		\]
		where the last estimate follows from Lemma~\ref{lem: count}.
		
		Fix $n\in\mathcal{G}_k$ and $x=(x_1, \dots, x_v)\in I^v$. For each $1\leq i\leq v$, the set of starting positions that match the block required by $x_i$ is
		\[
		A_i(n, x)=\{j\in\mathcal{J}_k: b_j(n)=a_*+d_*x_i\}.
		\]
		Since $a_*+d_*x_i$ is an allowed block value, the definition of $\mathcal{G}_k$ gives
		\[
		\lvert A_i(n,x)\rvert=\lvert\mathcal{J}_k\rvert(g-1)^{-h_*}+O(R_k).
		\]
		Using $\lvert\mathcal{J}_k\rvert=k-h_*-1$ and the definition of $R_k$, we obtain
		\[
		\frac{\lvert A_i(n,x)\rvert}{\lvert\mathcal{J}_k\rvert(g-1)^{-h_*}}=1+O(\sqrt{\frac{\log k}{k}}).
		\]
		In particular, $\min_i\lvert A_i(n,x)\rvert\gg k$ for sufficiently large $k$, uniformly in $n$ and $x$.
		
		Use the random tuple $J'$ and the matching event $E$ defined by
		\[
		J'=(j_1', \dots, j_v')\sim\text{Unif}(\mathcal{J}_k^v),\qquad E:= \bigcap_{i=1}^v\{j_i'\in A_i(n, x)\}.
		\]
		By independence,
		\[
		\begin{aligned}
			\Pr(E)&=\prod_{i=1}^v\frac{\lvert A_i(n, x)\rvert}{\lvert\mathcal{J}_k\rvert}\\
			&=(g-1)^{-vh_*}\exp(\sum_{i=1}^v\log\frac{\lvert A_i(n, x)\rvert}{\lvert\mathcal{J}_k\rvert(g-1)^{-h_*}})\\
			&=(g-1)^{-vh_*}(1+O(v\sqrt{\frac{\log k}{k}})),
		\end{aligned}
		\]
		because the sum in the exponent is $O(v\sqrt{\log k/k})=o(1)$.
		
		Conditional on $E$, the entries $j'_i$ remain independent, with $j'_i$ uniform on $A_i(n, x)$. Indeed, for $(q_1, \dots, q_v)\in\mathcal{J}_k^v$,
		\[
		\Pr(J'=(q_1, \dots, q_v)\mid E)=\prod_{i=1}^v \frac{\mathbf{1}_{A_i(n, x)}(q_i)}{\lvert A_i(n, x)\rvert}.
		\]
		For any fixed position, at most $2s_k-1$ positions are at distance less than $s_k$ from it. Applying a union bound over pairs of entries, we get
		\[
		\begin{aligned}
			\Pr(J'\notin\mathfrak{J}_k)&\leq\binom{v}{2}\frac{2s_k-1}{\lvert\mathcal{J}_k\rvert}=O(\frac{s_kv^2}{k}),\\
			\Pr(J'\notin\mathfrak{J}_k\mid E)&\leq\binom{v}{2}\frac{2s_k-1}{\min_i\lvert A_i(n, x)\rvert}=O(\frac{s_kv^2}{k}).
		\end{aligned}
		\]
		Since $s_kv^2/k=o(1)$, the two probabilities of separation are both $1+O(s_kv^2/k)$. The law of $J'$ conditional on $J'\in\mathfrak{J}_k$ is uniform on $\mathfrak{J}_k$. Therefore
		\[
		\begin{aligned}
			&\Pr_{J\sim\text{Unif}(\mathfrak{J}_k)}(j_i\in A_i(n, x)\;\text{ for every}\; i)\\
			&=\Pr(E\mid J'\in\mathfrak{J}_k)=\Pr(E)\frac{\Pr(J'\in\mathfrak{J}_k\mid E)}{\Pr(J'\in\mathfrak{J}_k)}\\
			&=(g-1)^{-vh_*}(1+O(v\sqrt{\frac{\log k}{k}}+\frac{s_kv^2}{k})).
		\end{aligned}
		\]
		For a fixed $J\in\mathfrak{J}_k$, the embedding can produce $n$ only if $j_i\in A_i(n, x)$ for every $i$. When these matches hold, replacing those blocks of $n$ by blocks of value $a_*$ gives the unique possible value of $C$
		\[
		C=n-d_*\sum_{i=1}^vx_ig^{j_i}.
		\]
		The leading digit $d_{k-1}(n)$, the units digit $d_0(n)$, and the digits in $F_J$ agree for $C$ and $n$. Also, $M\mid d_*$ gives $C\equiv n\mod M$. Since $n\in\mathcal{A}_k^B$, this implies $\gcd(C, M)=1$.
		
		For the prescribed leading and units digits, the probability of choosing the required free digits before conditioning is $(g-1)^{-(k-2-vh_*)}$. Conditioning divides this probability by $p_J$ from Definition~\ref{def: lamuda}, evaluated at $d_{k-1}=d_{k-1}(n)$ and $d_0=d_0(n)$. Averaging over $J$ and accounting for the choices of the two end digits gives
		\[
		\Pr_{\lambda\sim L_k}(n_\lambda(x)=n)=\frac{(g-1)^{-(k-2-vh_*)}}{\lvert D_{\text{head}}\rvert\lvert D_{\text{unit}}\rvert}\mathbb{E}_{J\sim\text{Unif}(\mathfrak{J}_k)}[\frac{1}{p_J}\prod_{i=1}^v\mathbf{1}_{A_i(n, x)}(j_i)].
		\]
		Multiplying the preceding expression by $\lvert\mathcal{A}_k^B\rvert$ and
		substituting its counting formula gives
		\[
		\begin{aligned}
			\lvert\mathcal{A}_k^B\rvert\Pr_{\lambda\sim L_k}(n_\lambda(x)=n)
			&=\frac{\lvert D_{\text{head}}\rvert\lvert D_{\text{unit}}\rvert(g-1)^{k-2}}{\lvert D_{\text{head}}\rvert\lvert D_{\text{unit}}\rvert}(g-1)^{-(k-2-vh_*)}\\
			&\times\mathbb{E}_{J\sim\text{Unif}(\mathfrak{J}_k)}[\frac{\Pr(\gcd(Y ,M)=1)}{p_J}\prod_{i=1}^v\mathbf{1}_{A_i(n, x)}(j_i)]\\
			&=(g-1)^{vh_*}\mathbb{E}_{J\sim\text{Unif}(\mathfrak{J}_k)}[\frac{\Pr(\gcd(Y ,M)=1)}{p_J}\prod_{i=1}^v\mathbf{1}_{A_i(n, x)}(j_i)].
		\end{aligned}
		\]
		By Lemma~\ref{lem: count}, $p_J\geq\varphi(M)/(2M)$ for large $k$, uniformly in $J$ and the prescribed digits. Thus
		\[
		\frac{\Pr(\gcd(Y, M)=1)}{p_J}=1+\frac{\Pr(\gcd(Y, M)=1)-p_J}{p_J}=1+O(e^{-ck}).
		\]
		Using this uniform estimate in the average of the nonnegative
		indicator product, and then applying the matching estimate, gives
		\[
		\begin{aligned}
			\lvert\mathcal{A}_k^B\rvert\Pr_{\lambda\sim L_k}(n_\lambda(x)=n)
			&=(g-1)^{vh_*}(1+O(e^{-ck}))\Pr_{J\sim\text{Unif}(\mathfrak{J}_k)}(j_i\in A_i(n, x)\;\text{for all}\; i)\\
			&=1+O(v\sqrt{\frac{\log k}{k}}+\frac{s_kv^2}{k}+e^{-ck}).
		\end{aligned}
		\]
		All three errors tend to zero, uniformly in $n\in\mathcal{G}_k$ and $x\in I^v$.
	\end{proof}
	
	For the integer model, put
	\[
	\mathcal{A}_k=\mathcal{A}_{g, a}\cap[g^{k-1}, g^k).
	\]
	Define $\mathcal{G}_k^{\text{int}}$ by the block-count inequalities in Lemma~\ref{lem: central set}, with $\mathcal{A}_k^B$ replaced by $\mathcal{A}_k$, using the block parameters of the integer model.
	
	Since the interior digits of a uniformly chosen element of $\mathcal{A}_k$ are independent and uniform on $D_{g, a}$, the concentration argument in Lemma~\ref{lem: central set} gives
	\[
	\frac{\lvert\mathcal{A}_k\setminus\mathcal{G}_k^{\text{int}}\rvert}{\lvert\mathcal{A}_k\rvert}=O(k^{-4}).
	\]
	
	For $n\in\mathcal{G}_k^{\text{int}}$ and $x\in I^v$, use the matching sets $A_i(n, x)$ defined in the proof of Lemma~\ref{lem: central set}. As before, for a uniformly chosen separated tuple $J$,
	\[
	\Pr_J(j_i\in A_i(n, x)\;\text{for all}\; i)=(g-1)^{-vh_*}(1+O(v\sqrt{\frac{\log k}{k}}+\frac{s_kv^2}{k})).
	\]
	
	There is no coprimality conditioning in the integer
	model. Since
	\[
	\lvert\mathcal{A}_k\rvert=\lvert D_{\text{head}}\rvert(g-1)^{k-1},
	\]
	the probability of choosing the required remaining digits, once all active blocks match, is
	\[
	\frac{1}{\lvert D_{\text{head}}\rvert(g-1)^{k-1-vh_*}}.
	\]
	It follows that
	\[
	\lvert\mathcal{A}_k\rvert\Pr_{\lambda\sim L_k^{\text{int}}}(n_\lambda(x)=n)=(g-1)^{vh_*}\Pr_J(j_i\in A_i(n, x)\;\text{for all}\; i)=1+o(1),
	\]
	uniformly for $x\in I^v$ and
	$n\in\mathcal{G}_k^{\text{int}}$.
	
	For positive integers $n$, define the prime weight
	\[
	u_k(n)=\frac{\varphi(B)}{B}(\log n)\mathbf{1}_{\mathbb{P}}(n).
	\]
	
	\begin{proposition}\label{prop: mean}
		Let $A\subseteq\mathcal{P}_{g, a}$ and suppose that $\bar{d}_{\mathcal{P}_{g, a}}(A)> 0$. There exist constants $\eta_0> 0$ and $0< \delta_0\leq 1$, depending only on $g, a, \bar{d}_{\mathcal{P}_{g, a}}(A)$, such that the set of digit lengths
		\[
		\mathcal{K}_A=\{k\geq 1: \lvert A\cap[g^{k-1}, g^k)\rvert\geq\eta_0\frac{(g-1)^k}{k}\}
		\]
		is infinite. For every fixed choice of the construction parameters in Section~\ref{sec: word configurations}, all sufficiently large $k\in\mathcal{K}_A$ satisfy
		\[
		\mathbb{E}_{\mu_k}[u_k(n_\lambda(x))1_A(n_\lambda(x))]\geq\delta_0.
		\]
	\end{proposition}
	
	\begin{proof}
		For $g\geq 10$, the fixed-width prime count follows from \cite[Theorem~1]{Karwatowski}. For $g=9$ and $a\in\{0, 8\}$, it follows from \cite[Theorem~1]{KarwatowskiBaseNine}. In both cases, as $K\to\infty$,
		\[
		\lvert\mathcal{B}_K(D_{g, a})\cap\mathbb{P}\rvert\asymp_{g, a}\frac{(g-1)^K}{K}.
		\]
		
		When $a\neq 0$, padding with leading zeros identifies the positive elements of $\mathcal{B}_K(D_{g, a})$ with $\mathcal{A}_{g, a}\cap[1, g^K)$. When $a=0$, $\mathcal{B}_j(D_{g, 0})$ consists of the allowed integers of exactly $j$ digits. In this case we sum the fixed-width counts over $1\leq j\leq K$, using
		\[
		\sum_{j=1}^{K}\frac{(g-1)^j}{j}\leq\frac{(g-1)^{\lfloor K/2\rfloor+1}}{g-2}+\frac{2(g-1)^{K+1}}{K(g-2)}\ll_g\frac{(g-1)^K}{K}.
		\]
		The last layer supplies the lower bound when $a=0$. In either case,
		\[
		\lvert\mathcal{P}_{g, a}\cap[1, g^K)\rvert\asymp_{g, a}\frac{(g-1)^K}{K}.
		\]
		Choose $c_->0$ so that this count is at least $c_-(g-1)^K/K$ for sufficiently large $K$. By the definition of $\bar{d}_{\mathcal{P}_{g, a}}(A)$, there are integers $X_m\to\infty$ with
		\[
		\lvert A\cap[1, X_m]\rvert\geq\frac{\bar{d}_{\mathcal{P}_{g, a}}(A)}{2}\lvert\mathcal{P}_{g, a}\cap[1, X_m]\rvert.
		\]
		Let $K_m$ be the digit length of $X_m$, so $g^{K_m-1}\leq X_m< g^{K_m}$. For all sufficiently large $m$,
		\[
		\begin{aligned}
			\sum_{j=1}^{K_m}\lvert A\cap[g^{j-1}, g^j)\rvert
			&\geq\frac{\bar{d}_{\mathcal{P}_{g, a}}(A)}{2}\rvert\mathcal{P}_{g, a}\cap[1, g^{K_m-1})\rvert\\
			&\geq\frac{\bar{d}_{\mathcal{P}_{g, a}}(A)c_-}{2(g-1)}\frac{(g-1)^{K_m}}{K_m}.
		\end{aligned}
		\]
		Choose $C_g>0$ with
		\[
		\sum_{j=1}^K\frac{(g-1)^j}{j}\leq C_g\, \frac{(g-1)^K}{K}\qquad (K\in\mathbb{Z}_{\geq 1}),
		\]
		and take
		\[
		\eta_0=\frac{\bar{d}_{\mathcal{P}_{g, a}}(A)c_-}{4(g-1)C_g}.
		\]
		If $\mathcal{K}_A$ were finite, summing over $j\leq K$ would give
		\[
		\sum_{j=1}^{K}\lvert A\cap[g^{j-1}, g^j)\rvert\leq O(1)+\eta_0C_g\frac{(g-1)^K}{K}=O(1)+\frac{\bar{d}_{\mathcal{P}_{g, a}}(A)c_-}{4(g-1)}\frac{(g-1)^K}{K}.
		\]
		Taking $K=K_m$ contradicts the preceding lower bound as $m\to\infty$. Hence $\mathcal{K}_A$ is infinite.
		
		For sufficiently large $k$, every prime in $A\cap[g^{k-1}, g^k)$ is greater than $B$ and belongs to $\mathcal{A}_k^B$. By Lemma~\ref{lem: central set} and $\sum_{x\in I^v}m_\varepsilon^{(v)}(x)=1$,
		\[
		\begin{aligned}
			&\mathbb{E}_{\mu_k}[u_k(n_\lambda(x))\mathbf{1}_A(n_\lambda(x))]\\
			&=\sum_{x\in I^v}m_\varepsilon^{(v)}(x)\sum_{p\in A\cap[g^{k-1}, g^k)}\frac{\varphi(B)}{B}(\log p)\Pr_{\lambda\sim L_k}(n_\lambda(x)=p)\\
			&\geq(1-o(1))\frac{\varphi(B)}{B\lvert\mathcal{A}_k^B\rvert}\sum_{p\in A\cap\mathcal{G}_k}\log p.
		\end{aligned}
		\]
		The contribution to the normalized logarithmic sum from the omitted primes is bounded by
		\[
		\frac{\varphi(B)}{B\lvert\mathcal{A}_k^B\rvert}\sum_{p\in A\cap(\mathcal{A}_k^B\setminus\mathcal{G}_k)}\log p\leq k\log g\frac{\lvert\mathcal{A}_k^B\setminus\mathcal{G}_k\rvert}{\lvert\mathcal{A}_k^B\rvert}=O(k^{-3}).
		\]
		For $k\in\mathcal{K}_A$ with $k\geq 2$,
		\[
		\sum_{p\in A\cap[g^{k-1}, g^k)}\log p\geq (k-1)\log g\eta_0\frac{(g-1)^k}{k}\geq\frac{\eta_0\log g}{2}(g-1)^k.
		\]
		Subtract the contribution of the omitted primes, and substitute the lower bound for the full logarithmic sum. For $k\in\mathcal{K}_A$, this gives
		\[
		\begin{aligned}
			\mathbb{E}_{\mu_k}[u_k(n_\lambda(x))\mathbf{1}_A(n_\lambda(x))]
			&\geq(1-o(1))\frac{\varphi(B)}{B\lvert\mathcal{A}_k^B\rvert}\sum_{p\in A\cap[g^{k-1}, g^k)}\log p-O(k^{-3})\\
			&\geq(1-o(1))\frac{\varphi(B)}{B\lvert\mathcal{A}_k^B\rvert}\frac{\eta_0\log g}{2}(g-1)^k-O(k^{-3})\\
			&=(1-o(1))\frac{\eta_0\log g}{2}(g-1)^k\frac{\varphi(g)(1+O(e^{-ck}))}{g\lvert D_{\text{head}}\rvert\lvert D_{\text{unit}}\rvert(g-1)^{k-2}}-O(k^{-3})\\
			&=(1-o(1))\frac{\eta_0\varphi(g)(g-1)^2\log g}{2g\lvert D_{\text{head}}\rvert\lvert D_{\text{unit}}\rvert}-O(k^{-3}).
		\end{aligned}
		\]
		The third line follows from \eqref{eq: normalized-digit-count}. We may therefore take
		\[
		\delta_0=\min\{1, \frac{\eta_0\varphi(g)(g-1)^2\log g}{4g\lvert D_{\text{head}}\rvert\lvert D_{\text{unit}}\rvert}\}.
		\]
		This constant is determined by $g, a, \bar{d}_{\mathcal{P}_{g, a}}(A)$ before the construction parameters are chosen.
	\end{proof}
	
	\begin{proposition}\label{prop: dense problem}
		Let $r\geq 2$ and $0< \delta\leq 1$. There exist $\xi> 0$, $t_0> 0$, and a positive integer $v_0$, depending only on $r$ and $\delta$, such that whenever $0< t\leq t_0$ and $v\geq v_0$, every $F:\Omega_k\to[0, 1]$ satisfies
		\[
		\mathbb{E}_{\mu_k}F\geq\delta\Longrightarrow T(F, \dots, F)\geq\xi.
		\]
		Here $\mu_k$ and $T$ are defined as in Definition~\ref{def: Q}, with $L_k$ allowed to be any probability law on a finite label set and $\Lambda_k=\text{supp}L_k$.
	\end{proposition}
	
	\begin{proof}
		The set of labels with word average at least $\delta/2$ is
		\[
		G=\{\lambda\in\Lambda_k: \sum_{x\in I^v}m_\varepsilon^{(v)}(x)F(\lambda,x)\geq\frac{\delta}{2}\}.
		\]
		Since $0\leq F\leq 1$,
		\[
		\delta\leq\mathbb{E}_{\mu_k}F\leq L_k(G)+\frac{\delta}{2}(1-L_k(G)),\qquad L_k(G)\geq\frac{\delta}{2-\delta}\geq\frac{\delta}{2}.
		\]
		For each $\lambda\in G$, define the set of words
		\[
		E_\lambda=\{x\in I^v:F(\lambda,x)\geq\delta/4\}.
		\]
		Splitting the word average over $E_\lambda$ and its complement gives
		\[
		\frac{\delta}{2}\leq m_\varepsilon^{(v)}(E_\lambda)+\frac{\delta}{4}(1-m_\varepsilon^{(v)}(E_\lambda)),\qquad m_\varepsilon^{(v)}(E_\lambda)\geq\frac{\delta}{4-\delta}\geq\frac{\delta}{4}.
		\]
		By the comparison $m_\varepsilon^{(v)}\leq 2m_{\text{es}}^{(v)}$ from Section~\ref{sec: word configurations},
		\[
		m_{\text{es}}^{(v)}(E_\lambda)\geq\frac{\delta}{8}.
		\]
		\cite[Theorem~3.8]{DHJ} gives constants $\theta\in(0, 1]$ and $v_0$, depending only on $r, \delta$, such that for $v\geq v_0$ the equal-slices mass of combinatorial lines in $E_\lambda$ is at least $\theta$. The templates for these lines are sampled by the equal-slices law on $(I\cup\{*\})^v$ used to define $Q_{\text{es}}^{(v)}$. In particular,
		\[
		Q_{\text{es}}^{(v)}(E_\lambda^r)\geq\theta,
		\]
		where $E_\lambda^r$ is the set of ordered $r$-tuples whose words all belong to $E_\lambda$.
		
		Under the joint law in Definition~\ref{def: sigema} with $\boldsymbol{\pi}'\sim\text{Unif}(\Delta_r)$, we have
		\[
		Q_{\text{es}}^{(v)}(E_\lambda^r)=\Pr(\boldsymbol{\pi}'\in\mathcal{U}_t)Q_t^{(v)}(E_\lambda^r)+\Pr(\mathbf{x}\in E_\lambda^r,\boldsymbol{\pi}'\notin\mathcal{U}_t).
		\]
		Section~\ref{sec: word configurations} gives $\Pr(\boldsymbol{\pi}'\notin\mathcal{U}_t)\leq r(r+1)t$. Hence, with $t_0=\theta/(2r(r+1))$, we have for $0< t\leq t_0$
		\[
		Q_t^{(v)}(E_\lambda^r)\geq\frac{\theta-r(r+1)t}{(1-(r+1)t)^r}\geq\frac{\theta}{2}.
		\]
		For every $\lambda\in G$, it follows that
		\[
		\mathbb{E}_{\mathbf{x}\sim Q_t^{(v)}}\prod_{j\in I}F(\lambda, x_j)\geq(\frac{\delta}{4})^rQ_t^{(v)}(E_\lambda^r)\geq\frac{\theta}{2}(\frac{\delta}{4})^r.
		\]
		Finally, averaging over the common label gives
		\[
		\begin{aligned}
			T(F, \dots, F)&=\sum_{\lambda\in\Lambda_k}L_k(\{\lambda\})\mathbb{E}_{\mathbf{x}\sim Q_t^{(v)}}\prod_{j\in I}F(\lambda, x_j)\\
			&\geq L_k(G)\frac{\theta}{2}(\frac{\delta}{4})^r\geq\frac{\delta\theta}{4}(\frac{\delta}{4})^r.
		\end{aligned}
		\]
		We take $\xi=\frac{\delta\theta}{4}(\delta/4)^r$.
	\end{proof}
	
	\begin{proof}[Proof of the existence assertion of Proposition~\ref{prop: integer}]
		
		Since
		\[
		\lvert\mathcal{A}_k\rvert=\lvert D_{\text{head}}\rvert(g-1)^{k-1},
		\]
		the positive relative upper density of $A$ implies that there exists $\delta> 0$ such that
		\[
		\lvert A\cap\mathcal{A}_k\rvert\geq 2\delta\lvert\mathcal{A}_k\rvert
		\]
		for infinitely many $k$.
		
		Indeed, if the densities in the individual digit lengths tended to zero, then
		\[
		\lvert A\cap[1, g^k)\rvert=o((g-1)^k).
		\]
		Together with
		\[
		\lvert\mathcal{A}_{g, a}\cap[1, g^{k-1})\rvert\asymp_g(g-1)^{k-1},
		\]
		this would imply $\bar{d}_{\mathcal{A}_{g, a}}(A)=0$.
		
		Apply Proposition~\ref{prop: dense problem} with $r=(g-1)\beta(g)$ and $\delta$, and fix
		\[
		0< t\leq\min\{t_0, \frac{1}{2(r+1)}\},\qquad\varepsilon=\frac{t}{10r}.
		\]
		
		On the integer model, define
		\[
		F_A(\lambda, x)=1_A(n_\lambda(x)).
		\]
		By the unconditioned version of Lemma~\ref{lem: central set},
		\[
		\mathbb{E}_{\mu_k^{\text{int}}}F_A\geq(1-o(1))\frac{\lvert A\cap\mathcal{G}_k^{\text{int}}\rvert}{\lvert\mathcal{A}_k\rvert}\geq\delta
		\]
		for all sufficiently large $k$ among the infinitely many digit lengths above.
		
		Proposition~\ref{prop: dense problem} therefore gives
		\[
		T^{\text{int}}(F_A, \dots, F_A)\geq\xi.
		\]
		
		The mass of templates without wildcards is at most $(1-t)^v$. Since $0\leq F_A\leq 1$, their contribution to the preceding count is also at most $(1-t)^v$. Consequently,
		\[
		\mathbb{E}_{\lambda\sim L_k^{\text{int}}}\mathbb{E}_{\mathbf{x}\sim Q_t^{(v)}}[1_{\{\sigma\notin I^v\}}\prod_{j\in I}F_A(\lambda, x_j)]\geq\xi-(1-t)^v> 0
		\]
		for sufficiently large $k$.
		
		Hence there is a configuration with at least one wildcard for which all the integers $n_\lambda(x_j)$ belong to $A$. By the digit-block embedding,
		\[
		n_\lambda(x_j)=n_\lambda(x_0)+jd_*\sum_{\sigma_i=*}g^{j_i},\qquad j\in I.
		\]
		Its common difference is positive, and all its terms have exactly $k$ digits.
		
		Since there are infinitely many such digit lengths, the existence assertion follows.
	\end{proof}
	
	In the proof of Theorem~\ref{thm: main}, the normalized input has the form
	\[
	f(\lambda, x)=c_0u_k(n_\lambda(x))\mathbf{1}_A(n_\lambda(x)),
	\]
	where $c_0\in(0, 1]$ is a fixed normalization constant. For sufficiently large $k\in\mathcal{K}_A$, Proposition~\ref{prop: mean} gives $\mathbb{E}_{\mu_k}f\geq c_0\delta_0$. Put $\delta=c_0\delta_0$. For such $k$, if $0< t\leq t_0(r, \delta)$ and $v\geq v_0(r, \delta)$, Proposition~\ref{prop: dense problem} gives
	\[
	T(h, \dots, h)\geq\xi
	\]
	for every $h: \Omega_k\to[0, 1]$ with $\mathbb{E}_{\mu_k}h=\mathbb{E}_{\mu_k}f$.
	
	\section{Test functions and conditional copying}\label{sec: test function and conditional copying}
	
	For the word model, take $(\Omega, \mu, Q)=(\Omega_k, \mu_k, \mathbf{Q}_k)$ and $m=r$, with the positions indexed by $I$. Set
	\[
	U(\lambda, x):= 1+u_k(n_\lambda(x)).
	\]
	For $H\geq 1$, use the test family \eqref{eq: transference-truncated-tests} with this choice of $U$. Before truncation, repeated applications of Cauchy--Schwarz and conditional copying reduce the product correlations to higher-order correlations on copies of a common-root configuration. See \cite[Section~6]{TaoZiegler} for the corresponding strategy for polynomial
	progressions in the primes.
	
	\begin{lemma}\label{lem: common-root}
		Use the probabilities $\mu_k$ and $\mathbf{Q}_k$ of Definition~\ref{def: Q}, and take $m=r$ and $Q=\mathbf{Q}_k$ in Section~\ref{sec: transference principle}, indexing the roles by $I$. Fix a positive integer $s$ and root roles $b_1, \dots, b_s\in I$. For $1\leq\alpha\leq s$, branch $\alpha$ has words $\mathbf{x}_\alpha=(x_{\alpha,j})_{j\in I}$ with
		\[
		x_{\alpha, b_\alpha}=y,\qquad x_{\alpha, j}=z_{\alpha, j}\quad(j\neq b_\alpha).
		\]
		Here $y\in I^v$ is the shared root word, and $z_{\alpha, j}\in I^v$ is the leaf word of role $j$ in branch $\alpha$.
		Let $\rho_j^{(v)}$ be the role-$j$ word marginal of $Q_t^{(v)}$ from Lemma~\ref{lem: rho}. Set
		\[
		Z=\sum_{y\in I^v}m_\varepsilon^{(v)}(y)\prod_{\alpha=1}^s\frac{\rho_{b_\alpha}^{(v)}(y)}{m_\varepsilon^{(v)}(y)},\qquad P_0(z)=\frac{(m_\varepsilon^{(v)}(y))^{1-s}}{Z}\prod_{\alpha=1}^sQ_t^{(v)}(\mathbf{x}_\alpha),
		\]
		where $z=(y, (z_{\alpha,j})_{\alpha, j\neq b_\alpha})$ is the array of all the words. Then $0< Z\leq (r2^{r-1})^s$, and $P_0$ is a probability on these arrays. For real functions $F_{\text{root}}$ and $F_{\alpha, j}$ on $\Omega_k$, one has
		\begin{equation}\label{eq: common-root}
			\mathbb{E}_{\mu_k}[F_{\text{root}}\prod_{\alpha=1}^s \mathcal{D}_{b_\alpha}((F_{\alpha, j})_{j\neq b_\alpha})]=Z\mathbb{E}_{L_k\times P_0}[F_{\text{root}}(\lambda, y)\prod_{\alpha=1}^s\prod_{j\neq b_\alpha}F_{\alpha, j}(\lambda, z_{\alpha, j})].
		\end{equation}
	\end{lemma}
	
	\begin{proof}
		The common label $\lambda$ is the only label that contributes to the dual function at $(\lambda, y)$. Cancelling $L_k(\{\lambda\})$ between $\mathbf{Q}_k$ and $\mu_k$ gives
		\[
		\mathcal{D}_{b_\alpha}((F_{\alpha, j})_{j\neq b_\alpha})(\lambda, y) =\frac{1}{m_\varepsilon^{(v)}(y)}\sum_{(z_{\alpha, j})_{j\neq b_\alpha}\in(I^v)^{r-1}}Q_t^{(v)}(\mathbf{x}_\alpha)\prod_{j\neq b_\alpha}F_{\alpha, j}(\lambda, z_{\alpha, j}).
		\]
		The sum of $Q_t^{(v)}(\mathbf{x}_\alpha)$ over the leaves of branch $\alpha$ is $\rho_{b_\alpha}^{(v)}(y)> 0$, since the template with all constant columns given by $y$ has positive mass. Thus the total unnormalized mass is
		\[
		\sum_z(m_\varepsilon^{(v)}(y))^{1-s}\prod_{\alpha=1}^sQ_t^{(v)}(\mathbf{x}_\alpha)=\sum_{y\in I^v}(m_\varepsilon^{(v)}(y))^{1-s}\prod_{\alpha=1}^s\rho_{b_\alpha}^{(v)}(y)=Z.
		\]
		The marginal bound in Lemma~\ref{lem: rho} gives $0< Z\leq (r2^{r-1})^s$. Expanding all the leaf sums gives
		\[
		\begin{aligned}
			&\mathbb{E}_{\mu_k}[F_{\text{root}}\prod_{\alpha=1}^s\mathcal{D}_{b_\alpha}((F_{\alpha, j})_{j\neq b_\alpha})]\\
			&=\sum_{\lambda\in\Lambda_k}\sum_zL_k(\{\lambda\})(m_\varepsilon^{(v)}(y))^{1-s}\prod_{\alpha=1}^sQ_t^{(v)}(\mathbf{x}_\alpha)F_{\text{root}}(\lambda, y)\prod_{\alpha=1}^s\prod_{j\neq b_\alpha}F_{\alpha, j}(\lambda, z_{\alpha, j})\\
			&=Z\mathbb{E}_{L_k\times P_0}[F_{\text{root}}(\lambda, y)\prod_{\alpha=1}^s\prod_{j\neq b_\alpha}F_{\alpha, j}(\lambda, z_{\alpha, j})].
		\end{aligned}
		\]
	\end{proof}
	
	For the untruncated product tests, we take $F_{\text{root}}=\nu-1$, where $\nu$ is the majorant in Lemma~\ref{lem: transference}. By Lemma~\ref{lem: common-root}, the average in \eqref{eq: common-root} is over a complete sample $(\lambda, z)$ with law $L_k\times P_0$. Each leaf factor $F_{\alpha, j}(\lambda, z_{\alpha, j})$ depends on the label and the word at that leaf. In a copying round, we select a group of leaf coordinates and record the label together with the entire word at each selected coordinate. The words form an array indexed by those coordinates. We call this record the observation. The two complete samples drawn in the round share this observation.
	
	\begin{definition}\label{def: joining}
		Let $\mathcal{X}$ be a finite sample space with probability $P$, and let $O$ be the observation map on $\mathcal{X}$. Write $P(x)=P(\{x\})$ for $x\in\mathcal{X}$. For $o\in O(\mathcal{X})$, its probability is
		\[
		P(O=o):= \sum_{\substack{x\in\mathcal{X}\\O(x)=o}}P(x).
		\]
		For $P(O=o)> 0$, the conditional point mass is
		\[
		P(x\mid O=o):= \frac{P(x)\mathbf{1}_{\{O(x)=o\}}}{P(O=o)}.
		\]
		Draw a shared observation according to $P(O=o)$, then draw the two complete samples independently given this observation. Their joint law is
		\[
		(P\times_O P)(x, x'):= \sum_{\substack{o\in O(\mathcal{X})\\P(O=o)> 0}}P(O=o)P(x\mid O=o)P(x'\mid O=o).
		\]
		Equivalently,
		\[
		(P\times_O P)(x, x')=
		\begin{cases}
			\frac{P(x)P(x')}{P(O=O(x))},&O(x)=O(x'),\quad P(O=O(x))> 0,\\
			0,&\text{otherwise}.
		\end{cases}
		\]
		This is the finite relatively independent joining of $P$ with itself over $O$. See \cite[Section~3.1]{HostKra}.
	\end{definition}
	Let
	\[
	\begin{gathered}
		F_O: O(\mathcal{X})\to\mathbb{R},\qquad N: O(\mathcal{X})\to[0, \infty),\qquad F: \mathcal{X}\to\mathbb{R},\\
		\lvert F_O(o)\rvert\leq N(o)\qquad(o\in O(\mathcal{X})).
	\end{gathered}
	\]
	Let also $X\sim P$, in the joint expectation, take $(X, X')\sim P\times_OP$. Conditioning on $O(X)$ and applying Cauchy--Schwarz gives
	\begin{align}
		\lvert\mathbb{E}_P[F_O(O(X))F(X)]\rvert^2&=\lvert\mathbb{E}_P[F_O(O(X))\mathbb{E}_P[F(X)\mid O(X)]]\rvert^2\notag\\
		&\leq(\mathbb{E}_P[N(O(X))\lvert\mathbb{E}_P[F(X)\mid O(X)]\rvert])^2\notag\\
		&\leq\mathbb{E}_P[N(O(X))]\mathbb{E}_P[
		N(O(X))(\mathbb{E}_P[F(X)\mid O(X)])^2]\notag\\
		&=\mathbb{E}_P[N(O(X))]\mathbb{E}_{P\times_O P}[N(O(X))F(X)F(X')].\label{eq: cc-weighted-cs}
	\end{align}
	The last equality uses conditional independence and equality of the two
	conditional laws given the shared observation.
	
	The sample of Lemma~\ref{lem: common-root} forms layer $0$. The set of original leaf indices is
	\[
	\{(\alpha, j): 1\leq\alpha\leq s,j\in I\setminus\{b_\alpha\}\}.
	\]
	Fix an enumeration $(\{u_q, u_q'\})_{q=1}^{d}$ of the distinct unordered role pairs
	\[
	\{\{b_\alpha, j\}: 1\leq\alpha\leq s,j\in I\setminus\{b_\alpha\}\}.
	\]
	The round assigned to the original leaf $(\alpha, j)$ is defined by
	\[
	l(\alpha, j)=q \Longleftrightarrow\{b_\alpha, j\}=\{u_q, u_q'\}\qquad (1\leq q\leq d).
	\]
	In particular, $d\leq\binom{r}{2}$.
	
	For $0\leq l\leq d$, a path $\omega=(\omega_1, \dots, \omega_l)\in\{0, 1\}^{l}$ records the copy choice in each of the $l$ rounds. Use one root coordinate $V_{\omega}$ for each path, with
	\[
	V_\omega=V_{\omega'}\Longleftrightarrow\omega=\omega',\qquad V_{\alpha, b_\alpha, \omega}:= V_\omega\qquad(1\leq\alpha\leq s).
	\]
	For original leaf indices $(\alpha, j)$ and $(\alpha', j')$, put
	\[
	V_{\alpha, j, \omega}=V_{\alpha', j', \omega'}\Longleftrightarrow (\alpha, j)=(\alpha', j'),\omega_q=\omega'_q\;\text{for}\; q\in\{1, \dots, l\}\setminus\{l(\alpha, j)\}.
	\]
	The coordinate set at layer $l$ is the disjoint union
	\[
	\mathcal{V}_l:= \{V_\omega: \omega\in\{0, 1\}^l\}\sqcup\{V_{\alpha, j, \omega}: 1\leq\alpha\leq s,j\in I\setminus\{b_\alpha\},\omega\in\{0, 1\}^l\}.
	\]
	A complete sample $(\lambda, z)$ has $\lambda\in\Lambda_k$ and $z: \mathcal{V}_l\to I^v$. Its value $z(V)$ is the entire word at coordinate $V$. Distinct coordinates may carry the same word. At layer $0$, use $\{0, 1\}^0=\{()\}$ to index the original root and leaves.
	
	For round $1\leq l\leq d$, the selected coordinates at layer $l-1$ are
	\[
	\{V_{\alpha, j, \omega}: l(\alpha, j)=l,\omega\in\{0, 1\}^{l-1}\}.
	\]
	For $(\lambda, z)$ at layer $l-1$, define the word array and the complete observation by
	\[
	o_l(z):= (z(V_{\alpha, j, \omega}))_{l(\alpha, j)=l,\omega\in\{0, 1\}^{l-1}},\qquad O_l(\lambda, z):= (\lambda, o_l(z)).
	\]
	Apply Definition~\ref{def: joining} with $O=O_l$ to the law at layer $l-1$. In the two draws, append $b=0, 1$, respectively, to each old path. The two words agree at each selected coordinate. Identify the two copies of each such coordinate at layer $l$ by
	\[
	V_{\alpha, j, (\omega, 0)}=V_{\alpha, j, (\omega, 1)}\qquad (l(\alpha, j)=l,\omega\in\{0, 1\}^{l-1}).
	\]
	The coordinate rule keeps the earlier identifications inside each draw.
	The common label and the words at the resulting coordinates form a complete sample at layer $l$.
	
	For example, take $r=3$ and one branch rooted at role $0$, with $\{0, 1\}$ first and $\{0, 2\}$ second in the list. In round $1$, the two draws share the word at the role-$1$ leaf. The role-$2$ leaf has two coordinates at layer $1$, one for each first-round draw. Round $2$ records the words at both of these coordinates, together with the label. The layer-$2$ role arrays are
	\[
	(V_{(i, j)},V_{1, 1, (0, j)},V_{1, 2, (i, 0)}),\qquad i, j\in\{0, 1\}.
	\]
	The role-$1$ leaf coordinate depends only on the second bit, and the role-$2$ leaf coordinate depends only on the first bit. There are four roots and two copies of each original leaf. For the same branch, observing $\{0, 2\}$ before $\{0, 1\}$ gives the successive one-column supports of Bhangale, Khot, Liu, and Minzer~\cite[Section~6.1, Tables~1 and~2]{BKLM24},
	up to relabelling the copied coordinates.
	
	For a word assignment $z$, let $z_i(V)$ be the $i$-th letter of $z(V)$, and write $z_i: V\mapsto z_i(V)$ for the resulting column of letters. Let $\mathcal{R}\subseteq I^r$ be the set of constant and wildcard columns from Definition~\ref{def: sigema}. A column $\chi: \mathcal{V}_l\to I$ is legal if its restriction to every branch along every path is in $\mathcal{R}$. The set of legal columns is therefore
	\[
	\Sigma_l=\{\chi\in I^{\mathcal{V}_l}: (\chi(V_{\alpha, j, \omega}))_{j\in I}\in\mathcal{R}\;\text{for all}\; 1\leq\alpha\leq s,\omega\in\{0, 1\}^l\}.
	\]
	
	\begin{lemma}\label{lem: support}
		At layer $l$ the complete sample has law $L_k\times P_l$. For $l\geq 1$ and $b\in\{0, 1\}$, the restriction of $z: \mathcal{V}_l\to I^v$ to the $b$-th copy is $z^{(b)}: \mathcal{V}_{l-1}\to I^v$ given by
		\[
		\begin{aligned}
			z^{(b)}(V_\omega)&:= z(V_{(\omega, b)}),\\
			z^{(b)}(V_{\alpha, j, \omega})&:= z(V_{\alpha, j, (\omega, b)})\quad (1\leq\alpha\leq s, j\in I\setminus\{b_\alpha\}),
		\end{aligned}
		\qquad\omega\in\{0, 1\}^{l-1}.
		\] 
		For $l\geq 1$ the word probability satisfies
		\begin{equation}\label{eq: layer}
			P_l(z)=\frac{P_{l-1}(z^{(0)})P_{l-1}(z^{(1)})}{P_{l-1}(o_l=o_l(z^{(0)}))}
		\end{equation}
		when the denominator is positive, and $P_l(z)=0$ otherwise. For every $0\leq l\leq d$,
		\[
		P_l(z)> 0\quad\Longleftrightarrow\quad z_i\in\Sigma_l\quad(1\leq i\leq v).
		\]
		The root count and the number of copies of an original leaf are
		\[
		\begin{aligned}
			\lvert\{V_\omega:\omega\in\{0, 1\}^l\}\rvert&=2^l,\\
			\lvert\{V_{\alpha, j, \omega}: \omega\in\{0, 1\}^l\}\rvert
			&=\begin{cases}
				2^l,&l< l(\alpha, j),\\
				2^{l-1},&l\geq l(\alpha, j).
			\end{cases}
		\end{aligned}
		\]
	\end{lemma}
	
	\begin{proof}
		The initial law is $L_k\times P_0$ by the expansion above. At the next round, both samples have the same label and agree at each observed word. By the conditional copying rule, for an assignment $z$ with a positive shared-observation probability, the point mass of $(\lambda, z)$ in the new layer is
		\[
		\frac{L_k(\{\lambda\})^2P_{l-1}(z^{(0)})P_{l-1}(z^{(1)})}{L_k(\{\lambda\})P_{l-1}(o_l=o_l(z^{(0)}))}=L_k(\{\lambda\})P_l(z).
		\]
		The fraction gives the recursion for $P_l$ after cancelling the label mass. Its factorization gives the complete law $L_k\times P_l$ at layer $l$.
		
		For $l=0$, the word weight is positive exactly when every branch has a template, as $m_\varepsilon^{(v)}(y)> 0$ and each legal branch
		has probability at least $t^v$. For $l\geq 1$, \eqref{eq: layer} assigns positive mass exactly when both restrictions have positive mass. Each branch at layer $l$ belongs to one of the two previous copies, and the restrictions agree on their shared coordinates. By induction, positivity of both restrictions is equivalent to the column conditions in the conclusion. The counts follow by counting
		all paths for a root and all retained bits of the path for a leaf.
	\end{proof}
	
	\begin{lemma}\label{lem: copying-reduction}
		Fix the branches in the construction above. Let $F_{\text{root}}: \Omega_k\to\mathbb{R}$ and $0\leq F_{\alpha, j}\leq U$ for the original leaf indices $(\alpha, j)$. Let $N_s: \Omega_k\to[0, \infty)$ satisfy $N_s\geq U$ pointwise.
		
		For $0\leq l\leq d$, set
		\[
		\mathcal{Y}_l=\{V_\omega: \omega\in\{0, 1\}^l\},\qquad\mathcal{A}_l=\{V_{\alpha, j, \omega}: l(\alpha, j)\leq l, \omega\in\{0, 1\}^l\},
		\]
		where $(\alpha, j)$ ranges over the original leaf indices. Define
		\[
		J_l=\mathbb{E}_{\mathcal{L}_k\times P_l}[\prod_{V\in\mathcal{Y}_l}F_{\text{root}}(\lambda, z(V))\prod_{V\in\mathcal{A}_l}N_s(\lambda, z(V))\prod_{\substack{(\alpha, j)\\l(\alpha, j)> l}}\prod_{\omega\in\{0, 1\}^l}F_{\alpha, j}(\lambda, z(V_{\alpha, j, \omega}))].
		\]
		For $1\leq l\leq d$, let
		\[
		\mathcal{C}_l=\{V_{\alpha, j, \omega}: l(\alpha, j)=l,\omega\in\{0, 1\}^{l-1}\},\qquad N(O_l(\lambda, z))=\prod_{V\in\mathcal{C}_l}N_s(\lambda, z(V)).
		\]
		Let $Z$ be the normalizing constant in the common-root expansion. Then $ZJ_0$ equals the untruncated correlation with root factor $F_{\text{root}}$, and
		\begin{equation}\label{eq: copying-iteration}
			\lvert ZJ_0\rvert^{2^d}\leq Z^{2^d}J_d\prod_{l=1}^{d}(\mathbb{E}_{\mathcal{L}_k\times P_{l-1}}[N(O_l)])^{2^{d-l}}.
		\end{equation}
	\end{lemma}
	
	\begin{proof}
		The identity for $ZJ_0$ follows from the common-root expansion since $\mathcal{A}_0$ is empty. For $1\leq l\leq d$, let
		\[
		F_O(O_l(\lambda, z))=\prod_{\substack{(\alpha, j)\\l(\alpha, j)=l}}\prod_{\omega\in\{0, 1\}^{l-1}}F_{\alpha, j}(\lambda, z(V_{\alpha, j, \omega})).
		\]
		This product depends only on $O_l$ and satisfies $\lvert F_O(O_l)\rvert\leq N(O_l)$. At layer $l-1$, write the remaining factor as
		\[
		\begin{aligned}
			F(\lambda, z)=\prod_{V\in\mathcal{Y}_{l-1}}F_{\text{root}}(\lambda, z(V))\prod_{V\in\mathcal{A}_{l-1}}N_s(\lambda, z(V))\prod_{\substack{(\alpha, j)\\l(\alpha, j)> l}}\prod_{\omega\in\{0, 1\}^{l-1}}F_{\alpha, j}(\lambda, z(V_{\alpha, j, \omega})).
		\end{aligned}
		\]
		Then $J_{l-1}=\mathbb{E}_{\mathcal{L}_k\times P_{l-1}}[F_O(O_l)F]$. Given $O_l$, the two copies of $F$ are independent. In the joined sample the leaf coordinates observed in this round carry a single factor $N(O_l)$, and all remaining factors come from the two copies of $F$. It follows that
		\[
		J_l=\mathbb{E}_{\mathcal{L}_k\times P_{l-1}}[N(O_l)(\mathbb{E}_{\mathcal{L}_k\times P_{l-1}}[F\mid O_l])^2]\geq 0.
		\]
		Applying Cauchy--Schwarz with the weight $N(O_l)$ gives
		\[
		\lvert J_{l-1}\rvert^2\leq\mathbb{E}_{\mathcal{L}_k\times P_{l-1}}[N(O_l)]J_l.
		\]
		Iterating this inequality and multiplying by $Z^{2^d}$ gives \eqref{eq: copying-iteration}.
	\end{proof}
	
	The terminal correlation $J_d$ plays a role analogous to that of a Gowers uniformity quantity, but its underlying measure is determined by the configuration law and the successive observations. Inequality~\eqref{eq: copying-iteration} reduces the control of the original correlation to an estimate for $J_d$ together with moment bounds for the observation weights.
	
	\section{Fourier estimates}\label{sec: fourier estimates}
	
	Use the construction of Definitions~\ref{def: lamuda} and~\ref{def: Q}, with $g\geq 9$ and $X=g^k$. The background parameters of Section~\ref{sec: word configurations} are fixed as $k\to\infty$. Fix $J=(j_1, \dots, j_v)\in\mathfrak{J}_k$ and the leading and units digits $d_{k-1}, d_0$. We use the law of $\mathcal{C}$ before
	conditioning on coprimality with $M$. With $J,d_{k-1},d_0$ fixed, put
	\[
	\sigma_J(n):=\Pr(\mathcal C=n\mid J,d_{k-1},d_0)
	\qquad(n\in\mathbb Z).
	\]
	For $0\leq s< k$, let
	\[
	D^{(s)}:=
	\begin{cases}
		D_{g, a},&s\in F_J,\\
		\{d_s\},&s\notin F_J,
	\end{cases}
	\]
	where $d_s$ for $s\notin F_J$ is the prescribed digit of $\mathcal{C}$ at position $s$. Independence of the free digits gives
	\begin{equation}\label{eq: common-digit-product}
		\hat{\sigma}_J(\theta):= \sum_{n\in\mathbb{Z}}\sigma_J(n)e(n\theta)=\prod_{s=0}^{k-1}(\frac{1}{\lvert D^{(s)}\rvert}\sum_{d\in D^{(s)}}e(dg^s\theta)).
	\end{equation}
	Each factor has modulus at most $1$. 
	
	Put $\tau_g=\log g/(2\log(g-1))$ and
	$\eta_g=(\tau_g-1/2)/2> 0$.
	
	\begin{proposition}\label{prop: common-digit-fourier}
		For sufficiently large $k$, uniformly in $J, d_{k-1}, d_0$,
		\begin{equation}\label{eq: common-digit-large}
			\sup_{\gamma\in\mathbb{R}}\sum_{Q\leq q< 2Q}\sum_{\substack{0< b< q\\
					\gcd(b, q)=1}}\lvert\hat{\sigma}_J(\frac{b}{q}+\gamma)\rvert\ll_{g, h_*}Q^{1-2\eta_g}\qquad (2\leq Q\leq X^{1/10}).
		\end{equation}
		For $1< q\leq\exp((\log k)^4)$, $\gcd(q, g)=1$, and $\gcd(b, q)=1$, there is a constant $c_g> 0$ such that
		\begin{equation}\label{eq: common-digit-small}
			\lvert\hat{\sigma}_J(b/q)\rvert\ll_g\exp(-c_g\frac{k^{3/4}}{\log q}).
		\end{equation}
	\end{proposition}
	
	\begin{proof}
		For the normalized one-digit factor
		\[
		f_{g, a}(u):= \frac{1}{g-1}\lvert\sum_{d\in D_{g, a}} e(du)\rvert,
		\]
		we use the estimate
		\begin{equation}\label{eq: one-digit-mean-cvy}
			\sup_{u\in\mathbb{R}}\frac{1}{g}\sum_{b=0}^{g-1}f_{g, a}(\frac{b+u}{g})\leq g^{-\tau_g}.
		\end{equation}
		For $9\leq g\leq 111$, this is the $L=1$ estimate certified by interval arithmetic in \cite[(6.3)]{ChowVarjuYu} with exponent $\tau_g$, using $f_{g, g-1-a}=f_{g, a}$ by reflection of the digits. For $g\geq 112$ it follows from the bound $(5+\log(2g)+2/g)/(g-1)$ in the proof of \cite[Lemma~5.2]{ChowVarjuYu} and the comparison following that lemma.
		
		For $0\leq j\leq k$, let
		\[
		\Phi_j(\theta):= \prod_{s=0}^{j-1}(\frac{1}{\lvert D^{(s)}\rvert}\sum_{d\in D^{(s)}}e(dg^s\theta)),\qquad w_s(u):= \begin{cases}
			f_{g, a}(u),&s\in F_J,\\
			1,&s\notin F_J.
			\end{cases}
		\]
		The empty product is $1$. From \eqref{eq: common-digit-product},
		\[
		\lvert\hat{\sigma}_J(\theta)\rvert\leq\lvert\Phi_j(\theta)\rvert=\prod_{s=0}^{j-1}w_s(g^s\theta).
		\]
		For $0\leq t< j$, split the integral into intervals of length $1/g$ and substitute $u=g\theta-b$ in the $b$-th interval. Periodicity and \eqref{eq: one-digit-mean-cvy} give
		\begin{align*}
			\int_0^1\prod_{s=t}^{j-1}w_s(g^{s-t}\theta)\,d\theta&=\int_0^1[\frac{1}{g}\sum_{b=0}^{g-1}w_t(\frac{b+u}{g})]\prod_{s=t+1}^{j-1}w_s(g^{s-t-1}u)du\\
			&\leq g^{-\tau_g\mathbf{1}_{\{t\in F_J\}}}\int_0^1\prod_{s=t+1}^{j-1}w_s(g^{s-t-1}u)du.
		\end{align*}
		Each active block meeting $\{0, \dots, j-1\}$ starts there, and the distance between starts is at least $s_k$. Including the two prescribed end digits gives
		\[
		\lvert\{0, \dots, j-1\}\setminus F_J\rvert\leq h_*(1+j/s_k)+2.
		\]
		Iterating the integral inequality and using $s_k\to\infty$, we get
		\[
		\lVert\Phi_j\rVert_1\leq g^{-\tau_g\lvert F_J\cap\{0, \dots, j-1\}\rvert}\leq g^{\tau_g(h_*+2)}g^{-\tau_g(1-h_*/s_k)j}\ll_{g, h_*}g^{-(1/2+\eta_g)j}.
		\]	
		Here and below $\lVert\cdot\rVert_1$ is the integral of the modulus over one period.
		
		For \eqref{eq: common-digit-large}, take $j=\lfloor\log_gQ^2\rfloor$. Then $g^j\leq Q^2< g^{j+1}$ and $j\leq k/5$. Distinct reduced fractions in $(0, 1)$ with denominators in $[Q, 2Q)$ are separated modulo $1$ by more than $1/(4Q^2)$. This also holds after a common translation $\gamma$. For each translated frequency $\theta_0$, take the circle interval $I_{\theta_0}$ of length $1/(4Q^2)$ centered at $\theta_0$. These intervals have disjoint interiors. Averaging the fundamental theorem of calculus on these intervals gives
		\[
		\lvert\Phi_j(\theta_0)\rvert\leq 4Q^2\int_{I_{\theta_0}}\lvert\Phi_j(u)\rvert du+\int_{I_{\theta_0}}\lvert\Phi_j'(u)\rvert du.
		\]
		This is the rational sampling step of \cite[proof of Lemma~3.3]{LS}. Since $\Phi_j$ is a trigonometric polynomial of degree at most $g^j-1$, the $L^1$ Bernstein inequality \cite[Theorem~2.4]{QueffelecZarouf} gives
		\[
		\sum_{\theta_0}\lvert\Phi_j(\theta_0)\rvert\leq 4Q^2\lVert\Phi_j\rVert_1+\lVert\Phi_j'\rVert_1\leq(4Q^2+2\pi(g^j-1))\lVert\Phi_j\rVert_1.
		\]
		Combining this with $\lvert\hat{\sigma}_J(\theta_0)\rvert\leq\lvert\Phi_j(\theta_0)\rvert$ gives
		\[
		\sum_{\theta_0}\lvert\hat{\sigma}_J(\theta_0)\rvert\ll_{g, h_*}Q^2g^{-(1/2+\eta_g)j}\ll_{g, h_*}Q^{1-2\eta_g}.
		\]
		
		For \eqref{eq: common-digit-small}, take a longest interval of consecutive free positions, starting at $s_0$ and of length $L$. Since $F_J$ is a union of at most $v+1$ intervals,
		\[
		L\geq\frac{k-vh_*-2}{v+1}\gg k^{3/4},\qquad\exp((\log k)^4)< g^{L/3}
		\]
		for sufficiently large $k$. The frequency $bg^{s_0}/q$ has reduced denominator $q$ since $\gcd(q, g)=1$. The block of $L$ free digits contributes the modulus of the corresponding digit sum divided by $(g-1)^L$. Applying \cite[Lemma~5.4]{MaynardPoly} to the $L$ free digits at this frequency and using \eqref{eq: common-digit-product} for the other digits gives
		\[
		\lvert\hat{\sigma}_J(b/q)\rvert\leq\prod_{s=0}^{L-1}f_{g, a}(\frac{bg^{s_0+s}}q)\ll_g\exp(-c_g\frac{L}{\log q})\ll_g\exp(-c'_g\frac{k^{3/4}}{\log q}).
		\]
	\end{proof}
	
	Fix $m\geq 1$ and words $z(V_i)\in I^v$ at coordinates $V_1, \dots, V_m\in\mathcal{V}_l$. By Definition~\ref{def: Q},
	\[
	n_i=n_\lambda(z(V_i))=C+\beta_i,\qquad\beta_i=d_*\sum_{\iota=1}^{v}z_\iota(V_i)g^{j_\iota}\qquad(1\leq i\leq m).
	\]
	Here $z_\iota(V_i)$ is the $\iota$-th letter of $z(V_i)$. The shifts $\boldsymbol{\beta}=(\beta_1, \dots, \beta_m)$ are fixed when averaging over $C$. The estimates below allow any integer shifts, including repetitions.
	
	Let $R_i=X^{\vartheta_i}$, with fixed $\vartheta_i> 0$ satisfying
	\[
	2\sum_{i=1}^m\vartheta_i< 1/10,\qquad\prod_{i=1}^m R_i^2< X^{1/10}.
	\]
	Use the fixed modulus $B=\rad(g)M$ from Section~\ref{sec: word configurations}.
	For real coefficient functions $c_i:\mathbb{N}\to\mathbb{R}$ satisfying $\sup_{i, d}\lvert c_i(d)\rvert\leq A_0$ with $A_0\geq 1$ fixed, set, for $n\in\mathbb{Z}$,
	\begin{equation}\label{eq: bounded-divisor-product}
		F(n):= \prod_{i=1}^m(\sum_{\substack{d\mid n+\beta_i, d\leq R_i\\
				\gcd(d, B)=1, d\; {\text{squarefree}}}}c_i(d))^2 .
	\end{equation}
	
	\begin{lemma}\label{lem:merged-divisor-frequencies}
		There is a finite expansion
		\begin{equation}\label{eq: merged-divisor-expansion}
			F(n)=\sum_{\substack{1\leq q\leq\prod_iR_i^2\\
					\gcd(q, B)=1}}\sum_{\substack{0\leq b< q\\
					\gcd(b, q)=1}}\Gamma(b/q)e(bn/q).
		\end{equation}
		The coefficients $\Gamma(b/q)$ are given explicitly in \eqref{eq: merged-divisor-coefficient} below. Writing $\omega(q)$ for the number of distinct prime factors of $q$, we have
		\begin{equation}\label{eq: merged-divisor-bound}
			\lvert\Gamma(b/q)\rvert\ll_{m, A_0}\frac{(4^m-1)^{\omega(q)}}{q}(\log X)^{4^m-1}.
		\end{equation}
	\end{lemma}
	
	\begin{proof}
		For $1\leq i\leq m$, let
		\[
		\mathcal{D}(R_i):= \{d\in\mathbb{Z}_{> 0}: d\leq R_i,\gcd(d, B)=1,p^2\nmid d\;\text{for every}\; p\in\mathbb{P}\}.
		\]
		Writing the divisibility condition as an indicator, we expand the $i$-th square in the definition of $F(n)$ as
		\[
		(\sum_{d_i\in\mathcal{D}(R_i)}c_i(d_i)\mathbf{1}_{\{d_i\mid n+\beta_i\}})^2=\sum_{d_i\in\mathcal{D}(R_i)}\sum_{d_i'\in\mathcal{D}(R_i)}c_i(d_i)c_i(d_i')\mathbf{1}_{\{d_i\mid n+\beta_i\}}\mathbf{1}_{\{d_i'\mid n+\beta_i\}}.
		\]
		Multiplying these expansions gives
		\[
		F(n)=\sum_{\substack{d_i, d_i'\in\mathcal{D}(R_i)\\
				1\leq i\leq m}}[\prod_{i=1}^mc_i(d_i)c_i(d_i')\mathbf{1}_{\{d_i\mid n+\beta_i\}}\mathbf{1}_{\{d_i'\mid n+\beta_i\}}],
		\]
		where $\boldsymbol{d}=(d_1, d'_1, \dots, d_m, d'_m)$ ranges over the ordered divisor tuples.
		
		For each tuple, put $\ell=\text{lcm}(d_1, d_1', \dots, d_m, d_m')$. Call the tuple compatible if, for every prime $p\mid\ell$ and every pair of indices $i, i'$,
		\[
		p\mid d_id_i',\quad p\mid d_{i'}d_{i'}'\quad\Longrightarrow\quad\beta_i\equiv\beta_{i'}\mod p.
		\]
		An incompatible tuple contributes zero. For a compatible tuple, the Chinese remainder theorem gives a unique integer $t_{\boldsymbol{d}}$ satisfying
		\[
		0\leq t_{\boldsymbol{d}}< \ell,\qquad t_{\boldsymbol{d}}\equiv-\beta_i\mod{\text{lcm}(d_i, d'_i)}\qquad(1\leq i\leq m).
		\]
		Additive character orthogonality gives
		\[
		\prod_{i=1}^m\mathbf{1}_{\{d_i\mid n+\beta_i\}}\mathbf{1}_{\{d_i'\mid n+\beta_i\}}=\mathbf{1}_{\{n\equiv t_{\boldsymbol{d}}\mod\ell\}}=\frac{1}{\ell}\sum_{u=0}^{\ell-1}e(-ut_{\boldsymbol{d}}/\ell)e(un/\ell).
		\]
		Substituting this identity gives
		\[
		F(n)=\sum_{\text{compatible tuples}}[\frac{1}{\ell}\prod_{i=1}^mc_i(d_i)c_i(d_i')\sum_{u=0}^{\ell-1}e(-ut_{\boldsymbol{d}}/\ell)e(un/\ell)].
		\]
		
		Fix a reduced fraction $b/q$ with $0\leq b< q$. Since $\gcd(b, q)=1$, for $0\leq u< \ell$ we have
		\[
		\frac{u}{\ell}=\frac{b}{q}\Longleftrightarrow qu=b\ell\Longleftrightarrow q\mid\ell\;\text{and}\; u=b\ell/q.
		\]
		Thus each compatible tuple with $q\mid\ell$ contributes exactly one term at frequency $b/q$. Collecting these terms gives
		\begin{equation}\label{eq: merged-divisor-coefficient}
			\Gamma(b/q)=\sum_{\substack{\text{compatible tuples}\\
					q\mid\ell}}[\frac{e(-bt_{\boldsymbol{d}}/q)}{\ell}\prod_{i=1}^mc_i(d_i)c_i(d_i')].
		\end{equation}
		Here $\ell\leq\prod_iR_i^2$ is squarefree and coprime to $B$, which gives the range in \eqref{eq: merged-divisor-expansion}. The frequency $0$ is represented by $0/1$.
		
		For fixed $\ell$, each prime $p\mid\ell$ is assigned a nonempty subset of $2m$ divisor positions, giving at most $(4^m-1)^{\omega(\ell)}$ tuples. For $\ell=q\ell'$ squarefree, $\omega(\ell)=\omega(q)+\omega(\ell')$. For squarefree $\ell'$, $(4^m-1)^{\omega(\ell')}=d_{4^m-1}(\ell')$, where $d_{4^m-1}(\ell')$ counts ordered factorizations into $4^m-1$ positive factors. Using this identity and extending the sum to all $1\leq\ell'\leq X^{1/10}$ gives
		\begin{align*}
			\lvert\Gamma(b/q)\rvert&\leq A_0^{2m}\sum_{\substack{\ell\leq X^{1/10},q\mid\ell\\
					\ell\;{\text{squarefree}}}}\frac{(4^m-1)^{\omega(\ell)}}{\ell}\\
				&\leq\frac{A_0^{2m}(4^m-1)^{\omega(q)}}q\sum_{\ell'\leq X^{1/10}}\frac{d_{4^m-1}(\ell')}{\ell'}\\
				&\leq\frac{A_0^{2m}(4^m-1)^{\omega(q)}}q(\sum_{\ell'\leq X^{1/10}}\frac{1}{\ell'})^{4^m-1}.
		\end{align*}
		This proves \eqref{eq: merged-divisor-bound}.
	\end{proof}
	
	Use $\mathcal{C}$ and $C$ from Definition~\ref{def: lamuda}. With $J, d_{k-1}, d_0$ fixed, define
	\[
	\mathbb{E}_CF:= \mathbb{E}[F(C)\mid J, d_{k-1}, d_0]=\mathbb{E}[F(\mathcal{C})\mid J, d_{k-1}, d_0,\gcd(\mathcal{C}, M)=1].
	\]
	
	\begin{proposition}\label{prop: common-frequency-removal}
		For every fixed $A_1> 0$, the function $F$ in \eqref{eq: bounded-divisor-product} satisfies
		\begin{align}
			\mathbb{E}_CF&=\Gamma(0)+O_{g, B, h_*, m, A_0, A_1}((\log X)^{-A_1}),\label{eq: common-frequency-removal}\\
			0\leq\mathbb{E}_CF&\ll_{g, B, h_*, m, A_0}(\log X)^{4^m-1}.\notag
		\end{align}
		The estimates are uniform in $J, d_{k-1}, d_0, \boldsymbol{\beta}$ and in the coefficient functions with the given bound.
	\end{proposition}
	
	\begin{proof}
		By Lemma~\ref{lem: count}, the conditioning probability $p_J$ from Definition~\ref{def: lamuda} satisfies
		\[
		\frac{\varphi(M)}{Mp_J}=1+O(e^{-ck})
		\]
		uniformly in $J, d_{k-1}, d_0$. By Definition~\ref{def: lamuda} and the definition of $\sigma_J$, for $n\in\mathbb{Z}$,
		\[
		\Pr(C=n\mid J, d_{k-1}, d_0)=\frac{\sigma_J(n)\mathbf{1}_{\{\gcd(n, M)=1\}}}{p_J}.
		\]
		
		For $0\leq u< M$, set
		\[
		\Xi_M(u)=\frac{1}{M}\sum_{\substack{0\leq t< M\\ 
				\gcd(t, M)=1}}e(-ut/M).
		\]
		Then $\lvert\Xi_M(u)\rvert\leq 1$ and $\Xi_M(0)=\varphi(M)/M$. By additive character orthogonality,
		\begin{align*}
			\sum_{u=0}^{M-1}\Xi_M(u)e(un/M)&=\sum_{\substack{0\leq t< M\\
					 \gcd(t, M)=1}}\frac{1}{M}\sum_{u=0}^{M-1}e(\frac{u(n-t)}{M})\\
				 &=\sum_{\substack{0\leq t< M\\
				 		 \gcd(t, M)=1}}\mathbf{1}_{\{n\equiv t\mod M\}}\\
			 		 &=\mathbf{1}_{\{\gcd(n, M)=1\}}.
		\end{align*}
		
		Substituting this identity and \eqref{eq: merged-divisor-expansion} into the conditional average and interchanging the finite sums gives
		\begin{align}
			p_J\mathbb{E}_CF
			&=p_J\sum_{n\in\mathbb{Z}}F(n)\Pr(C=n\mid J, d_{k-1}, d_0)\notag\\
			&=\sum_{n\in\mathbb{Z}}\sigma_J(n)F(n)\mathbf{1}_{\{\gcd(n, M)=1\}}\notag\\
			&=\sum_{n\in\mathbb{Z}}\sigma_J(n)(\sum_{b/q}\Gamma(b/q)e(bn/q))(\sum_{u=0}^{M-1}\Xi_M(u)e(un/M))\notag\\
			&=\sum_{b/q}\Gamma(b/q)\sum_{u=0}^{M-1}\Xi_M(u)\sum_{n\in\mathbb{Z}}\sigma_J(n)e(n(\frac{b}{q}+\frac{u}{M}))\notag\\
			&=\sum_{b/q}\Gamma(b/q)\sum_{u=0}^{M-1}\Xi_M(u)\hat{\sigma}_J(\frac{b}{q}+\frac{u}{M}).\label{eq: conditional-frequency-formula}
		\end{align}
		Here $b/q$ ranges over \eqref{eq: merged-divisor-expansion}, and the
		last equality uses $\hat{\sigma}_J(\theta)=\sum_{n\in\mathbb{Z}}\sigma_J(n)e(n\theta)$. Since $M\mid B$, $\gcd(q, M)=1$. In particular,
		\[
		b/q+u/M\in\mathbb{Z}\Longleftrightarrow(q, b, u)=(1, 0, 0).
		\]
		Indeed, an integer frequency implies $q\mid bM$, hence $q=1$, and then $b=u=0$. The zero term in \eqref{eq: conditional-frequency-formula} is $\Gamma(0)\varphi(M)/M$.
		
		Fix $K> (4^m-1+A_1+1)/\eta_g$. For $q\geq(\log X)^K$, split the denominators into intervals $[Q, 2Q)$ with $Q=2^j(\log X)^K$. By \eqref{eq: merged-divisor-bound} and $(4^m-1)^{\omega(q)}\ll_{m, \eta_g}q^{\eta_g}$, for each $0\leq u< M$,
		\begin{align*}
			&\sum_{\substack{b/q\\Q\leq q< 2Q}}\lvert\Gamma(b/q)\hat{\sigma}_J(b/q+u/M)\rvert\\
			&\ll_{g, h_*, m, A_0}(\log X)^{4^m-1}Q^{-1+\eta_g}Q^{1-2\eta_g}=(\log X)^{4^m-1}Q^{-\eta_g}.
		\end{align*}
		We used \eqref{eq: common-digit-large} at $\gamma=u/M$, with $Q\leq\prod_iR_i^2< X^{1/10}$ for every nonempty interval. Hence
		\begin{align*}
			&\sum_{\substack{b/q\\q\geq(\log X)^K}}\sum_{u=0}^{M-1}\lvert\Gamma(b/q)\Xi_M(u)\hat{\sigma}_J(b/q+u/M)\rvert\\
			&\ll_{g, B, h_*, m, A_0}(\log X)^{4^m-1-K\eta_g}\sum_{j\geq 0}2^{-j\eta_g}=O((\log X)^{-A_1}).
		\end{align*}
		
		For $q< (\log X)^K$, exclude the zero term. The reduced denominator $q'$ of $b/q+u/M$ satisfies
		\[
		1< q'\leq M(\log X)^K,\qquad\gcd(q', g)=1,\qquad\log q'\leq\log M+K\log(k\log g)\ll_{g, M, K}\log k.
		\]
		Here $q'\mid qM$ and $B=\rad(g)M$. There are $O_M((\log X)^{2K})$ triples $(q, b, u)$ in this range. By \eqref{eq: merged-divisor-bound} and $(4^m-1)^{\omega(q)}\ll_m q^{1/2}$, each coefficient is $O_{m, A_0}((\log X)^{4^m-1})$. Hence \eqref{eq: common-digit-small} gives
		\begin{align*}
			&\sum_{\substack{b/q\\q< (\log X)^K}}\sum_{\substack{0\leq u< M\\
					(q, b, u)\neq (1, 0, 0)}}\lvert\Gamma(b/q)\Xi_M(u)\hat{\sigma}_J(b/q+u/M)\rvert\\
			&\qquad\ll_{g, B, h_*, m, A_0, K}(\log X)^{4^m-1+2K}\exp(-c_{g, M, K}\frac{k^{3/4}}{\log k})=o((\log X)^{-A_1}).
		\end{align*}
		Dividing by $p_J$ and using $\lvert\Gamma(0)\rvert\ll_{m, A_0}(\log X)^{4^m-1}$ gives
		\[
		\mathbb{E}_CF=\Gamma(0)+O((\log X)^{4^m-1}e^{-ck})+O((\log X)^{-A_1}).
		\]
		This proves the first estimate in \eqref{eq: common-frequency-removal}. Since $F\geq 0$, we have $\mathbb{E}_CF\geq 0$. For the upper bound, applying \eqref{eq: merged-divisor-bound} with $b/q=0/1$ and the first estimate with $A_1=1$ gives
		\[
		\mathbb{E}_CF\leq\lvert\Gamma(0)\rvert+\lvert\mathbb{E}_CF-\Gamma(0)\rvert\ll_{g, B, h_*, m, A_0}(\log X)^{4^m-1}.
		\]
	\end{proof}
	
	Fix a real smooth function $\psi$ supported in $[-1, 1]$. For $R> 1$, define
	\begin{align*}
		S_R(n)&:= \sum_{\substack{d\mid n,d\leq R\\
				\gcd(d, B)=1}}\mu_{\text{ar}}(d)\psi(\log d/\log R),\\
		V_R(n)&:= \sum_{\substack{d\mid n,d\leq R\\
				\gcd(d, B)=1}}\mu_{\text{ar}}(d)^2.
	\end{align*}
	These correspond to $c_i(d)=\mu_{\text{ar}}(d)\psi(\log d/\log R_i)$ and $c_i(d)=1$, respectively, in \eqref{eq: bounded-divisor-product}. For $F(n)=\prod_{i=1}^mS_{R_i}(n+\beta_i)^2$, the zero Fourier coefficient in \eqref{eq: merged-divisor-coefficient} is
	\begin{equation}\label{eq: common-zero-crt}
			Z_{\text{CRT}}(\boldsymbol{\beta}):=\Gamma(0)=\sum_{\text{compatible tuples}}\frac{1}{\ell}\prod_{i=1}^{m}\mu_{\text{ar}}(d_i)\mu_{\text{ar}}(d'_i)\psi(\log d_i/\log R_i)\psi(\log d'_i/\log R_i).
	\end{equation}
	In this sum the tuple ranges and $\ell$ are as in \eqref{eq: merged-divisor-coefficient}. With the same uniformity,
	Proposition~\ref{prop: common-frequency-removal} gives
	\begin{align}
		\mathbb{E}_C\prod_{i=1}^m S_{R_i}(C+\beta_i)^2&=Z_{\text{CRT}}(\boldsymbol{\beta})+O((\log X)^{-A_1}),\label{eq: common-sieve-zero}\\
		\mathbb{E}_C\prod_{i=1}^m V_{R_i}(C+\beta_i)^2&\ll_{g, B, h_*, m}(\log X)^{4^m-1}.\label{eq: common-sieve-upper}
	\end{align}
	The first implicit constant also depends on $\psi$. The first estimate isolates the zero frequency. The second gives a uniform upper bound even when some of the shifts coincide. Pointwise,
	\[
	\lvert S_R(n)\rvert\leq\lVert\psi\rVert_\infty\sum_{\substack{d\mid n,d\leq R\\
			\gcd(d, B)=1}}\lvert\mu_{\text{ar}}(d)\rvert=\lVert\psi\rVert_\infty V_R(n).
	\]
	
	\section{Hamming separation and divisibility estimates}\label{sec: hamming separation and divisibility estimates}
	
	Use the block construction of Definitions~\ref{def: lamuda} and~\ref{def: Q}, with $X=g^k$, $v=\lfloor k^{1/4}\rfloor$, and $w> \max\{g, r\}$. In particular, $B=\rad(gd_*)$ is divisible by every prime at most $w$. The block width $h_*$, the block step $d_*$, and the moduli $M, B$ are fixed as $k\to\infty$. Throughout this section, $o(1)$ refers to $k\to\infty$ with the other parameters fixed. We first establish Hamming separation for the word assignments arising from conditional copying. We then average over the block positions to bound products over primes dividing differences of shifts.
	
	\begin{lemma}\label{lem: one column}
		For every $0\leq l\leq d$ and every $V\neq V'$ in $\mathcal{V}_l$, there exists $\chi\in\Sigma_l$ such that $\chi(V)\neq\chi(V')$.
	\end{lemma}
	
	\begin{proof}
		First suppose that one coordinate is a leaf of branch $\alpha$ and the other is a root or a leaf with a different original leaf index. Define the column $\chi$ on roots and leaves by
		\[
		\chi(V_\omega):= b_\alpha, \qquad\chi(V_{\alpha', j, \omega}):=
		\begin{cases}
			j,&\alpha'=\alpha,\\
			b_\alpha,&\alpha'\neq\alpha,
		\end{cases}
		\qquad\omega\in\{0, 1\}^l,\quad j\in I\setminus\{b_{\alpha'}\}.
		\] 
		Each original leaf now has one letter across all its paths, so all identifications are respected.
		
		Since $V_{\alpha', b_{\alpha'}, \omega}=V_\omega$, for every $1\leq\alpha'\leq s$ and $\omega\in\{0, 1\}^l$ we have
		\[
		(\chi(V_{\alpha', j, \omega}))_{j\in I}=
		\begin{cases}
			(0, 1, \dots, r-1),&\alpha'=\alpha,\\
			(b_\alpha, \dots, b_\alpha),&\alpha'\neq\alpha.
		\end{cases}
		\]
		Both columns belong to $\mathcal{R}$, so $\chi\in\Sigma_l$.
		
		The chosen leaf of branch $\alpha$ has letter $j\neq b_\alpha$, which differs from the letter of a root or a leaf of another branch. Two different leaves of branch $\alpha$ have different roles and therefore different letters.
		
		It remains to separate two roots or two copies of the same original leaf. Choose an index $q\leq l$ at which their paths differ. For copies of the same leaf choose such a $q\neq l(\alpha, j)$, which exists by the coordinate rule. Write the unordered pair for round $q$ as $\{b, p\}$. Define the root and leaf letters by
		\[
		\begin{aligned}
			\chi(V_\omega)&:=
			\begin{cases}
				b,&\omega_q=0,\\
				p,&\omega_q=1,
			\end{cases}\\
			\chi(V_{\alpha, j, \omega})&:=
			\begin{cases}
				j,&b_\alpha=\chi(V_\omega),\\
				\chi(V_\omega),&b_\alpha\neq\chi(V_\omega),
			\end{cases}
			\quad j\in I\setminus\{b_\alpha\}.
		\end{aligned}
		\]
		Each branch column is a wildcard or a constant column. The assigned letters depend only on the $q$-th bit. For a leaf observed in round $q$, the two possible role pairs are $(b, p)$ and $(p, b)$. Their leaf letters on the two sides are $(p, p)$ and $(b, b)$, respectively, so the identification at bit $q$ is respected. All other leaves ignore at most a different bit. For these leaves, their letters on the two sides are $(j, p)$ if $b_\alpha=b$, $(b, j)$ if $b_\alpha=p$, and $(b, p)$ otherwise. In every such pair the two letters differ. Thus $\chi$ is legal and separates the chosen coordinates.
	\end{proof}
	
	\begin{lemma}\label{lem: column mass}
		For each $0\leq l\leq d$ there exist $K_l\geq 1$, independent of $v$ and $k$, such that any two assignments of positive $P_l$-mass differing in at most one column satisfy
		\begin{equation}\label{eq: ratio}
			K_l^{-1}\leq\frac{P_l(z)}{P_l(z')}\leq K_l.
		\end{equation}
		In particular, for every column $i$ and every $\chi\in\Sigma_l$,
		\[
		P_l(z_i=\chi\mid(z_j)_{j\neq i})\geq\frac{1}{K_l\lvert\Sigma_l\rvert}
		\]
		for every choice of the other columns of positive probability.
	\end{lemma}
	
	\begin{proof}
		From Definitions~\ref{def: equal-slices} and~\ref{def: sigema}, replacing one letter in the word probability $m_\varepsilon^{(v)}$ changes its integrand by a factor between $\varepsilon$ and $\varepsilon^{-1}$. Replacing one template symbol changes the integrand for $Q_t^{(v)}$ by a factor between $t$ and $t^{-1}$. The same ratio bounds hold for the integrated masses. The definition of $P_0$ therefore gives \eqref{eq: ratio} with $K_0=\varepsilon^{-(s-1)}t^{-s}$.
		
		Suppose \eqref{eq: ratio} holds at layer $l<d$. Take two observed word arrays $o, o'$ of positive probability for round $l+1$ that differ only in column $i$. Choose an assignment $\hat{z}$ with $P_l(\hat{z})> 0$ and $o_{l+1}(\hat{z})=o'$. For each $z$ with $P_l(z)> 0$ and $o_{l+1}(z)=o$, define $\tilde{z}$ by its columns
		\[
		\tilde{z}_j:=
		\begin{cases}
			\hat{z}_i,&j=i,\\
			z_j,&j\neq i
		\end{cases}
		\qquad (1\leq j\leq v).
		\]
		The column $\hat{z}_i$ is in $\Sigma_l$. By Lemma~\ref{lem: support}, $P_l(\tilde{z})> 0$ and $o_{l+1}(\tilde{z})=o'$. Each possible image has at most $\lvert\Sigma_l\rvert$ preimages in the stated domain, since the preimages can differ only in their $i$-th column. By the one-column ratio bound,
		\[
		\begin{aligned}
			P_l(o_{l+1}=o)
			&=\sum_{\substack{z: o_{l+1}(z)=o\\P_l(z)> 0}}P_l(z)\leq K_l\sum_{\substack{z: o_{l+1}(z)=o\\P_l(z)> 0}}P_l(\tilde{z})\\
			&\leq K_l\lvert\Sigma_l\rvert\sum_{z': o_{l+1}(z')=o'}P_l(z')=K_l\lvert\Sigma_l\rvert P_l(o_{l+1}=o').
		\end{aligned}
		\]
		Interchanging $o$ and $o'$ gives the reverse comparison. For two
		positive-mass assignments $z, z'$ at layer $l+1$ that differ in at most one column, set $o=o_{l+1}(z^{(0)})$ and $o'=o_{l+1}(z'^{(0)})$. Taking the ratio in the recursion gives
		\[
		\begin{aligned}
			\frac{P_{l+1}(z)}{P_{l+1}(z')}
			&=\frac{P_l(z^{(0)})}{P_l(z'^{(0)})}\frac{P_l(z^{(1)})}{P_l(z'^{(1)})}\frac{P_l(o_{l+1}=o')}{P_l(o_{l+1}=o)}\\
			&\leq K_l^3\lvert\Sigma_l\rvert.
		\end{aligned}
		\]
		Interchanging $z$ and $z'$ gives the reverse bound, so one may take $K_{l+1}=K_l^3\lvert\Sigma_l\rvert$.
		
		For the conditional bound, fix $0\leq l\leq d$, $1\leq i\leq v$, and a layer-$l$ assignment $z$ with $P_l(z)> 0$. With the other columns of $z$ fixed, the completion with $i$-th column $\chi_0\in\Sigma_l$ is given by
		\[
		(z^{\chi_0})_j:=
		\begin{cases}
			\chi_0,& j=i,\\
			z_j,& j\neq i
		\end{cases}
		\qquad (1\leq j\leq v).
		\]
		By Lemma~\ref{lem: support}, each such completion has positive $P_l$-mass, and
		every positive-mass completion is obtained in this way.
		
		Then
		\[
		P_l(z_i=\chi_0\mid(z_j)_{j\neq i})=\frac{P_l(z^{\chi_0})}{\sum_{\chi\in\Sigma_l}P_l(z^\chi)}\geq\frac{1}{K_l\lvert\Sigma_l\rvert}.
		\]
	\end{proof}
	
	\begin{proposition}\label{prop: hamming}
		There exists $c> 0$, depending only on $r, s, t$, such that for all $0\leq l\leq d$,
		\[
		P_l(\exists V\neq V'\; \text{in}\; \mathcal{V}_l: \text{Ham}(z(V), z(V'))< cv)
		\ll_{r, s, t}e^{-cv}.
		\]
		The bounds are uniform over the root roles and the order of the observation rounds.
	\end{proposition}
	
	\begin{proof}
		Fix two different coordinates $V, V'$ at layer $l$. For each column $i$, let $E_i=\{z: z_i(V)\neq z_i(V')\}$ be the event that their letters differ, and set $\eta_l=(K_l\lvert\Sigma_l\rvert)^{-1}$. Lemmas~\ref{lem: one column} and~\ref{lem: column mass} give $P_l(E_i\mid(z_j)_{j\neq i})\geq\eta_l$. Taking the conditional expectation given the preceding columns gives
		\[
		P_l(E_i\mid (z_j)_{j<i})=\mathbb{E}_{P_l}[P_l(E_i\mid (z_j)_{j\neq i})\mid (z_j)_{j< i}]\geq\eta_l.
		\]
		Expanding the exponential according to the two values of the indicator
		gives
		\[
		\mathbb{E}_{P_l}[e^{-\mathbf{1}_{E_i}/2}\mid(z_j)_{j< i}]=1-(1-e^{-1/2})P_l(E_i\mid(z_j)_{j< i})\leq e^{-3\eta_l/8},
		\]
		using $1-e^{-1/2}>3/8$ and $1-x\leq e^{-x}$. Put $S_i=\sum_{j=1}^i\mathbf{1}_{E_j}$ and $S_0=0$, thus
		\[
		S_v=\sum_{i=1}^{v}\mathbf{1}_{\{z_i(V)\neq z_i(V')\}}=\text{Ham}(z(V),z(V')).
		\]
		Conditioning on the preceding columns and using the bound above gives
		\[
		\mathbb{E}_{P_l}e^{-S_i/2}=\mathbb{E}_{P_l}[e^{-S_{i-1}/2}\mathbb{E}_{P_l}[e^{-\mathbf{1}_{E_i}/2}\mid(z_j)_{j<i}]]\leq e^{-3\eta_l/8}\mathbb{E}_{P_l} e^{-S_{i-1}/2}.
		\]
		Iterating from $S_0=0$ gives $\mathbb{E}_{P_l}e^{-S_v/2}\leq e^{-3\eta_lv/8}$. Applying Markov's inequality to $e^{-S_v/2}$
		now gives
		\[
		P_l(S_v<\eta_lv/2)=P_l(e^{-S_v/2}>e^{-\eta_lv/4})\leq e^{\eta_lv/4}\mathbb{E}_{P_l}e^{-S_v/2}\leq e^{-\eta_lv/8}.
		\]
		There are at most $2^d(1+s(r-1))$ coordinates at any layer. Taking a union bound over the distinct pairs proves the result with $c$ at most $\eta_l/8$ for every layer. The choices of root roles and observation orders form a finite set once $r, s$ are fixed, so $c$ can be chosen uniformly.
	\end{proof}
	
	Let $c> 0$ be as in the preceding proposition. Since $v=\lfloor k^{1/4}\rfloor$, the assignments in which the words at some pair of distinct coordinates have Hamming distance less than $cv$ have $P_l$-mass $O_{r, s, t}(e^{-cv})=o(k^{-A})$ for every fixed $A>0$.
	
	For the divisibility estimates we use the position laws
	\[
	J=(j_1, \dots, j_v)\sim\text{Unif}(\mathfrak{J}_k),\qquad J'=(j_1', \dots, j_v')\sim\text{Unif}(\mathcal{J}_k^v).
	\]
	The entries of $J'$ are independent. Since all tuples in $\mathcal{J}_k^v$
	have the same mass, the conditional law of $J'$ given $J'\in\mathfrak{J}_k$ is the law of $J$. In the estimates below, $p$ denotes a prime.
	
	For fixed integers $\delta_\iota$ with $\lvert\delta_\iota\rvert\leq r-1$, set
	\[
	\Delta(j)=d^*\sum_{\iota=1}^v\delta_\iota g^{j_\iota}\qquad (j=(j_1, \dots, j_v)\in\mathcal{J}_k^v).
	\]
	For distinct coordinates $V,V'\in\mathcal{V}_l$, the choice $\delta_\iota=z_\iota(V)-z_\iota(V')$ gives
	\[
	\Delta(J)=n_\lambda(z(V))-n_\lambda(z(V')),\qquad\#\{\iota: \delta_\iota\neq 0\}=\text{Ham}(z(V), z(V')).
	\]
	Hence every such pair has at least $cv$ nonzero coefficients outside the exceptional set described above.
	
	\begin{lemma}\label{lem: block-orbit-average}
		There are constants $C_g, \kappa_g> 0$, depending only on $g$, with the following property. If $q'> 1$, $\gcd(b, q')=1$, $\gcd(q', g(g-1))=1$, and $\lvert\mathcal{J}_k\rvert\geq C_g\log(2q')$, then
		\[
		\lvert\frac{1}{\lvert\mathcal{J}_k\rvert}\sum_{j\in\mathcal{J}_k}e(bg^j/q')\rvert\leq 1-\frac{\kappa_g}{\log(2q')}.
		\]
	\end{lemma}
	
	\begin{proof}
		For a real $u$, let $\lVert u\rVert$ be its distance to the nearest integer. Apply the lower bound for the sum of squared distances in the proof of \cite[Lemma~5.4]{MaynardPoly}, with base $g$, length parameter $\lvert\mathcal{J}_k\rvert-2$, numerator $b(g-1)g$, denominator $q'$, and perturbation zero. The numerator is coprime to $q'$. Taking $C_g$ sufficiently large ensures
		\[
		q'< g^{(\lvert\mathcal{J}_k\rvert-2)/3},\qquad\frac{(\lvert\mathcal{J}_k\rvert-2)\log g}{3\log q'}\geq 2.
		\]
		Consequently,
		\[
		\begin{aligned}
			\sum_{j=1}^{\lvert\mathcal{J}_k\rvert-1}\lVert\frac{b(g-1)g^j}{q'}\rVert^2&=\sum_{u=0}^{\lvert\mathcal{J}_k\rvert-2}\lVert\frac{b(g-1)g\,g^u}{q'}\rVert^2\\
			&\geq\frac{1}{4g^4}\lfloor\frac{(\lvert\mathcal{J}_k\rvert-2)\log g}{3\log q'}\rfloor\gg_g\frac{\lvert\mathcal{J}_k\rvert}{\log(2q')}.
		\end{aligned}
		\]
		Set $u_j=e(bg^j/q')$ for $j\in\mathcal{J}_k$. Since $\sin(\pi u)\geq 2u$ for $0\leq u\leq 1/2$, we have
		\[
		\lvert u_{j+1}-u_j\rvert^2=4\sin^2(\pi\lVert\frac{b(g-1)g^j}{q'}\rVert)\geq 16\lVert\frac{b(g-1)g^j}{q'}\rVert^2.
		\]
		The triangle inequality and the variance identity give
		\[
		\begin{aligned}
			\sum_{j=1}^{\lvert\mathcal{J}_k\rvert-1}\lvert u_{j+1}-u_j\rvert^2&\leq 4\sum_{j\in\mathcal{J}_k}\lvert u_j-\frac{1}{\lvert\mathcal{J}_k\rvert}\sum_{j'\in\mathcal{J}_k}u_{j'}\rvert^2\\
			&=4\lvert\mathcal{J}_k\rvert(1-\lvert\frac{1}{\lvert\mathcal{J}_k\rvert}\sum_{j\in\mathcal{J}_k}u_j\rvert^2)\\
			&\leq 8\lvert\mathcal{J}_k\rvert(1-\lvert\frac{1}{\lvert\mathcal{J}_k\rvert}\sum_{j\in\mathcal{J}_k}u_j\rvert).
		\end{aligned}
		\]
		Combining these inequalities proves the claim.
	\end{proof}
	
	\begin{lemma}\label{lem: block-difference-uniformity}
		Fix $c>0$ and suppose $\#\{\iota\in\{1, \dots, v\}:\delta_\iota\neq 0\}\geq cv$. If $q> 1$, $\gcd(q, B)=1$, and $\lvert\mathcal{J}_k\rvert\geq C_g\log(2q)$, then
		\begin{equation}\label{eq: block-difference-uniformity}
			\lvert\Pr_{J'\sim\text{Unif}(\mathcal{J}_k^v)}(\Delta(J')\equiv 0\mod q)-\frac{1}{q}\rvert\leq\exp(-\frac{\kappa_gcv}{\log(2q)}).
		\end{equation}
	\end{lemma}
	
	\begin{proof}
		For $\delta_\iota\neq 0$, all prime divisors of $d_*g(g-1)\delta_\iota$ divide $B$, since $w> \max\{g, r\}$ and $0< \lvert\delta_\iota\rvert\leq r-1$. Thus $\gcd(q, d_*\delta_\iota)=1$. For $1\leq b< q$, put $q'=q/\gcd(b, q)$. Then
		\[
		\frac{bd_*\delta_\iota}{q}=\frac{(b/\gcd(b, q))d_*\delta_\iota}{q'},\qquad q'> 1,\qquad\gcd(q', g(g-1))=1.
		\]
		The fraction on the right is reduced. Since $\lvert\mathcal{J}_k\rvert\geq C_g\log(2q)\geq C_g\log(2q')$, Lemma~\ref{lem: block-orbit-average} gives
		\[
		\lvert\frac{1}{\lvert\mathcal{J}_k\rvert}\sum_{j\in\mathcal{J}_k}e(bd_*\delta_\iota g^j/q)\rvert\leq 1-\frac{\kappa_g}{\log(2q')}\leq 1-\frac{\kappa_g}{\log(2q)}.
		\]
		The same average is $1$ when $\delta_\iota=0$. Independence gives
		\[
		\begin{aligned}
			\mathbb{E}_{J'\sim\text{Unif}(\mathcal{J}_k^v)}e(b\Delta(J')/q)&=\frac{1}{\lvert\mathcal{J}_k\rvert^v}\sum_{(j'_1, \dots, j'_v)\in\mathcal{J}_k^v}\prod_{\iota=1}^{v} e(bd_*\delta_\iota g^{j'_\iota}/q)\\
			&=\prod_{\iota=1}^{v}(\frac{1}{\lvert\mathcal{J}_k\rvert}\sum_{j\in\mathcal{J}_k}e(bd_*\delta_\iota g^j/q)).
		\end{aligned}
		\]
		By additive character orthogonality,
		\[
		\mathbf{1}_{\{q\mid\Delta(J')\}}=\frac{1}{q}\sum_{b=0}^{q-1}e(b\Delta(J')/q).
		\]
		Taking expectations and separating the $b=0$ term gives
		\[
		\begin{aligned}
			&\lvert\Pr_{J'\sim\text{Unif}(\mathcal{J}_k^v)}(\Delta(J')\equiv 0\mod q)-\frac{1}{q}\rvert\\
			&=\lvert\frac{1}{q}\sum_{b=1}^{q-1}\mathbb{E}_{J'\sim\text{Unif}(\mathcal{J}_k^v)}e(b\Delta(J')/q)\rvert\\
			&\leq\frac{q-1}{q}(1-\frac{\kappa_g}{\log(2q)})^{cv}\leq\exp(-\frac{\kappa_gcv}{\log(2q)}).
		\end{aligned}
		\]
	\end{proof}
	
	Products over primes dividing an integer difference are used to control exceptional local factors in the sieve, as in \cite[Proposition~9.6 and Lemma~9.9]{GTAP}. Here the differences are averaged under the law of the block positions.
	
	\begin{proposition}\label{prop: block-collision-moment}
		Fix $\gamma> 0$ and a positive integer $r_0$. Suppose the coefficients satisfy the hypothesis of Lemma~\ref{lem: block-difference-uniformity} and that $0< \lvert\Delta(J)\rvert< X$ for every $J\in\mathfrak{J}_k$. Then, uniformly in the coefficients,
		\[
		\mathbb{E}_{J\sim\text{Unif}(\mathfrak{J}_k)}\prod_{\substack{p\mid\Delta(J)\\p\nmid B}}(1+\gamma/p)^{r_0}=1+O_{\gamma, r_0}(w^{-1})+o(1).
		\]
	\end{proposition}
	
	\begin{proof}
		Put $\mathcal{P}_k=\{p: p\leq k^3,\ p\nmid B\}$ and $\alpha_p=(1+\gamma/p)^{r_0}-1$ for $p\in\mathcal{P}_k$. The binomial theorem and the harmonic sum bound give
		\[
		0\leq\alpha_p\leq\frac{(1+\gamma)^{r_0}-1}{p},\qquad\sum_{p\in\mathcal{P}_k}\alpha_p\ll_{\gamma, r_0}\sum_{1\leq n\leq k^3}\frac{1}{n}\ll_{\gamma, r_0}\log k.
		\]
		The product over $\mathcal{P}_k$ is well defined for every tuple $\boldsymbol{j}\in\mathcal{J}_k^v$, including tuples with $\Delta(\boldsymbol{j})=0$. Expanding it gives
		\[
		\begin{aligned}
			&\mathbb{E}_{J'\sim\text{Unif}(\mathcal{J}_k^v)}\prod_{p\in\mathcal{P}_k}(1+\alpha_p\mathbf{1}_{\{p\mid\Delta(J')\}})\\
			&=\sum_{\mathcal{S}\subseteq\mathcal{P}_k}(\prod_{p\in\mathcal{S}}\alpha_p)\mathbb{E}_{J'\sim\text{Unif}(\mathcal{J}_k^v)}\prod_{p\in\mathcal{S}}\mathbf{1}_{\{p\mid\Delta(J')\}}\\
			&=\sum_{\mathcal{S}\subseteq\mathcal{P}_k}(\prod_{p\in\mathcal{S}}\alpha_p)\Pr_{J'\sim\text{Unif}(\mathcal{J}_k^v)}(\Delta(J')\equiv 0\mod{\prod_{p\in\mathcal{S}}p}).
		\end{aligned}
		\]
		Here $\mathcal{S}$ ranges over subsets of the prime set $\mathcal{P}_k$, and the empty subset contributes $1$.
		
		For the subsets with $1< \prod_{p\in\mathcal{S}}p\leq\exp((\log k)^3)$ we apply \eqref{eq: block-difference-uniformity} to $q=\prod_{p\in\mathcal{S}}p$. Indeed, $\gcd(q, B)=1$ and
		\[
		C_g\log(2q)\leq 2C_g(\log k)^3\leq\lvert\mathcal{J}_k\rvert
		\]
		for sufficiently large $k$. Replacing the corresponding probabilities by $1/q$ incurs total error at most
		\[
		\begin{aligned}
			&\exp(-\frac{\kappa_gcv}{2(\log k)^3})\sum_{\mathcal{S}\subseteq\mathcal{P}_k}\prod_{p\in\mathcal{S}}\alpha_p\\
			&=\exp(-\frac{\kappa_gcv}{2(\log k)^3})\prod_{p\in\mathcal{P}_k}(1+\alpha_p)\\
			&\leq\exp(-\frac{\kappa_gcv}{2(\log k)^3}+O_{\gamma, r_0}(\log k))=o(1),
		\end{aligned}
		\]
		since $v=\lfloor k^{1/4}\rfloor$.
		
		For $q> \exp((\log k)^3)$, the error in replacing a probability by $1/q$ is at most $1$. The coefficient sum over this range satisfies
		\[
		\begin{aligned}
			\sum_{\substack{\mathcal{S}\subseteq\mathcal{P}_k\\
					\prod_{p\in\mathcal{S}}p> \exp((\log k)^3)}}\prod_{p\in\mathcal{S}}\alpha_p&\leq\exp(-\frac{(\log k)^2}{3})\sum_{\mathcal{S}\subseteq\mathcal{P}_k}\prod_{p\in\mathcal{S}}(\alpha_pp^{1/(3\log k)})\\
				&=\exp(-\frac{(\log k)^2}{3})\prod_{p\in\mathcal{P}_k}(1+\alpha_pp^{1/(3\log k)})\\
				&\leq\exp(-\frac{(\log k)^2}{3}+O_{\gamma, r_0}(\log k))=o(1).
		\end{aligned}
		\]
		The first inequality inserts $(\prod_{p\in\mathcal{S}}p/\exp((\log k)^3))^{1/(3\log k)}$, which is at least $1$ on the summation range. The last uses $p^{1/(3\log k)}\leq\exp(1)$ for $p\leq k^3$. Thus the replacement in the full finite product gives
		\[
		\begin{aligned}
			&\mathbb{E}_{J'\sim\text{Unif}(\mathcal{J}_k^v)}\prod_{p\in\mathcal{P}_k}(1+\alpha_p\mathbf{1}_{\{p\mid\Delta(J')\}})\\
			&=\sum_{\mathcal{S}\subseteq\mathcal{P}_k}\prod_{p\in\mathcal{S}}\frac{\alpha_p}{p}+o(1)\\
			&=\prod_{p\in\mathcal{P}_k}(1+\alpha_p/p)+o(1)=1+O_{\gamma, r_0}(w^{-1})+o(1).
		\end{aligned}
		\]
		In the last step,
		\[
		0\leq\sum_{p\in\mathcal{P}_k}\log(1+\alpha_p/p)\leq((1+\gamma)^{r_0}-1)\sum_{n> w}\frac1{n^2}\ll_{\gamma, r_0}w^{-1},
		\]
		since $p\nmid B$ implies $p> w$.
		
		As in Lemma~\ref{lem: central set}, the union bound gives
		\[
		\begin{aligned}
			\Pr_{J'\sim\text{Unif}(\mathcal{J}_k^v)}(J'\notin\mathfrak{J}_k)&\leq\sum_{1\leq\iota< \iota'\leq v}\Pr_{J'\sim\text{Unif}(\mathcal{J}_k^v)}(\lvert j'_\iota-j'_{\iota'}\rvert< s_k)\\
			&\leq\binom{v}{2}\frac{2s_k-1}{\lvert\mathcal{J}_k\rvert}\ll_{h_*}k^{-1/2}(\log k)^2.
		\end{aligned}
		\]
		The truncated product is at least $1$. Its conditional mean satisfies
		\[
		\begin{aligned}
			1&\leq\mathbb{E}_{J\sim\text{Unif}(\mathfrak{J}_k)}\prod_{p\in\mathcal{P}_k}(1+\alpha_p\mathbf{1}_{\{p\mid\Delta(J)\}})\\
			&=\frac{\mathbb{E}_{J'\sim\text{Unif}(\mathcal{J}_k^v)}[\mathbf{1}_{\{J'\in\mathfrak{J}_k\}}\prod_{p\in\mathcal{P}_k}(1+\alpha_p\mathbf{1}_{\{p\mid\Delta(J')\}})]}{\Pr_{J'\sim\text{Unif}(\mathcal{J}_k^v)}(J'\in\mathfrak{J}_k)}\\
			&\leq\frac{\mathbb{E}_{J'\sim\text{Unif}(\mathcal{J}_k^v)}\prod_{p\in\mathcal{P}_k}(1+\alpha_p\mathbf{1}_{\{p\mid\Delta(J')\}})}{\Pr_{J'\sim\text{Unif}(\mathcal{J}_k^v)}(J'\in\mathfrak{J}_k)}\leq 1+O_{\gamma, r_0}(w^{-1})+o(1).
		\end{aligned}
		\]
		
		Finally, for every $J\in\mathfrak{J}_k$, the large-prime factor has logarithm bounded by
		\[
		\begin{aligned}
			0&\leq\sum_{\substack{p> k^3,p\nmid B\\p\mid\Delta(J)}}r_0\log(1+\gamma/p)\\
			&\leq\frac{r_0\gamma}{k^3\log(k^3)}\sum_{p\mid\Delta(J)}\log p\leq\frac{r_0\gamma k\log g}{k^3\log(k^3)}.
		\end{aligned}
		\]
		The last inequality uses $0<\lvert\Delta(J)\rvert< g^k$. Hence, uniformly in $J$,
		\[
		\prod_{\substack{p\mid\Delta(J)\\p\nmid B}}(1+\gamma/p)^{r_0}=\prod_{p\in\mathcal{P}_k}(1+\alpha_p\mathbf{1}_{\{p\mid\Delta(J)\}})(1+O_{g, \gamma, r_0}(\frac{1}{k^2\log k})).
		\]
		Taking the expectation over $J\sim\text{Unif}(\mathfrak{J}_k)$ proves the proposition.
	\end{proof}
	
	For distinct coordinates $V_1, \dots, V_m\in\mathcal{V}_l$, fix the words $z(V_i)$ and write $n_i=n_\lambda(z(V_i))=C+\beta_i$ for $1\leq i\leq m$. For each $1\leq i< i'\leq m$, the choice $\delta_\iota=z_\iota(V_i)-z_\iota(V_{i'})$ gives
	\[
	\beta_i-\beta_{i'}=n_i-n_{i'}=\Delta(J).
	\]
	Thus $p\mid(\beta_i-\beta_{i'})$ exactly when $n_i\equiv n_{i'}\mod p$.
	
	\begin{corollary}\label{cor: block-collision-average}
		For fixed $m\geq 1$ and $\gamma_m> 0$ depending only on $m$, suppose $\text{Ham}(z(V_i), z(V_{i'}))\geq cv$ for every $i< i'$, where $c> 0$ is fixed. Set
		\[
		G_m(\boldsymbol{\beta}):= \prod_{1\leq i< i'\leq m}\prod_{\substack{p\nmid B\\p\mid\beta_i-\beta_{i'}}}(1+\gamma_m/p).
		\]
		Uniformly in the choice of the words,
		\begin{equation}\label{eq: block-collision-average}
			\mathbb{E}_{J\sim\text{Unif}(\mathfrak{J}_k)}[G_m(\boldsymbol{\beta})-1]=O_m(w^{-1})+o(1).
		\end{equation}
	\end{corollary}
	
	\begin{proof}
		For $m=1$, the product is $1$. For $m\geq 2$, each coefficient tuple $(z_\iota(V_i)-z_\iota(V_{i'}))_{\iota=1}^v$ has at least $cv$ nonzero entries. Since $z(V_i)\neq z(V_{i'})$, injectivity and the digit range in Definition~\ref{def: Q} give
		\[
		0< \lvert\beta_i-\beta_{i'}\rvert=\lvert n_i-n_{i'}\rvert< X\qquad(J\in\mathfrak{J}_k).
		\]
		Apply Proposition~\ref{prop: block-collision-moment} to each pair with $\delta_\iota=z_\iota(V_i)-z_\iota(V_{i'})$, $r_0=\binom{m}{2}$, and $\gamma=\gamma_m$, so that $\Delta(J)=\beta_i-\beta_{i'}$ for this choice of coefficients. By H\"older's inequality,
		\[
		\begin{aligned}
			1&\leq\mathbb{E}_{J\sim\text{Unif}(\mathfrak{J}_k)}G_m(\boldsymbol{\beta})\\
			&\leq\prod_{1\leq i< i'\leq m}(\mathbb{E}_{J\sim\text{Unif}(\mathfrak{J}_k)}\prod_{\substack{p\nmid B\\ p\mid\beta_i-\beta_{i'}}}(1+\gamma_m/p)^{\binom{m}{2}})^{1/\binom{m}{2}}\\
			&\leq 1+O_m(w^{-1})+o(1).
		\end{aligned}
		\]
		Subtracting $1$ proves \eqref{eq: block-collision-average}.
	\end{proof}
	
	By Lemma~\ref{lem: support} and Definition~\ref{def: lamuda}, the conditional law of $J$ given a complete word assignment is $\text{Unif}(\mathfrak{J}_k)$. For $c$ as in Proposition~\ref{prop: hamming}, the pairwise Hamming condition in Corollary~\ref{cor: block-collision-average} fails on a set of $P_l$-mass $O_{r, s, t}(e^{-cv})$. On assignments satisfying this condition, \eqref{eq: block-collision-average} bounds the average of $G_m(\boldsymbol{\beta})-1$ over $J$. This controls the contribution of primes $p\nmid B$ dividing shift differences when the
	estimate for $Z_{\text{CRT}}(\beta)$ is averaged over the block positions.
	
	\section{Mixed averages of the smooth sieve weights}\label{sec: mixed smooth sieve}
	
	Use the notation of Sections~\ref{sec: fourier estimates} and~\ref{sec: hamming separation and divisibility estimates}. In particular, $S_R$ and $V_R$ are the divisor sums from Section~\ref{sec: fourier estimates}, $Z_{\text{CRT}}$ is the zero frequency in \eqref{eq: common-zero-crt}, and every prime at most $w$ divides $B$. The block parameters and moduli are fixed as $k\to\infty$. In this section and below, we use the cutoff
	\[
	\psi(u)=
	\begin{cases}
		\exp(1-(1-u^2)^{-1}), &\lvert u\rvert< 1,\\
		0, &\lvert u\rvert\geq 1,
	\end{cases}
	\qquad c_\psi=\int_0^\infty \lvert\psi'(u)\rvert^2du.
	\]
	Thus $0\leq\psi\leq 1$ and $\psi(0)=1$. In particular,
	\[
	S_R(p)=1\quad (p> R, p\text{ prime}),\qquad\lvert S_R(n)\rvert\leq V_R(n).
	\]
	The constant $c_\psi$ satisfies
	\[
	1=\lvert\int_0^1\psi'(u)du\rvert^2\leq c_\psi.
	\]
	For $0< u< 1$, set $y=(1-u^2)^{-1}$. Then
	\[
	\lvert\psi'(u)\rvert=2u y^2e^{1-y}\leq 2\sup_{y\geq 1}y^2e^{1-y}=\frac{8}{e}.
	\]
	Since $\psi'$ vanishes for $u> 1$, this gives $c_\psi\leq 64/e^2< 9$.
	
	\begin{lemma}\label{lem: sieve-zero-frequency}
		Let $m\geq 1$, let $\vartheta_1, \dots, \vartheta_m> 0$ be fixed, and put $R_i=X^{\vartheta_i}$. For $1\leq i\leq m$, take the single-shift case of \eqref{eq: common-zero-crt} with shift $\beta_i$ and sieve level $R_i$ to define
		\[
		Z_{\text{CRT}}(\beta_i; R_i):= \sum_{\substack{1\leq d, d'\leq R_i\\\gcd(dd', B)=1}}\frac{\mu_{\text{ar}}(d)\mu_{\text{ar}}(d')}{\text{lcm}(d, d')}\psi(\frac{\log d}{\log R_i})\psi(\frac{\log d'}{\log R_i}).
		\]
		Uniformly in the shift,
		\begin{equation}\label{eq: sieve-single-zero}
			Z_{\text{CRT}}(\beta_i; R_i)=\frac{Bc_\psi}{\varphi(B)\log R_i}(1+o(1)).
		\end{equation}
		For pairwise distinct integer shifts $\boldsymbol{\beta}=(\beta_1, \dots, \beta_m)$, choose the constant $\gamma_m$ in the product $G_m(\boldsymbol{\beta})$ of Corollary~\ref{cor: block-collision-average} sufficiently large in terms of $m$. Then
		\begin{equation}\label{eq: sieve-zero-comparison}
			\begin{aligned}
				\lvert Z_{\text{CRT}}(\boldsymbol{\beta})-\prod_{i=1}^mZ_{\text{CRT}}(\beta_i; R_i)\rvert
				&\ll_{m, \psi}(w^{-1}+G_m(\boldsymbol{\beta})-1)\prod_{i=1}^m\frac{B}{\varphi(B)\log R_i}.
			\end{aligned}
		\end{equation}
		For $m=1$, the difference in \eqref{eq: sieve-zero-comparison} is zero.
	\end{lemma}
	
	\begin{proof}
		For the one-shift estimate, put $R=R_i$. Every divisor pair $(d, d')$ in the expansion of $S_R(Bn+1)^2$ has $\gcd(\ell, B)=1$, where $\ell=\text{lcm}(d, d')$. The condition $\ell\mid Bn+1$ selects one residue class modulo $\ell$, of frequency $\ell^{-1}+O(N^{-1})$ among $1\leq n\leq N$. Summing over the divisor pairs gives
		\[
		\frac{1}{N}\sum_{n=1}^NS_R(Bn+1)^2=Z_{\text{CRT}}(\beta_i; R_i)+O(R^2/N).
		\]
		Choose a fixed integer $L> 2\vartheta_i$ such that $\vartheta_i/L$ is sufficiently small for \cite[Theorem~D.3]{GT}. Set
		\[
		N=X^L,\qquad R=N^{\vartheta_i/L},\qquad\frac{R^2}{N}=X^{2\vartheta_i-L}=o((\log R)^{-1}).
		\]
		Apply the theorem on $[1, N]$ to the single affine form $Bn+1$ with cutoff $\psi$ and the divisor sum squared. Since $\gcd(Bn+1, B)=1$, the sieve weight is $(\log R)S_R(Bn+1)^2$. The local zero count is
		\[
		\#\{n\mod p: Bn+1\equiv 0\mod p\}=\mathbf{1}_{\{p\nmid B\}},
		\]
		so the product of the local factors is
		\[
		\prod_p\frac{1-p^{-1}\mathbf{1}_{\{p\nmid B\}}}{1-p^{-1}}=\prod_{p\mid B}(1-p^{-1})^{-1}=\frac{B}{\varphi(B)}.
		\]
		The sieve constant is $c_\psi$ by \cite[Lemma~D.2]{GT}, and the exceptional-prime sum is zero for a single form. It follows that
		\[
		\begin{aligned}
			(\log R)\sum_{n=1}^N S_R(Bn+1)^2&=(N-1)\frac{Bc_\psi}{\varphi(B)}+o(N),\\
			\frac{1}{N}\sum_{n=1}^NS_R(Bn+1)^2&=\frac{Bc_\psi}{\varphi(B)\log R}(1+o(1)).
		\end{aligned}
		\]
		Comparing the two expressions for the average and using
		$R^2/N=o((\log R)^{-1})$ proves \eqref{eq: sieve-single-zero}.
		
		For \eqref{eq: sieve-zero-comparison}, use the Fourier representation from \cite[Appendix~D]{GT}. In the convention
		\[
		\widehat{e^{(\cdot)}\psi}(\xi)=\frac{1}{2\pi}\int_{\mathbb{R}}e^u\psi(u)e^{i\xi u}du,
		\]
		this transform is a Schwartz function. For real integration variables $\xi_i, \xi'_i$, set $u_i=(1+i\xi_i)/\log R_i$ and $u'_i=(1+i\xi'_i)/\log R_i$. Fourier inversion gives
		\[
		\psi(\frac{\log d}{\log R_i})=\int_{\mathbb{R}}\widehat{e^{(\cdot)}\psi}(\xi_i)d^{-u_i}d\xi_i.
		\]
		Let $\boldsymbol{d}=(d_1, d'_1, \dots, d_m, d'_m)$ range over all compatible tuples of squarefree positive integers coprime to $B$. For each tuple, write $\ell=\text{lcm}(\boldsymbol{d})$ for the least common multiple of its entries. Writing $\boldsymbol{\xi}=(\xi_i)_{i=1}^m$ and $\boldsymbol{\xi}'=(\xi'_i)_{i=1}^m$, define
		\[
		K_{\boldsymbol{d}}(\boldsymbol{\xi},\boldsymbol{\xi}')=\frac{1}{\ell}\prod_{i=1}^m[\mu_{\text{ar}}(d_i)\mu_{\text{ar}}(d_i')d_i^{-u_i}(d_i')^{-u_i'}\widehat{e^{(\cdot)}\psi}(\xi_i)\widehat{e^{(\cdot)}\psi}(\xi'_i)].	
		\]
		For each fixed tuple, $K_{\boldsymbol{d}}$ is integrable, since the Fourier factors are in $L^1(\mathbb{R})$ and the complex powers have moduli independent of the frequencies. Applying Fourier inversion in each variable gives
		\[
		\int_{\mathbb{R}^{2m}}K_{\boldsymbol{d}}(\boldsymbol{\xi}, \boldsymbol{\xi}')d\boldsymbol{\xi}d\boldsymbol{\xi}'=\frac{1}{\ell}\prod_{i=1}^m[\mu_{\text{ar}}(d_i)\mu_{\text{ar}}(d_i')\psi(\frac{\log d_i}{\log R_i})\psi(\frac{\log d_i'}{\log R_i})].
		\]
		The integral is zero if any $d_i> R_i$ or $d'_i> R_i$, by the support of $\psi$. Thus \eqref{eq: common-zero-crt} can be written as
		\[
		Z_{\text{CRT}}(\boldsymbol{\beta})=\sum_{\boldsymbol{d}}\int_{\mathbb{R}^{2m}}K_{\boldsymbol{d}}(\boldsymbol{\xi}, \boldsymbol{\xi}')d\boldsymbol{\xi}d\boldsymbol{\xi}'.
		\]
		Put $\eta=\min_{1\leq i\leq m}(\log R_i)^{-1}> 0$. Since the divisors are squarefree, the modulus of the divisor factor in $K_{\boldsymbol{d}}$ is $\ell^{-1}\prod_i(d_id_i')^{-1/\log R_i}$. Integrating the Fourier factors in absolute value and dropping compatibility in the nonnegative sum gives
		\[
		\sum_{\boldsymbol{d}}\int_{\mathbb{R}^{2m}}\lvert K_{\boldsymbol{d}}(\boldsymbol{\xi}, \boldsymbol{\xi}')\rvert d\boldsymbol{\xi} d\boldsymbol{\xi}'\leq\lVert\widehat{e^{(\cdot)}\psi}\rVert_{L^1(\mathbb{R})}^{2m}\prod_{p\nmid B}(1+(4^m-1)p^{-1-\eta})< \infty.
		\]
		For each prime $p\nmid B$, a nonempty subset of the $2m$ divisor positions contributes at most $p^{-1-\eta}$, with $p^{-1}$ coming from $\ell^{-1}$. There are $4^m-1$ such subsets. The Euler product converges because $\eta> 0$, and the Fourier norm is finite by Schwartz decay.
		
		Fubini's theorem now gives
		\[
		Z_{\text{CRT}}(\boldsymbol{\beta})=\int_{\mathbb{R}^{2m}}\sum_{\boldsymbol{d}}K_{\boldsymbol{d}}(\boldsymbol{\xi},\boldsymbol{\xi}')d\boldsymbol{\xi}d\boldsymbol{\xi}'.
		\]
		For fixed frequencies the Fourier factors can be taken outside the divisor sum. The remaining series is absolutely convergent by the same divisor bound and factors prime by prime.
		
		For $p\nmid B$, the one-shift local factor at index $i$ is
		\[
		A_{i, p}=1+\frac{-p^{-u_i}-p^{-u'_i}+p^{-u_i-u'_i}}{p}.
		\]
		The three terms in the numerator select $p$ in $d_i$ only, in $d'_i$ only, or in both. Fix a prime $p\nmid B$ and a divisor tuple $(d_1, d'_1, \dots, d_m, d'_m)$. Define the set of shift indices
		\[
		T=\{i\in\{1, \dots, m\}: p\mid d_i\;\text{or}\; p\mid d'_i\}.
		\]
		If $p$ divides both $d_i$ and $d'_i$, the index $i$ still occurs only once in $T$. For $T\neq\emptyset$, the tuple requires $C\equiv-\beta_i\mod p$ for every $i\in T$. These congruences are compatible exactly when $\beta_i\equiv\beta_j\mod p$ for all $i,j\in T$. In that case they specify one residue class modulo $p$, giving a local density of $1/p$.
		
		We group the choices of which divisors contain $p$ by the set $T$ they determine. The initial term $1$ accounts for $T=\emptyset$, and the sum ranges over all nonempty subsets $T$ satisfying the compatibility condition above. Thus the integral for $Z_{\text{CRT}}(\boldsymbol{\beta})$ is
		\[
		\begin{aligned}
			Z_{\text{CRT}}(\boldsymbol{\beta})&=\int_{\mathbb{R}^{2m}}(\prod_{i=1}^m\widehat{e^{(\cdot)}\psi}(\xi_i)\widehat{e^{(\cdot)}\psi}(\xi'_i))\prod_{p\nmid B}E_pd\boldsymbol{\xi}d\boldsymbol{\xi'},\\
			E_p&=1+\sum_{\substack{\emptyset\neq T\subseteq\{1, \dots, m\}\\
					\beta_i\equiv\beta_{i'}\mod p\forall i, i'\in T}}p^{\lvert T\rvert-1}\prod_{i\in T}(A_{i, p}-1).
		\end{aligned}
		\]
		Here $\boldsymbol{\xi}=(\xi_i)_{i=1}^m$ and $\boldsymbol{\xi}'=(\xi'_i)_{i=1}^m$. The factor $p^{\lvert T\rvert-1}$ replaces the $\lvert T\rvert$ factors $1/p$ in $\prod_{i\in T}(A_{i, p}-1)$ by the single density $1/p$.
		
		The terms with $\lvert T\rvert\leq 1$ agree in $E_p$ and $\prod_iA_{i, p}$. Moreover, $\lvert A_{i, p}-1\rvert\leq 3/p$. Since $p> w> g\geq 9$, we have $\lvert A_{i, p}\rvert\geq 1-3/p> 1/2$. Expanding the two products and bounding the terms with $\lvert T\rvert\geq 2$ gives
		\[
		\begin{aligned}
			\lvert E_p-\prod_i A_{i, p}\rvert&\leq\sum_{j=2}^m\binom{m}{j}(3/p)^j+\mathbf{1}_{\{p\mid\beta_i-\beta_{i'}\;\text{for some}\; i< i'\}}\frac{1}{p}\sum_{j=2}^m\binom{m}{j}3^j,\\
			\lvert\frac{E_p}{\prod_iA_{i, p}}-1\rvert&\leq C_m(p^{-2}+p^{-1}\mathbf{1}_{\{p\mid\beta_i-\beta_{i'}\;\text{for some}\; i< i'\}})
		\end{aligned}
		\]
		for a constant $C_m$ depending only on $m$. Applying the product expansion inequality to the local quotients and taking $\gamma_m\geq C_m$, we obtain
		\[
		\begin{aligned}
			\lvert\prod_{p\nmid B}\frac{E_p}{\prod_i A_{i, p}}-1\rvert&\leq\prod_{p\nmid B}(1+\lvert\frac{E_p}{\prod_iA_{i, p}}-1\rvert)-1\\
			&\leq\exp(C_m\sum_{p> w}p^{-2})G_m(\boldsymbol{\beta})-1\\
			&\ll_mw^{-1}+G_m(\boldsymbol{\beta})-1.
		\end{aligned}
		\]
		Indeed, $G_m(\boldsymbol{\beta})$ contains a factor $1+\gamma_m/p$ for each prime $p\nmid B$ dividing some $\beta_i-\beta_{i'}$, and $\sum_{p> w}p^{-2}\ll w^{-1}$. Since the shifts are pairwise distinct, only finitely many primes divide their pairwise differences.
		
		To integrate this bound at the scale of the one-shift coefficient, we estimate the absolute integral of the one-shift factors. Put $\kappa=1+\lvert\xi_i\rvert+\lvert\xi'_i\rvert$ for a fixed index $i$. Since $\lvert1-e^{-u}\rvert\leq\min(2, \lvert u\rvert)$ for $\Re u\geq 0$,
		\[
		\begin{aligned}
			A_{i, p}&=1-\frac{1}{p}+\frac{(1-p^{-u_i})(1-p^{-u'_i})}{p},\\
			\lvert A_{i, p}\rvert&\leq(1-1/p)(1+\frac{8}{p}\min(1, \frac{\kappa\log p}{\log R_i}))\qquad(p\leq R_i).
		\end{aligned}
		\]
		By Mertens' estimates, splitting at $R_i^{1/\kappa}$ gives
		\[
		\begin{aligned}
			\sum_{p\leq R_i}\frac{1}{p}\min(1, \frac{\kappa\log p}{\log R_i})
			&\leq 1+\frac{\kappa}{\log R_i}\sum_{p\leq R_i^{1/\kappa}}\frac{\log p}{p}+\sum_{\max(2, R_i^{1/\kappa})< p\leq R_i}\frac{1}{p}\\
			&\ll 1+\log\kappa.
		\end{aligned}
		\]
		For $p> R_i$, $\lvert A_{i, p}-1\rvert\leq 3p^{-1-1/\log R_i}$, and partial summation with $\pi(x)\ll x/\log x$ gives
		\[
		\sum_{p> R_i}p^{-1-1/\log R_i}\ll\int_{R_i}^\infty\frac{x^{-1-1/\log R_i}}{\log x}dx=\int_1^\infty\frac{e^{-y}}{y}dy\ll 1.
		\]
		Here $\pi(x)$ counts the primes at most $x$. Mertens' product estimate now yields
		\[
		\begin{aligned}
			\prod_{p\nmid B}\lvert A_{i, p}\rvert\ll\kappa^{O(1)}\prod_{\substack{p\le R_i\\p\nmid B}}(1-1/p)&\ll\kappa^{O(1)}\frac{B}{\varphi(B)\log R_i},\\
			\int_{\mathbb{R}^2}\lvert\widehat{e^{(\cdot)}\psi}(\xi_i)\widehat{e^{(\cdot)}\psi}(\xi'_i)\prod_{p\nmid B}A_{i, p}\rvert d\xi_i\,d\xi'_i&\ll_\psi\frac{B}{\varphi(B)\log R_i}.
		\end{aligned}
		\]
		The last bound uses the rapid decay of the two Fourier transforms. Subtracting the product of the one-shift integrals and applying the local quotient bound gives an absolute integral that factors by Fubini.
		\[
		\begin{aligned}
			&\lvert Z_{\text{CRT}}(\boldsymbol{\beta})-\prod_iZ_{\text{CRT}}(\beta_i; R_i)\rvert\\
			&\leq\int_{\mathbb{R}^{2m}}\lvert\prod_i\widehat{e^{(\cdot)}\psi}(\xi_i)\widehat{e^{(\cdot)}\psi}(\xi'_i)\rvert\lvert\prod_{p\nmid B}E_p-\prod_{p\nmid B}\prod_i A_{i, p}\rvert d\boldsymbol{\xi}d\boldsymbol{\xi}'\\
			&\ll_m(w^{-1}+G_m(\boldsymbol{\beta})-1)\prod_i\int_{\mathbb{R}^2}\lvert\widehat{e^{(\cdot)}\psi}(\xi_i)\widehat{e^{(\cdot)}\psi}(\xi'_i)\prod_{p\nmid B}A_{i, p}\rvert d\xi_id\xi'_i\\
			&\ll_{m, \psi}(w^{-1}+G_m(\boldsymbol{\beta})-1)\prod_i\frac{B}{\varphi(B)\log R_i}.
		\end{aligned}
		\]
		This proves \eqref{eq: sieve-zero-comparison}.
	\end{proof}
	
	\begin{proposition}\label{prop: mixed-sieve-average}
		Fix a layer $l$ of the construction following \eqref{eq: cc-weighted-cs} and distinct coordinates $V_1, \dots, V_m\in\mathcal{V}_l$, where $m\geq 1$. Let $P_l$ be the law of the complete word assignment $z: \mathcal{V}_l\to I^v$ from Lemma~\ref{lem: support}. Draw $(\lambda, z)\sim L_k\times P_l$, and put $n_i=n_\lambda(z(V_i))$ for $1\leq i\leq m$. If $R_i=X^{\vartheta_i}$ with fixed $\vartheta_i> 0$ and $2\sum_i\vartheta_i< 1/10$, then
		\[
		\mathbb{E}_{(\lambda, z)\sim L_k\times P_l}\prod_{i=1}^m[\frac{\varphi(B)\log R_i}{Bc_\psi}S_{R_i}(n_i)^2]=1+O_{m,\psi}(w^{-1})+o(1).
		\]
		The coefficient of $w^{-1}$ is independent of $B$, the block construction and the label parameters. For a single sieve level $R=X^\vartheta$, $0< 2\vartheta< 1/10$, the average with respect to $\mu_k$ satisfies
		\begin{equation}\label{eq: reference-single-sieve}
			\mathbb{E}_{(\lambda, x)\sim\mu_k}[\frac{\varphi(B)\log R}{Bc_\psi}S_R(n_\lambda(x))^2]=1+o(1).
		\end{equation}
		The same estimate holds on averaging over $\lambda\sim L_k$ for each fixed $x\in I^v$, with error uniform in $x$.
	\end{proposition}
	
	\begin{proof}
		Write $n_i=C+\beta_i$ with the shifts defined before \eqref{eq: bounded-divisor-product}. Choose $c>0$ as in Proposition~\ref{prop: hamming}. Put
		\[
		\mathcal{H}_k=\{z\in\text{supp}P_l: \text{Ham}(z(V_i), z(V_{i'}))\geq cv\;\text{for all}\; i< i'\}.
		\]
		Its elements are complete word assignments. The same proposition gives $P_l(\mathcal{H}_k^c)\ll_{r, s, t}e^{-cv}$, with the complement taken within $\text{supp}P_l$. For $z\in\mathcal{H}_k$, injectivity of $n_\lambda$ gives pairwise distinct $\beta_i$. The condition on the levels gives $\prod_{i=1}^mR_i^2< X^{1/10}$, so the conditional estimate \eqref{eq: common-sieve-zero} applies with $A_1> m$. Here $\mathbb{E}_C$ denotes the mean defined immediately before Proposition~\ref{prop: common-frequency-removal}. The product of the normalizing factors is at most $c_\psi^{-m}(\log X)^m$, since $\varphi(B)\leq B$ and $R_i\leq X$. The normalized conditional error is therefore $O((\log X)^{m-A_1})$, which tends to zero.
		
		By the preceding lemma, the normalized product of the single-shift terms is $1+o(1)$. The scale of the comparison error after normalization is
		\[
		(\prod_{i=1}^m\frac{\varphi(B)\log R_i}{Bc_\psi})(\prod_{i=1}^m\frac{B}{\varphi(B)\log R_i})=c_\psi^{-m}.
		\]
		Consequently,
		\[
		\mathbb{E}_C[\prod_{i=1}^m\frac{\varphi(B)\log R_i}{Bc_\psi}S_{R_i}(C+\beta_i)^2]=1+O_{m, \psi}(w^{-1}+G_m(\boldsymbol{\beta})-1)+o(1).
		\]
		The $o(1)$ is uniform in $z\in \mathcal{H}_k$ and in $J, d_{k-1}, d_0$. Fix $z\in\mathcal{H}_k$. In the sum below, $(J, d_{k-1}, d_0)$ ranges over $\mathfrak{J}_k\times D_{\text{head}}\times D_{\text{unit}}$. Definition~\ref{def: lamuda} and the conditional estimate above give
		\begin{align*}
			&\mathbb{E}_{\lambda\sim L_k}[\prod_{i=1}^m\frac{\varphi(B)\log R_i}{Bc_\psi}S_{R_i}(n_i)^2]\\
			&=\frac{1}{\lvert\mathfrak{J}_k\rvert\lvert D_{\text{head}}\rvert\lvert D_{\text{unit}}\rvert}\sum_{J, d_{k-1}, d_0}\mathbb{E}_C[\prod_{i=1}^m\frac{\varphi(B)\log R_i}{Bc_\psi}S_{R_i}(C+\beta_i)^2]\\
			&=1+O_{m, \psi}(w^{-1}+\frac{1}{\lvert\mathfrak{J}_k\rvert}\sum_{J\in\mathfrak{J}_k}(G_m(\boldsymbol{\beta})-1))+o(1)\\
			&=1+O_{m, \psi}(w^{-1})+o(1).
		\end{align*}
		Here $\boldsymbol{\beta}$ depends on the fixed words and on $J$. The last equality uses Corollary~\ref{cor: block-collision-average}, uniformly in those words.
		
		For $z\in\mathcal{H}_k^c$, $\lvert S_R\rvert\leq V_R$, and \eqref{eq: common-sieve-upper} is uniform even for repeated shifts. The complement contributes at most
		\[
		\begin{aligned}
			&\sum_{z\in\mathcal{H}_k^c}P_l(z)\mathbb{E}_{\lambda\sim L_k}\prod_{i=1}^m[\frac{\varphi(B)\log R_i}{Bc_\psi}S_{R_i}(n_i)^2]\\
			&\ll P_l(\mathcal{H}_k^c)(\log X)^{4^m-1+m}\ll e^{-cv}(\log X)^{4^m-1+m}=o(1),
		\end{aligned}
		\]
		where $v=\lfloor k^{1/4}\rfloor$ and the implied constants may depend on all fixed parameters. On $\mathcal{H}_k$, summing with weights $P_l(z)$ gives
		\[
		\begin{aligned}
			&\sum_{z\in\mathcal{H}_k}P_l(z)\mathbb{E}_{\lambda\sim L_k}\prod_{i=1}^m[\frac{\varphi(B)\log R_i}{Bc_\psi}S_{R_i}(n_i)^2]\\
			&=P_l(\mathcal{H}_k)(1+O_{m, \psi}(w^{-1})+o(1)).
		\end{aligned}
		\]
		Since $P_l(\mathcal{H}_k)=1+O_{r, s, t}(e^{-cv})$, adding the contribution from $\mathcal{H}_k^c$ gives the stated mixed average.
		
		Finally, for any fixed word $x$, apply \eqref{eq: common-sieve-zero} with one shift and then use \eqref{eq: sieve-single-zero}. The uniformity in the shift and in the label entries gives
		\[
		\mathbb{E}_{\lambda\sim L_k}[\frac{\varphi(B)\log R}{Bc_\psi}S_R(n_\lambda(x))^2]=1+o(1)\qquad (x\in I^v).
		\]
		Averaging the uniform estimate over the word law $m_\varepsilon^{(v)}$ gives \eqref{eq: reference-single-sieve}.
	\end{proof}
	
	\section{Proof of the main theorem}\label{sec: proof of the main theorem}
	
	We use $\Omega_k, \mu_k, \mathbf{Q}_k$ of Definition~\ref{def: Q}. In Section~\ref{sec: transference principle} we take $m=r$ and $Q=\mathbf{Q}_k$, and index the positions by $I$. Thus $\mathcal{D}_j$ acts on the leaf functions at all roles other than $j$. All the construction parameters in the estimates below are fixed as $k\to\infty$. The constants multiplying the displayed powers of $w^{-1}$ are independent of the block construction and the label parameters.
	
	Let
	\[
	\begin{gathered}
		\vartheta_0=\frac{1}{1000\ 2^{\binom{r}{2}+1}},\\
		\vartheta_s=\frac{1}{1000(r-1)(s+1)2^{\binom{r}{2}}}\quad(s\geq1),\\
		R_0=X^{\vartheta_0},\qquad R_s=X^{\vartheta_s}.
	\end{gathered}
	\]
	Use the divisor sum $S_R$ defined before \eqref{eq: common-zero-crt}, with the cutoff $\psi$ specified at the start of Section~\ref{sec: mixed smooth sieve}, where $c_\psi$ is also defined. Let $u_k$ be the prime weight defined immediately before Proposition~\ref{prop: mean}. On $\Omega_k$ define
	\[
	\begin{aligned}
		\nu(\lambda, x)&=\frac{S_{R_0}(n_\lambda(x))^2}{\mathbb{E}_{(\lambda', x')\sim\mu_k}[S_{R_0}(n_{\lambda'}(x'))^2]},\\
		N_s(\lambda, x)&=1+\frac{\varphi(B)\log X}{B}S_{R_s}(n_\lambda(x))^2.
	\end{aligned}
	\]
	We use $\nu$ to majorize the normalized prime weight and $N_s$ to bound the leaf factors in the estimates for $s$ branches. By \eqref{eq: reference-single-sieve},
	\[
	\begin{aligned}
		\mathbb{E}_{(\lambda', x')\sim\mu_k}[S_{R_0}(n_{\lambda'}(x'))^2]
		&=\frac{Bc_\psi}{\varphi(B)\log R_0}(1+o(1))> 0,\\
		\mathbb{E}_{\mu_k}\nu
		&=\frac{\mathbb{E}_{(\lambda, x)\sim\mu_k}[S_{R_0}(n_\lambda(x))^2]}{\mathbb{E}_{(\lambda', x')\sim\mu_k}[S_{R_0}(n_{\lambda'}(x'))^2]}=1.
	\end{aligned}
	\]
	For each of the fixed sieve levels $R$ above, $X/g> R$ when $k$ is sufficiently large. If $n_\lambda(x)$ is prime, then $S_R(n_\lambda(x))=1$, and
	\[
	\begin{aligned}
		U(\lambda, x)&=1+\frac{\varphi(B)}B\log n_\lambda(x)\\
		&\leq 1+\frac{\varphi(B)\log X}B=1+\frac{\varphi(B)\log X}B S_R(n_\lambda(x))^2.
	\end{aligned}
	\]
	At a composite value, $U(\lambda, x)=1$. Hence $1\leq U\leq N_s$ on $\Omega_k$.
	
	Fix a copying layer $l$ in the construction following \eqref{eq: cc-weighted-cs}, and let $z: \mathcal{V}_l\to I^v$ have law $P_l$ as in Lemma~\ref{lem: support}. Let $E, F\subseteq\mathcal{V}_l$ be disjoint sets of coordinates. For any fixed integer $s\geq 1$, if $2\lvert E\rvert\vartheta_0+2\lvert F\rvert\vartheta_s< 1/10$, then
	\begin{equation}\label{eq: proof-mixed-weights}
		\mathbb{E}_{L_k\times P_l}[\prod_{V\in E}\nu(\lambda, z(V))\prod_{V\in F}N_s(\lambda, z(V))]=(1+\frac{c_\psi}{\vartheta_s})^{\lvert F\rvert}+O(w^{-1})+o(1).
	\end{equation}
	
	By the definition of $N_s$,
	\[
	\prod_{V\in F}N_s(\lambda, z(V))=\sum_{F'\subseteq F}(\frac{\varphi(B)\log X}{B})^{\lvert F'\rvert}\prod_{V\in F'}S_{R_s}(n_\lambda(z(V)))^2.
	\]
	If $E=F'=\emptyset$, the corresponding term in the full average equals $1$. For $E\cup F'\neq\emptyset$, apply the normalised average of Proposition~\ref{prop: mixed-sieve-average} to the distinct coordinates in $E\cup F'$. The corresponding summand is
	\[
	\begin{aligned}
		&(\frac{Bc_\psi}{\varphi(B)\log R_0\mathbb{E}_{(\lambda', x')\sim\mu_k}[S_{R_0}(n_{\lambda'}(x'))^2]})^{\lvert E\rvert}(\frac{\varphi(B)\log X}{B}\frac{Bc_\psi}{\varphi(B)\log R_s})^{\lvert F'\rvert}(1+O(w^{-1})+o(1))\\
		&=(\frac{c_\psi}{\vartheta_s})^{\lvert F'\rvert}(1+O(w^{-1})+o(1)).
	\end{aligned}
	\]
	Here the first ratio is $1+o(1)$ by \eqref{eq: reference-single-sieve}. Summing over the finitely many $F'\subseteq F$ and using
	\[
	\sum_{F'\subseteq F}(\frac{c_\psi}{\vartheta_s})^{\lvert F'\rvert}=(1+\frac{c_\psi}{\vartheta_s})^{\lvert F\rvert}
	\]
	gives \eqref{eq: proof-mixed-weights}.
	
	For $s$ branches, let $d\leq\binom{r}{2}$ be the number of copying rounds in Section~\ref{sec: test function and conditional copying}. At any layer, the counts in Lemma~\ref{lem: support} give at most $2^d$ roots and at most $s(r-1)2^{d-1}$ leaves. With 
	$R_0$ on roots and $R_s$ on leaves, the total exponent is at most
	\begin{equation}\label{eq: proof-copy-budget}
		2^{d+1}\vartheta_0+s(r-1)2^d\vartheta_s\leq\frac{1}{1000}+\frac{s}{1000(s+1)}<\frac{1}{10}.
	\end{equation}
	
	The product estimate below, together with the truncation step, serves the role of the orthogonality estimate for products of modified dual functions in \cite[Proposition~6.5]{TaoZiegler}.
	
	\begin{lemma}\label{lem: proof-raw-tests}
		For each fixed $s\geq 1$, root roles $b_\alpha\in I$, and functions $0\leq F_{\alpha, j}\leq U$ on $\Omega_k$ for $j\neq b_\alpha$, one has
		\[
		\lvert\mathbb{E}_{\mu_k}[(\nu-1)\prod_{\alpha=1}^s\mathcal{D}_{b_\alpha}((F_{\alpha, j})_{j\neq b_\alpha})]\rvert\ll_{r, s, \psi}w^{-1/2^{\binom{r}{2}}}+o(1),
		\]
		uniformly in the roles and the functions.
	\end{lemma}
	
	\begin{proof}
		Apply Lemma~\ref{lem: copying-reduction} to these branches with $F_{\text{root}}=\nu-1$ and the sieve weight $N_s$ defined above. In the notation of that lemma, the correlation equals $ZJ_0$, where $Z\leq (r2^{r-1})^s$, and \eqref{eq: copying-iteration} applies. By \eqref{eq: proof-mixed-weights} and \eqref{eq: proof-copy-budget}, each expectation in the last product equals $(1+c_\psi/\vartheta_s)^{\lvert\mathcal{C}_l\rvert}+O_{r, s, \psi}(w^{-1})+o(1)$ and is $O_{r, s, \psi}(1)$.
		
		Every leaf has been observed by layer $d$. Applying the same mixed average after expanding the centred root factors gives
		\[
		\begin{aligned}
			J_d&=\sum_{E\subseteq\mathcal{Y}_d}(-1)^{\lvert\mathcal{Y}_d\rvert-\lvert E\rvert}\mathbb{E}_{L_k\times P_d}[\prod_{V\in E}\nu(\lambda, z(V))\prod_{V\in\mathcal{A}_d}N_s(\lambda, z(V))]\\
			&=(1+\frac{c_\psi}{\vartheta_s})^{\lvert\mathcal{A}_d\rvert}\sum_{E\subseteq\mathcal{Y}_d}(-1)^{\lvert\mathcal{Y}_d\rvert-\lvert E\rvert}+O_{r, s, \psi}(w^{-1})+o(1)\\
			&=(1+\frac{c_\psi}{\vartheta_s})^{\lvert\mathcal{A}_d\rvert}(1-1)^{\lvert\mathcal{Y}_d\rvert}+O_{r, s, \psi}(w^{-1})+o(1)\\
			&=O_{r, s, \psi}(w^{-1})+o(1).
		\end{aligned}
		\]
		The iterated Cauchy--Schwarz bound gives
		\[
		\lvert ZJ_0\rvert^{2^d}\ll_{r, s, \psi}w^{-1}+o(1)\Longrightarrow\lvert ZJ_0\rvert\ll_{r, s, \psi}w^{-1/2^d}+o(1).
		\]
		Since $d\leq\binom{r}{2}$ and $w> 1$, we have $w^{-1/2^d}\leq w^{-1/2^{\binom{r}{2}}}$, as required.
	\end{proof}
	
	For each $j\in I$, define the following functions on $\Omega_k$.
	\[
	\begin{aligned}
		B_j&=\mathcal{D}_j(U, \dots, U),\qquad A_j=\mathcal{D}_j(N_2, \dots, N_2),\\
		a_j(\lambda, y)&=\mathcal{D}_j(1, \dots, 1)(\lambda, y)=\frac{\rho_j^{(v)}(y)}{m_\varepsilon^{(v)}(y)}\leq r2^{r-1}.
	\end{aligned}
	\]
	We have $0\leq B_j\leq A_j$ by $U\leq N_2$, and the marginal bound is Lemma~\ref{lem: rho}. For the moments and concentration estimate, use \eqref{eq: common-root} with $q$ branches all rooted at $j$.
	For $N, G: \Omega_k\to\mathbb{R}$ and an integer $0\leq b\leq q$, use $N$ at the leaves of the first $b$ branches, $1$ at the remaining leaves, and $G$ at the root. This gives
	\begin{equation}\label{eq: proof-common-moments}
		\mathbb{E}_{\mu_k}[G\mathcal{D}_j(N, \dots, N)^ba_j^{q-b}]=\mathbb{E}_{\mu_k}[a_j^q]\mathbb{E}_{L_k\times P_0}[G(\lambda, y)\prod_{\alpha=1}^{b}\prod_{i\neq j}N(\lambda, z_{\alpha, i})].
	\end{equation}
	Here $Z=\mathbb{E}_{\mu_k}[a_j^q]$ is the normalizing mass in Lemma~\ref{lem: common-root} for the $q$ branches rooted at $j$. The moment and exceptional-set bounds below serve the role of the bounds for polynomial dual functions in \cite[Proposition~6.2]{TaoZiegler}.
	
	\begin{lemma}\label{lem: proof-dual-moments}
		For each fixed positive integer $p$, sufficiently large $w$ and then sufficiently large $k$, uniformly in $j\in I$, we have
		\[
		\begin{aligned}
			\mathbb{E}_{\mu_k}[(\nu+1)B_j^p]&\leq M_p:= 4(r2^{r-1})^p(1+\frac{c_\psi}{\vartheta_p})^{p(r-1)},\\
			\mathbb{E}_{\mu_k}[UB_j^2]&\leq C_{\text{tail}}:= 2(r2^{r-1})^2(1+\frac{c_\psi}{\vartheta_2})^{2r-1}.
		\end{aligned}
		\]
		Moreover,
		\begin{equation}\label{eq: proof-envelope-concentration}
			\mathbb{E}_{\mu_k}[(\nu+1)(A_j-(1+\frac{c_\psi}{\vartheta_2})^{r-1}a_j)^2]\ll_{r, \psi}w^{-1}+o(1).
		\end{equation}
	\end{lemma}
	
	\begin{proof}
		For the $p$-th moment, apply \eqref{eq: proof-common-moments} with $q=b=p$, $N=N_p$, and $G=\nu+1$. Let $F=\mathcal{V}_0\setminus\{V_{()}\}$ be the set of the $p(r-1)$ leaf coordinates of these $p$ branches. After expanding $\nu(\lambda, y)+1$ at the common root, apply \eqref{eq: proof-mixed-weights} at layer $l=0$ with $s=p$ and this set $F$. Take $E=\{V_{()}\}$ for the term with $\nu(\lambda, y)$ and $E=\emptyset$ for the constant term. Both choices satisfy
		\[
		2\lvert E\rvert\vartheta_0+2\lvert F\rvert\vartheta_p\leq 2\vartheta_0+2p(r-1)\vartheta_p< \frac{1}{10}.
		\]
		The two terms therefore have the same main term. Using $U\leq N_p$, we obtain
		\[
		\begin{aligned}
			\mathbb{E}_{\mu_k}[(\nu+1)B_j^p]&\leq\mathbb{E}_{\mu_k}[(\nu+1)\mathcal{D}_j(N_p, \dots, N_p)^p]\\
			&=\mathbb{E}_{\mu_k}[a_j^p]\mathbb{E}_{L_k\times P_0}[(\nu(\lambda, y)+1)\prod_{V\in F}N_p(\lambda, z(V))]\\
			&=\mathbb{E}_{\mu_k}[a_j^p][2(1+\frac{c_\psi}{\vartheta_p})^{p(r-1)}+O_{r, p, \psi}(w^{-1})+o(1)]\\
			&\leq M_p.
		\end{aligned}
		\]
		
		For the tail bound, apply \eqref{eq: proof-common-moments} with $q=b=2$ and $G=N=N_2$. Apply \eqref{eq: proof-mixed-weights} at layer $l=0$ with $s=2$, $E=\emptyset$, and $F=\mathcal{V}_0$. This set consists of the common root and the $2(r-1)$ leaves of the two branches, all carrying $N_2$. Hence
		\[
		2\lvert E\rvert\vartheta_0+2\lvert F\rvert\vartheta_2=2(2r-1)\vartheta_2< \frac{1}{10}.
		\]
		Using $U\leq N_2$ and $0\leq B_j\leq A_j$, we obtain
		\[
		\begin{aligned}
			\mathbb{E}_{\mu_k}[UB_j^2]&\leq\mathbb{E}_{\mu_k}[N_2A_j^2]\\
			&=\mathbb{E}_{\mu_k}[a_j^2]\mathbb{E}_{L_k\times P_0}[\prod_{V\in F}N_2(\lambda, z(V))]\\
			&=\mathbb{E}_{\mu_k}[a_j^2][(1+\frac{c_\psi}{\vartheta_2})^{2r-1}+O_{r, \psi}(w^{-1})+o(1)]\\
			&\leq C_{\text{tail}}.
		\end{aligned}
		\]
		The last inequalities in the two displays use $a_j\leq r2^{r-1}$ and take $w$ and then $k$ sufficiently large so that the absolute error in each bracket is at most its main term.
		
		For \eqref{eq: proof-envelope-concentration}, apply \eqref{eq: proof-common-moments} with $q=2$, $N=N_2$, $G=\nu+1$, and $b\in\{0, 1, 2\}$. Let
		\[
		F=\{V_{\alpha, i, ()}: 1\leq\alpha\leq b, i\in I\setminus\{j\}\}
		\]
		be the set of leaf coordinates of the first $b$ branches. Thus $\lvert F\rvert=b(r-1)$, and $P_0$ is the joint law of the words on the two branches rooted at $j$.
		
		Expand $\nu(\lambda, y)+1$ at the common root and apply \eqref{eq: proof-mixed-weights} at layer $l=0$ with $s=2$ and this set $F$. Take $E=\{V_{()}\}$ for the term with $\nu(\lambda, y)$ and $E=\emptyset$ for the constant term. For both choices,
		\[
		2\lvert E\rvert\vartheta_0+2\lvert F\rvert\vartheta_2\leq 2\vartheta_0+2b(r-1)\vartheta_2\leq 2\vartheta_0+4(r-1)\vartheta_2< \frac{1}{10}.
		\]
		When $b=0$, the product over $F$ is the empty product $1$. Using $a_j\leq r2^{r-1}$, we obtain
		\[
		\begin{aligned}
			\mathbb{E}_{\mu_k}[(\nu+1)A_j^ba_j^{2-b}]&=\mathbb{E}_{\mu_k}[a_j^2]\mathbb{E}_{L_k\times P_0}[(\nu(\lambda, y)+1)\prod_{V\in F}N_2(\lambda, z(V))]\\
			&=2(1+\frac{c_\psi}{\vartheta_2})^{b(r-1)}\mathbb{E}_{\mu_k}[a_j^2]+O_{r, \psi}(w^{-1})+o(1).
		\end{aligned}
		\]
		Expanding the square and substituting the estimates for $b=2, 1, 0$ gives
		\[
		\begin{aligned}
			&\mathbb{E}_{\mu_k}[(\nu+1)(A_j-(1+\frac{c_\psi}{\vartheta_2})^{r-1}a_j)^2]\\
			&=\mathbb{E}_{\mu_k}[(\nu+1)A_j^2]-2(1+\frac{c_\psi}{\vartheta_2})^{r-1}\mathbb{E}_{\mu_k}[(\nu+1)A_ja_j]\\
			&+(1+\frac{c_\psi}{\vartheta_2})^{2(r-1)}\mathbb{E}_{\mu_k}[(\nu+1)a_j^2]\\
			&=(2-4+2)(1+\frac{c_\psi}{\vartheta_2})^{2(r-1)}\mathbb{E}_{\mu_k}[a_j^2]+O_{r, \psi}(w^{-1})+o(1)\\
			&=O_{r, \psi}(w^{-1})+o(1).
		\end{aligned}
		\]
		This proves \eqref{eq: proof-envelope-concentration}.
	\end{proof}
	
	\begin{proof}[Proof of Theorem~\ref{thm: main}]
		Set $r=(g-1)\beta(g)$ and take the initial progression of length $r$ constructed after Lemma~\ref{lem: W-trick} in Section~\ref{sec: word configurations}.
		
		Fix $A$ as in the theorem and take $\delta_0, \mathcal{K}_A$ from Proposition~\ref{prop: mean}. Put $c_0=\vartheta_0/100$ and $\delta=c_0\delta_0$. Apply Proposition~\ref{prop: dense problem} with $r, \delta$ to obtain $\xi, t_0, v_0$, and choose
		\[
		t=\min\{t_0, 1/(2(r+1))\},\qquad\varepsilon=t/(10r).
		\]
		With $\eta=\min\{1/2, \xi/4\}$, set
		\[
		\begin{gathered}
			H=\max\{1+r2^{r-1}(1+\frac{c_\psi}{\vartheta_2})^{r-1},\frac{2rC_{\text{tail}}}{\eta}\},\\
			\zeta=\frac{\eta}{2rH}.
		\end{gathered}
		\]
		The height uses the fixed two-branch estimates in Lemma~\ref{lem: proof-dual-moments}. For Lemma~\ref{lem: transference}, use the test family $\mathcal{F}_H$ in \eqref{eq: transference-truncated-tests}, with $U(\lambda, x)=1+u_k(n_\lambda(x))$. Let $S$ and $\epsilon'$ be the test parameters supplied by Lemma~\ref{lem: transference} for precision $\zeta$. For each $1\leq s\leq S$, take the moment bound $M_{2s}$ from Lemma~\ref{lem: proof-dual-moments}.
		
		We verify the product tests for $\mathcal{F}_H$. Set
		\[
		E_H=\{(\lambda, y)\in\Omega_k: \max_{j\in I}A_j(\lambda, y)> H\}.
		\]
		By the choice of $H$ and \eqref{eq: proof-envelope-concentration},
		\[
		\begin{aligned}
			\mathbb{E}_{\mu_k}[(\nu+1)\mathbf{1}_{E_H}]
			&\leq\sum_{j\in I}\mathbb{E}_{\mu_k}[(\nu+1)\mathbf{1}_{\{A_j> H\}}]\\
			&\leq\sum_{j\in I}\mathbb{E}_{\mu_k}[(\nu+1)(A_j-(1+\frac{c_\psi}{\vartheta_2})^{r-1}a_j)^2]\\
			&\ll_{r, \psi}w^{-1}+o(1).
		\end{aligned}
		\]
		For $s$ capped dual factors, write $D_\alpha^*=\mathcal{D}_{b_\alpha}((F_{\alpha, j})_{j\neq b_\alpha})$. The pointwise bound $0\leq D_\alpha^*\leq B_{b_\alpha}\leq A_{b_\alpha}$ gives
		\[
		0\leq\prod_{\alpha=1}^sD_\alpha^*-\prod_{\alpha=1}^s\min\{D_\alpha^*, H\}\leq\mathbf{1}_{E_H}\prod_{\alpha=1}^sB_{b_\alpha}.
		\]
		By H\"older and Lemma~\ref{lem: proof-dual-moments},
		\[
		\mathbb{E}_{\mu_k}[(\nu+1)\prod_{\alpha=1}^sB_{b_\alpha}^2]\leq\prod_{\alpha=1}^s(\mathbb{E}_{\mu_k}[(\nu+1)B_{b_\alpha}^{2s}])^{1/s}\leq M_{2s}.
		\]
		Thus Cauchy--Schwarz and Lemma~\ref{lem: proof-raw-tests} give
		\[
		\begin{aligned}
			&\lvert\mathbb{E}_{\mu_k}[(\nu-1)\prod_{\alpha=1}^s\frac{\min\{D_\alpha^*, H\}}{H}]\rvert\\
			&\leq H^{-s}(\lvert\mathbb{E}_{\mu_k}[(\nu-1)\prod_{\alpha=1}^sD_\alpha^*]\rvert+\sqrt{M_{2s}\mathbb{E}_{\mu_k}[(\nu+1)\mathbf{1}_{E_H}]})\\
			&\ll_{r, s, \psi}w^{-1/2^{\binom{r}{2}}}+M_{2s}^{1/2}w^{-1/2}+o(1).
		\end{aligned}
		\]
		Signs can be collected and constant factors removed. If all factors are constant, the correlation is zero by $\mathbb{E}_{\mu_k}\nu=1$.
		
		Choose $w> \max\{g, r\}$ so that, for $1\leq s\leq S$, the two displayed $w$-terms with their constants are together at most $\epsilon'/2$, and the moment bounds apply for large $k$. Use Lemma~\ref{lem: W-trick} and Section~\ref{sec: word configurations} with the initial progression above and this threshold $w$ to fix $a_*, d_*, h_*, M, B$. Then take $k\in\mathcal{K}_A$ large enough that $v\geq v_0$, the moment estimates hold, and each of the finitely many $o(1)$ terms in the product bounds is at most $\epsilon'/2$. This gives the required tolerance $\epsilon'$ for every product of at most $S$ factors in $\mathcal{F}_H$.
		
		Set $f(\lambda, x)=c_0u_k(n_\lambda(x))\mathbf{1}_A(n_\lambda(x))$ as in Section~\ref{sec: the dense input and the main term}. On its support $p=n_\lambda(x)$ is prime and $S_{R_0}(p)=1$. Therefore \eqref{eq: reference-single-sieve} gives
		\[
		\begin{aligned}
			\frac{f(\lambda, x)}{\nu(\lambda, x)}
			&=c_0\frac{\varphi(B)}{B}\log p\mathbb{E}_{(\lambda', x')\sim\mu_k}[S_{R_0}(n_{\lambda'}(x'))^2]\\
			&\leq c_0\frac{\varphi(B)}{B}\log X\frac{2Bc_\psi}{\varphi(B)\log R_0}=\frac{2c_0c_\psi}{\vartheta_0}\leq\frac{9}{50}< 1.
		\end{aligned}
		\]
		Together with the definition of $U$ and Proposition~\ref{prop: mean}, this gives $0\leq f\leq\nu$, $f\leq U$, and $\mathbb{E}_{\mu_k}f\geq c_0\delta_0=\delta$. The point masses of $\mu_k$ are positive on $\Omega_k$ by Definitions~\ref{def: equal-slices} and~\ref{def: Q}. Recall that $q_H$ is the supremum over tests in $\mathcal{F}_H$ defined immediately before Lemma~\ref{lem: error term}. Lemma~\ref{lem: transference} now yields $h_k: \Omega_k\to[0, 1]$ with
		\[
		\mathbb{E}_{\mu_k}h_k=\mathbb{E}_{\mu_k}f\geq\delta,\qquad q_H(f-h_k)\leq\zeta,\qquad T(h_k, \dots, h_k)\geq\xi,
		\]
		where the last inequality is Proposition~\ref{prop: dense problem}.
		
		By Lemma~\ref{lem: error term} and the second moment in Lemma~\ref{lem: proof-dual-moments},
		\[
		\begin{aligned}
			\lvert T(f, \dots, f)-T(h_k, \dots, h_k)\rvert
			&\leq Hr\zeta+\sum_{j\in I}\mathbb{E}_{\mu_k}[U(B_j-H)_+]\\
			&\leq Hr\zeta+H^{-1}\sum_{j\in I}\mathbb{E}_{\mu_k}[UB_j^2]\\
			&\leq\frac{\eta}{2}+\frac{rC_{\text{tail}}}{H}\leq\eta,
		\end{aligned}
		\]
		where $(B_j-H)_+\leq H^{-1}B_j^2$. Hence $T(f, \dots, f)\geq\xi-\eta\geq 3\xi/4$. By Definition~\ref{def: sigema} and the calculation after Definition~\ref{def: Q}, a tuple with zero common difference has a template with no wildcard, an event of probability at most $(1-t)^v$. Since $0\leq f\leq k\log g$, its total contribution is at most
		\[
		(k\log g)^r(1-t)^v\leq\exp(r\log k+r\log\log g-tv)=o(1).
		\]
		For sufficiently large $k\in\mathcal{K}_A$, the contribution of the templates without a wildcard is at most $\xi/4$. With $\sigma$ the template of $\mathbf{x}=(x_j)_{j\in I}$, we obtain
		\[
		\mathbb{E}_{\lambda\sim L_k}\mathbb{E}_{\mathbf{x}\sim Q_t^{(v)}}[\mathbf{1}_{\{\sigma\notin I^v\}}\prod_{j\in I}f(\lambda, x_j)]\geq T(f, \dots, f)-\frac{\xi}{4}\geq\frac{3\xi}{4}-\frac{\xi}{4}=\frac{\xi}{2}> 0.
		\]
		Consequently, some tuple of positive $f$-weight has a common label $\lambda$ and a template $\sigma$ containing a wildcard. Each $n_\lambda(x_j)$ belongs to $A$ and
		\[
		n_\lambda(x_j)=n_\lambda(x_0)+jd_*\sum_{\sigma_i=*}g^{j_i}\qquad(j\in I).
		\]
		The common difference is positive. The progressions obtained for different $k\in\mathcal K_A$ lie in disjoint digit intervals $[g^{k-1}, g^k)$, which proves the theorem.
		
		The parameters $\vartheta_0, c_0, \delta_0$ are fixed first, followed by the dense counting and truncation parameters and then by $S$ and $\epsilon'$. Since the implicit constant in the $O(w^{-1})$ term in \eqref{eq: proof-mixed-weights} is independent of the block construction, we can then choose $w$, fix the blocks and moduli, and take $k\in\mathcal K_A$ sufficiently large.
		
		The same argument proves the existence assertion in Remark~\ref{rem: 9}, using the base-nine prime count in the proof of Proposition~\ref{prop: mean}.
	\end{proof}
	
	\section{Sharpness}\label{sec: sharpness}
	
	Let $\mathcal{S}$ denote either $\mathcal{P}_{g,a}$ under the hypotheses of Theorem~\ref{thm: main} or Remark~\ref{rem: 9}, or $\mathcal{A}_{g, a}$ with $g\geq 3$ and $a\in\{0, \dots, g-1\}$.
	
	In each case $\mathcal{S}$ is infinite. Put $r=(g-1)\beta(g)$. It suffices to find a subset $A\subseteq\mathcal{S}$ of positive relative upper density containing no nontrivial $(r+1)$-term arithmetic progression.
	
	If $a\neq 0$, then $0\in D_{g, a}$. The upper bound of Walker and Walker~\cite[Theorem~1]{WW}, applied to the permitted
	digit set $D_{g, a}$, gives
	\[
	\{n+jd: 0\leq j\leq r\}\nsubseteq\mathcal{A}_{g, a}\cup\{0\}\qquad(n\in\mathbb{Z}_{\geq 0}, d\in\mathbb{Z}_{> 0}).
	\]
	Thus $A=\mathcal{S}$ has the required progression property and $\bar{d}_{\mathcal{S}}(A)=1$.
	
	Suppose now that $a=0$. Let $m_g$ be the number of interval classes, and define the corresponding subsets of $\mathcal{S}$ by
	\[
	m_g=\lceil\frac{\log g}{\log(3/2)}\rceil,
	\]
	\[
	\mathcal{S}^{(i)}=\mathcal{S}\cap(\bigcup_{k\geq 1}[(3/2)^i g^{k-1}, \min\{(3/2)^{i+1}, g\}g^{k-1}))\qquad (0\leq i< m_g).
	\]
	Here $k$ is the digit length and $i$ is the interval index within each digit length. Since $(3/2)^{m_g-1}< g\leq(3/2)^{m_g}$, the intervals at each length $k$ partition $[g^{k-1}, g^k)$. Consequently,
	\[
	\mathcal{S}=\bigsqcup_{i=0}^{m_g-1}\mathcal{S}^{(i)}.
	\]
	By the definition of relative upper density and the finiteness of this partition,
	\[
	1=\limsup_{X\to\infty}\sum_{i=0}^{m_g-1}\frac{\lvert\mathcal{S}^{(i)}\cap[1, X]\rvert}{\lvert\mathcal{S}\cap[1, X]\rvert}\leq\sum_{i=0}^{m_g-1}\bar{d}_{\mathcal{S}}(\mathcal{S}^{(i)}).
	\]
	Choose an index $i$ for which $A=\mathcal{S}^{(i)}$ satisfies
	\[
	\bar{d}_{\mathcal{S}}(A)\geq\frac{1}{m_g}> 0.
	\]
	
	Let $n_0< n_1< n_2$ form a three-term arithmetic progression in $A$, and let $k$ be the digit length of $n_2$. If $k=1$, all three terms have one digit. For $k\geq 2$, put $L=(3/2)^i g^{k-1}$. The definition of $A$ gives
	\[
	A\cap[1, g^{k-1})\subseteq[1, 3L/(2g)),\qquad A\cap[g^{k-1}, g^k)\subseteq[L, 3L/2).
	\]
	Since $g\geq 3$, every element of $A$ with fewer than $k$ digits is less than $L/2$. But
	\[
	n_1=\frac{n_0+n_2}{2}> \frac{n_2}{2}\geq\frac{L}{2},
	\]
	so $n_1$ has $k$ digits and $n_1\geq L$. Hence
	\[
	n_0=2n_1-n_2> 2L-\frac{3L}{2}=\frac{L}{2},
	\]
	so $n_0$ also has $k$ digits. Applying this to consecutive triples shows that all terms of any arithmetic progression in $A$ of length at least three have the same digit length.
	
	If $\{n+jd: 0\leq j\leq r\}\subseteq A$ for some $n, d\in\mathbb{Z}_{> 0}$, then $r+1\geq 3$ implies that all its terms lie in $\mathcal{B}_k(D_{g, 0})$ for some $k$. For a block
	$\sum_{\ell=0}^{k-1}d_\ell g^\ell\in\mathcal{B}_k(D_{g, 0})$, digitwise complementation gives
	\[
	g^k-1-\sum_{\ell=0}^{k-1}d_\ell g^\ell=\sum_{\ell=0}^{k-1}(g-1-d_\ell)g^\ell\in \mathcal{B}_k(D_{g, g-1})\subseteq\mathcal{A}_{g, g-1}\cup\{0\},
	\]
	since $g-1-d_\ell\in\{0, \dots, g-2\}$ for every $\ell$. Reading the complemented progression in increasing order gives
	\[
	g^k-1-(n+(r-j)d)=(g^k-1-n-rd)+jd\in\mathcal{A}_{g, g-1}\cup\{0\}\qquad(0\leq j\leq r).
	\]
	This gives an $(r+1)$-term arithmetic progression of common difference $d> 0$ in $\mathcal{A}_{g, g-1}\cup\{0\}$. Since $0\in D_{g, g-1}$, this contradicts \cite[Theorem~1]{WW}. Thus $A$ also has the required property when $a=0$. This proves the sharpness assertions in Remarks~\ref{rem: sharp} and~\ref{rem: 9} and Proposition~\ref{prop: integer}.

\end{document}